\documentclass[11pt,letterpaper]{amsart}
\usepackage[OT1]{fontenc}
\usepackage[utf8]{inputenc}
\usepackage{amssymb,mathtools,mathrsfs,microtype,enumitem}
\usepackage[colorlinks=true,allcolors=black]{hyperref}
\hypersetup{pdftitle={Rigidity of geodesic balls in the sphere and the size of the deformation},pdfauthor={Puskar Mondal and Shing-Tung Yau}}
\setlist{itemsep=2pt,topsep=5pt,leftmargin=*,labelsep=.6em}
\allowdisplaybreaks[2]
\numberwithin{equation}{section}
\newtheorem{theorem}{Theorem}[section]
\newtheorem{proposition}{Proposition}[section]
\newtheorem{lemma}{Lemma}[section]
\newtheorem{corollary}{Corollary}[section]
\newtheorem{conjecture}{Conjecture}[section]
\newtheorem*{quotedtheorem}{Theorem}
\theoremstyle{definition}
\newtheorem{definition}{Definition}
\theoremstyle{remark}

\newcommand{\gbar}{\overline g}
\newcommand{\nbar}{\overline\nabla}
\newcommand{\tr}{\operatorname{tr}}
\newcommand{\divg}{\operatorname{div}}
\newcommand{\Hess}{\operatorname{Hess}}
\newcommand{\Ric}{\operatorname{Ric}}
\newcommand{\Id}{\operatorname{Id}}

\newcommand{\ccl}{\mathsf c}

\newcommand{\cD}{\mathcal D}

\newcommand{\cE}{\mathcal E}

\title[Rigidity of geodesic balls in the sphere]{Rigidity of geodesic balls in the sphere and the size of the deformation}
\author{Puskar Mondal}
\author{Shing-Tung Yau}
\date{December 12, 2026}
\thanks{Generative AI (ChatGPT) was used in preparing this article to assist
with drafting and revising the exposition, checking calculations and
references. The mathematical ideas and the content rest with the authors}
\begin{document}

\begin{abstract}
We prove a quantitative rigidity theorem for geodesic balls
$D_r\subset\mathbb S^n$, $n\geq3$, of every radius $0<r<\pi/2$,
under the lower bounds $R[g]\geq n(n-1)$ and
$H_g\geq(n-1)\cot r$, with the induced boundary metric fixed.
Using spinorial methods, we estimate the size of the rigidity
neighborhood of the round metric in terms of the radius.
For any prescribed finite bound on the radius-weighted
$C^{2,\alpha}$ norm of the metric and the $C^0$ norm of its
inverse, rigidity holds provided $r$ is sufficiently small.
Near the hemisphere, we prove that the optimal size of the
$W^{1,p}$ rigidity neighborhood, $n<p<\infty$, modulo
diffeomorphisms fixing the boundary, is comparable to $\cos r$
as $r\uparrow\pi/2$.
\end{abstract}

\maketitle
\tableofcontents

\section{Introduction}

The positive mass theorem is one of the fundamental results in differential
geometry. It states that an asymptotically flat manifold with non-negative
scalar curvature has non-negative ADM mass, and its rigidity statement
identifies the zero-mass geometry with Euclidean space. Schoen and Yau
proved the theorem in dimension three by the minimal-surface
method~\cite{SY1,SY2}. Their argument extends to dimensions
$3\leq n\leq7$ using minimal hypersurfaces, as explained
in~\cite[Theorem~4.2]{Schoen1989}. Brendle and Wang developed a
dimension-descent argument in arbitrary dimension. Their
Corollary~1.6 gives strict positivity of the mass when the scalar
curvature is everywhere positive and the metric has the asymptotics
specified there~\cite{BWPM}. To pass to the usual asymptotically flat
statement below, one also uses the asymptotic reduction and the
zero-mass rigidity argument described in~\cite[Section~10]{LeeParker}.

\begin{quotedtheorem}[Positive mass theorem of Schoen--Yau and Brendle--Wang]
Let $(M^n,g)$, $n\geq3$, be a smooth, complete, connected oriented Riemannian manifold
without boundary, with finitely many asymptotically flat ends. Suppose
that, in the coordinates of each end,
\[
 g_{ij}-\delta_{ij}=O_2(|x|^{-q}),\qquad
 q>\frac{n-2}{2},\qquad R[g]\in L^1(M),
\]
and that $R[g]\geq0$. Here $O_2$ includes the corresponding decay of the
first two derivatives. Then the ADM mass of every end is non-negative.
If the mass of one end is zero, $(M,g)$ is isometric to Euclidean space.
\end{quotedtheorem}

Witten gave a different proof under the additional assumption that the
manifold is spin, and Parker and Taubes established the analytic
details~\cite{Witten,PT}. In that argument, one solves the Dirac equation
with constant spinor data at infinity and applies the integrated Lichnerowicz
formula~\cite{Lichnerowicz}. The scalar-curvature assumption makes the
interior integral non-negative, while its boundary term is determined
by the ADM mass. When the mass vanishes, the spinors are parallel.
Taking a basis of spinors at infinity then determines the
geometry~\cite{Witten,PT}. On a compact manifold, the same argument
requires a boundary condition for the Dirac equation which yields the
appropriate sign in the boundary integral.

Miao observed that one can attach a Euclidean exterior when the induced
boundary metric and mean curvature satisfy the appropriate comparison
conditions~\cite{Miao}. For the ball this gives the following rigidity
statement. In general dimension the result also follows from the spin
theorem of Shi and Tam~\cite{ShiTam}.

\begin{quotedtheorem}[Rigidity of the Euclidean ball]
Let $g$ be a smooth metric on the closed ball $\overline B^n$, $n\geq3$.
Suppose that $R[g]\geq0$, that the induced boundary metric is the
standard metric on $\mathbb S^{n-1}$, and that the outward mean curvature
satisfies $H_g\geq n-1$. Then $(\overline B^n,g)$ is isometric to the
Euclidean unit ball.
\end{quotedtheorem}

Let us remove the unit ball from $\mathbb R^n$ and attach
$(\overline B^n,g)$ along their common boundary. The resulting metric
is exactly Euclidean outside a compact set, so its ADM mass is zero.
Across the joining sphere the metric is generally only Lipschitz, since
the two second fundamental forms need not agree. With the normal
directed from the ball into the exterior, the singular part of the
scalar-curvature measure is
\[
                  2(H_g-H_0)\,d\mu_\sigma,\qquad H_0=n-1.
\]
Since $H_g\geq H_0$, this contribution is non-negative. Applying the
positive mass theorem with a corner, including its equality statement,
gives rigidity. Miao establishes the equality statement in dimension
three~\cite{Miao}, and the spin argument of Shi and Tam gives the stated
conclusion in general dimension~\cite{ShiTam}.

Shi and Tam also proved an integral form of this boundary rigidity
principle~\cite{ShiTam}.

\begin{quotedtheorem}[Non-negativity of Brown--York mass]
Let $(M^n,g)$, $n\geq3$, be a compact connected spin manifold with
connected smooth boundary $\Sigma$. Assume that $R[g]\geq0$, that
$H_g>0$, and that $(\Sigma,\sigma)$ admits an isometric embedding as a
strictly convex hypersurface in $\mathbb R^n$. If $H_0$ denotes the mean
curvature of this embedding, then
\begin{equation}\label{eq:intro-brown-york}
                     \int_\Sigma(H_0-H_g)\,d\mu_\sigma\geq0.
\end{equation}
Equality holds precisely when $(M,g)$ is isometric to a Euclidean domain
bounded by the embedded hypersurface.
\end{quotedtheorem}

Up to a positive normalization, the boundary integral is the
Brown--York mass in the time-symmetric setting. Thus the theorem gives
an integral comparison of the two mean curvatures, with rigidity in the
equality case. In the asymptotically hyperbolic setting,
Andersson and Dahl~\cite{AnderssonDahl} and Chru\'sciel and
Herzlich~\cite{ChruscielHerzlich} study rigidity and mass at
infinity under the lower bound $R[g]\geq-n(n-1)$. There the spinor
argument uses imaginary Killing spinors. For positive scalar curvature, the corresponding model
is the sphere.

Motivated by these comparisons, Min-Oo proposed the following
conjecture~\cite{MinOo}.

\begin{conjecture}[Min-Oo conjecture]
Let $g$ be a smooth metric on the upper hemisphere $\mathbb S^n_+$ such
that
\begin{enumerate}[label=(\alph*)]
\item $R[g]\geq n(n-1)$,
\item the induced metric on $\partial\mathbb S^n_+$ is the standard round
metric on $\mathbb S^{n-1}$,
\item $\partial\mathbb S^n_+$ is totally geodesic with respect to $g$.
\end{enumerate}
Then $(\mathbb S^n_+,g)$ is isometric to the standard hemisphere.
\end{conjecture}

This conjecture asks for the analogue of the Euclidean rigidity
statement in positive scalar curvature. Hang and Wang proved it for
conformal metrics~\cite{HangWang}, and also under a lower Ricci-curvature
bound and convexity of the boundary~\cite{HangWangRicci}. Brendle,
Marques and Neves disproved the conjecture for $n\geq3$ by constructing
nonround metrics with $R\geq n(n-1)$ which agree with the round metric
in a neighborhood of the equator~\cite[Theorem~7]{BMN}. Such
counterexamples can be chosen arbitrarily close in the $C^\infty$
topology, as stated in~\cite[Theorem~1.1]{MiaoTam}. For our purpose
we shall use the family in~\cite[Corollary~15]{BMN}. Its boundary
metric is round, and the outward mean curvature increases to first
order. This allows us to construct examples on proper caps and to
estimate their distance from the round metric. Sweeney later
obtained further counterexamples using tunnels~\cite{Sweeney}. We must
therefore specify both the radius of the domain and the class of
interior metrics in a rigidity statement.

It is then natural to replace the hemisphere by a geodesic ball
$D_r\subset\mathbb S^n$ with $0<r<\pi/2$. Brendle and Marques proved
local rigidity when
\[
                             \cos r\geq\frac{2}{\sqrt{n+3}}.
\]
The metric is assumed to be a sufficiently small $C^2$ perturbation
of the round metric, with the same induced boundary metric and
$R[g]\geq n(n-1)$, $H_g\geq(n-1)\cot r$~\cite{BM}. Cox, Miao and
Tam subsequently enlarged the range of radii~\cite{CMT}. These proofs
use the quadratic term obtained by integrating the scalar-curvature
expansion against $\cos s$, where $s$ is distance from the center.
The resulting expression contains boundary terms whose signs must be
considered together with the interior terms.

Gong and Wei established local rigidity for every
$0<r<\pi/2$~\cite[Theorem~1.1]{GW}. For each fixed radius, sufficiently
small $C^{2,\alpha}$ perturbations satisfying the same scalar-curvature
and boundary inequalities are rigid. They prove positivity of the
Brendle--Marques quadratic form in divergence gauge under the
linearized scalar-curvature and mean-curvature constraints. Tan and
Zhang~\cite[Theorem~1.2 and Section~3]{TanZhang} use this positivity
and a $W^{2,p}$ estimate, $p>n$ in our notation, to obtain local
rigidity under $C^2$ smallness. They also show that the corresponding
statement fails for spherical isoparametric tubes with at least two
distinct principal curvatures.

How small must the deformation be as the radius approaches
$\pi/2$? This is the question we address here. The examples on
the hemisphere make the dependence on the radius essential.
For a proper cap close to the hemisphere we show that a deformation
of size less than a fixed small multiple of $\cos r$ is trivial.
As observed in~\cite[Remark~1.2]{GW}, the examples of Brendle,
Marques and Neves also give nonround metrics on proper caps near
the hemisphere. We use their varying family~\cite[Corollary~15]{BMN}
to control the size of such a metric from above by a fixed multiple
of $\cos r$. Both estimates hold when we measure the deformation
in $W^{1,p}$, $p>n$. In particular we do not assume smallness of
any second derivative of the metric. The metrics themselves are
smooth throughout.

Zhang and Zhao prove rigidity of sufficiently small spherical caps
among smooth compact connected oriented fill-ins~\cite{ZZ}. They obtain
a radius $r_{\mathrm{ZZ}}(n)>0$ such that every smooth fill-in with the prescribed
metric and curvature bounds is round for $0<r\leq r_{\mathrm{ZZ}}(n)$, regardless
of its deformation size. In the present article we give an independent
spinor argument on small caps. Starting with a finite bound on the
metric and its inverse, we recover coordinates fixing the boundary
and estimate the metric in those coordinates. We keep track of the
initial bound throughout this construction.

Rigidity can also be obtained by imposing a comparison condition on
the interior metric. Hu, Liu and Shi use $\mu$-bubbles for
three-dimensional spherical caps under metric, scalar-curvature and
mean-curvature comparison~\cite{HuLiuShi}. Lott proves boundary
scalar-curvature comparison results using twisted Dirac operators and
index theory~\cite{Lott}. Lee and Tam~\cite[Corollary~1.1]{LeeTam}
obtain rigidity on smooth spherical domains under the additional
condition $g\geq\gbar$ and agreement of the metrics along the boundary.
For rigidity under a comparison map, including results for
$W^{1,p}$ metrics on closed spin manifolds in even dimensions, see
Cecchini, Hanke and Schick~\cite{CHS}. In the present problem we prescribe the
boundary metric and bound the deformation in a norm. We impose no
one-sided comparison of the interior metrics.

The boundary identities and elliptic theory needed for the Dirac
equation were developed by Hijazi, Montiel and Zhang~\cite{HMZ} and
by Hijazi, Montiel and Rold\'an~\cite{HMR}. More recently, Cecchini,
Hirsch and Zeidler proved rigidity of spin fill-ins with non-negative
scalar curvature using extension of boundary spinors and index
theory~\cite{CHZ}. The spherical problem requires a comparison with
real Killing spinors, in place of the parallel spinors used in that
setting. B\"ar obtains bounds for total mean curvature from the
boundary spin metric and lower bounds for scalar curvature and mean
curvature~\cite{BarMean}. Frenck, Hanke and Hirsch derive further
fill-in bounds from surgery and positive mass theorems~\cite{FHH}.
Wang constructs scalar-flat fill-ins with prescribed boundary metric
and unbounded total mean curvature when there is no pointwise lower
bound for mean curvature~\cite{Wang}. These results also distinguish
the roles of integral and pointwise mean-curvature bounds.

Min-Oo used a spherical spin connection, flat for the round metric,
and proposed a local Dirac boundary problem in his approach to the
hemisphere~\cite[Section~3, equation~(12) and the following paragraph]{MinOo}. The first author
also considered comparison spinors on proper caps in a preprint
that was subsequently withdrawn~\cite{Mondal}. Theorem~1.3 of
version~4 assumed equality of the mean curvatures. Its range of
radii depended on whether the class of comparison spinors denoted
there by $\mathcal D^+$ was empty. Here we assume only the lower bound
for the mean curvature and impose no condition on the spinors in
the statement of rigidity. We use no result from that preprint.

Let us explain what is new in our use of spinors. In the
Brendle--Marques calculation the weight multiplying the difference
of the scalar curvatures is the fixed function $\cos s$, where
$s$ is the distance from the center. We obtain this same function
by pairing two families of round Killing spinors. When we deform
the metric, the pairing varies with the spinors. It is this
variation that we use.

Indeed, on divergence-free variations fixing the boundary metric
and satisfying both linearized curvature equations, the quadratic
term in our spinor identity is exactly one quarter of the
Brendle--Marques form in the normalization of Gong and
Wei~\cite[Lemma~3.1]{GW}. We use their angular decomposition
and changes of coordinates to obtain a lower bound uniform in
the angular degree, with an explicit factor of $\cos r$.
A metric satisfying the curvature inequalities, however, need
not give a variation satisfying the linearized equations.
To impose these equations we make a conformal change and
displace the boundary in its normal direction. We then have to
estimate the two mixed terms between these changes and the
constrained part of the variation.

At the equator the fixed weight $\cos s$ already gives zero for
the mixed term due to the normal displacement. What do we gain by
varying the weight? The linearized Dirac equation cancels the
conformal term. We still have the freedom to choose the boundary
values of the spinors. We use this freedom to make the first
variation of the weight vanish pointwise on the equator in every
constrained direction. This preserves the cancellation for the
normal displacement. Both cancellations are needed to retain
the factor $\cos r$ in our lower bound.

There is a second difficulty. A bound in $W^{1,p}$ gives no
pointwise upper bound for either curvature. We integrate the two
curvature differences against the same function. When we integrate
the scalar curvature by parts, the normal derivatives of the
metric cancel against those in the mean curvature. We then use
the sign of the two curvature differences to estimate the resulting
measure by testing it on squares of functions in $H^1$. This is
what allows us to work with only one derivative of the metric.

Let $D_r\subset\mathbb S^n$ be the closed geodesic ball of center $o$ and radius
$0<r\leq\pi/2$, and let $\gbar$ be the metric of sectional curvature
one. We include the hemisphere in the notation since we will compute
two first variations there. Our rigidity assertion concerns proper
caps, for which $r<\pi/2$. Throughout the article, we write
\begin{equation}\label{eq:round-cap-notation}
 k=n-1,\qquad a=\sin r,\qquad c=\cos r,\qquad
 \gbar=ds^2+\sin^2s\,\sigma,\qquad 0\leq s\leq r,
\end{equation}
where $\sigma$ is the unit round metric on $\mathbb S^{n-1}$.
The boundary is denoted by $\Sigma=\partial D_r$, and its round metric
is $\sigma_r=a^2\sigma$. Thus
\begin{equation}\label{eq:round-cap-data}
 R[\gbar]=n(n-1),\qquad H_0=k\cot r=\frac{kc}{a},\qquad
 |\Sigma|=\omega a^k,\qquad \omega=|\mathbb S^k|.
\end{equation}
For a smooth metric $g$ on $D_r$, $g^T$ denotes its restriction
to tangent vectors of $\Sigma$. The mean curvature is the sum of
the principal curvatures with respect to the outward unit normal.
\begin{definition}
A smooth metric $g$ on $D_r$ is called admissible if
\begin{equation}\label{eq:admissible}
 R[g]\geq n(n-1),\qquad g^T=\gbar^T,\qquad
 H_g\geq H_0:=(n-1)\cot r.
\end{equation}
\end{definition}
Let $\operatorname{Diff}_\partial(D_r)$ denote the smooth
diffeomorphisms fixing the boundary pointwise.
We call $g$ round if $F^*g=\gbar$ for some such diffeomorphism.
For an admissible metric this is equivalent to being isometric to
the round cap, since every isometry of the round boundary extends
radially to an isometry of the cap.

For $n<p<\infty$ we measure the deformation by
\[
 A_{r,p}(g)=\inf_{F\in\operatorname{Diff}_\partial(D_r)}
       \|F^*g-\gbar\|_{W^{1,p}(D_r,\gbar)} ,
 \qquad
 \|h\|_{W^{1,p}}=\|h\|_{L^p}+\|\nbar h\|_{L^p}.
\]
The metric, connection and volume measure in this norm are those
of the round cap.

\begin{theorem}[Size of the rigidity neighborhood]\label{thm:first-order}
Let $n\geq3$, $n<p<\infty$ and $0<r_0<\pi/2$. There is a constant
$\delta>0$, depending only on $n,p,r_0$, such that if
$r_0\leq r<\pi/2$ and $g$ is admissible, then
\[
                 A_{r,p}(g)<\delta\cos r
        \quad\Longrightarrow\quad g\ \text{is round}.
\]
Moreover, for all $r$ sufficiently close to $\pi/2$,
\begin{equation}\label{eq:order-Wp}
 C^{-1}\cos r\leq
    \inf_{\substack{g\ \mathrm{admissible}\\g\ \mathrm{nonround}}}
       A_{r,p}(g)
       \leq C\cos r ,
\end{equation}
where $C$ and the range of these radii depend only on $n,p$.
The upper bound holds even if we require strict inequalities for
both curvatures and agreement of the full metrics along $\Sigma$.
\end{theorem}

For example, a sufficiently small $C^1$ perturbation of the round
metric is rigid under the hypotheses of the theorem. Near the
hemisphere the volume is uniformly bounded and hence the same
multiple of $\cos r$, up to a fixed constant, suffices in $C^1$.
The examples giving the upper bound are small even in $C^{2,\alpha}$.

We next give an estimate which also applies as $r$ tends to zero.
Here our purpose is to allow large deformations. We fix
$0<\alpha<1$ and
define, for a symmetric two-tensor $h$,
\begin{equation}\label{eq:weighted-norm}
 \|h\|_{2,\alpha;r}
 =\sum_{j=0}^2 a^j\|\nbar^j h\|_{C^0}
       +a^{2+\alpha}[\nbar^2h]_\alpha .
\end{equation}
All norms are taken with respect to $\gbar$, and parallel
transport for $\gbar$ is used in the H\"older seminorm.
For example, a bound $A$ in \eqref{eq:weighted-norm} gives
$\|\nbar h\|_\infty\leq A/a$ and
$\|\nbar^2h\|_\infty\leq A/a^2$. These factors record the
dependence of the derivative estimates on the radius.
We shall also use the ordinary norm
\begin{equation}\label{eq:ordinary-norm}
 \|h\|_{C^{2,\alpha}(\gbar)}
 =\sum_{j=0}^2\|\nbar^jh\|_{C^0}
                           +[\nbar^2h]_\alpha.
\end{equation}
Since $0<a\leq1$, the two norms satisfy
\[
 a^{2+\alpha}\|h\|_{C^{2,\alpha}(\gbar)}
 \leq\|h\|_{2,\alpha;r}\leq\|h\|_{C^{2,\alpha}(\gbar)} .
\]
They are therefore uniformly equivalent as $r$ approaches the
hemisphere. The difference between them matters on small caps.

We set
\begin{equation}\label{eq:data-size}
 A_r(g)=\inf_{F\in\operatorname{Diff}_\partial(D_r)}
 \left\{\|F^*g-\gbar\|_{2,\alpha;r}
       +\|(F^*g)^{-1}-\gbar^{-1}\|_{C^0}\right\}.
\end{equation}
The inverse-metric term controls the smallest eigenvalue of the
metric when the deformation is large.

\begin{theorem}[Rigidity of geodesic balls]\label{thm:global-main}
Let $n\geq3$ and $0<\alpha<1$. There are constants
$A_0,\zeta>0$, depending only on $n,\alpha$, with the following
property. Let $0<r<\pi/2$, and let $g$ be a smooth metric on $D_r$
such that
\begin{enumerate}[label=(\alph*)]
\item $R[g]\geq n(n-1)$,
\item $g^T=\sin^2r\,\sigma$ on $\Sigma$,
\item $H_g\geq(n-1)\cot r$,
\item the deformation satisfies
\begin{equation}\label{eq:main-allowance}
                 A_r(g)<A_0\frac{\cos r}{\sin^\zeta r}.
\end{equation}
\end{enumerate}
Then there is a smooth diffeomorphism $F:D_r\to D_r$, equal to the
identity on $\Sigma$, such that $F^*g=\gbar$.

Moreover, there are $r_1<\pi/2$ and $C_1>0$, depending only on
$n,\alpha$, such that for $r_1<r<\pi/2$,
\[
 A_0\cos r
 \leq \inf\bigl\{A_r(g): g\text{ is admissible and nonround on }D_r\bigr\}
 \leq C_1\cos r .
\]
In particular, the order of the rigidity bound at the hemisphere
is sharp.
\end{theorem}

Thus, as we approach the hemisphere, a deformation of size less
than a sufficiently small multiple of $\cos r$ is trivial up to
a change of coordinates. For each such radius we also construct a
nonround metric of size at most a fixed multiple of $\cos r$.
The examples satisfy both curvature inequalities strictly.

At the other end of the interval, the right-hand side of
\eqref{eq:main-allowance} tends to infinity. The exponent $\zeta$
comes from our estimate for the metric in terms of the spinors.
It gives a sufficient radius for a prescribed deformation bound.
In view of the unrestricted small-cap theorem of Zhang and
Zhao~\cite{ZZ}, there is no claim of sharpness at this end.

For a prescribed bound $A>0$, let $s_A\in(0,1)$ be determined by
\begin{equation}\label{eq:radius-for-size}
 (1-s_A^2)^{1/2}=\frac{A}{A_0}s_A^\zeta,\qquad r_A=\arcsin s_A.
\end{equation}
The left side decreases strictly from one to zero and the right side
increases strictly from zero to $A/A_0$. Hence $s_A$ is unique. If
$g$ is admissible, $A_r(g)\leq A$, and $r<r_A$, the theorem applies.
Moreover,
\begin{equation}\label{eq:radius-size-asymptotics}
 r_A\sim(A_0/A)^{1/\zeta}\quad\text{as }A\to\infty,
 \qquad
 \frac\pi2-r_A\sim A/A_0\quad\text{as }A\downarrow0.
\end{equation}
Indeed, as $A\to\infty$, the defining equation gives
$s_A\leq(A_0/A)^{1/\zeta}\to0$ and hence
$s_A^\zeta/(A_0/A)=\sqrt{1-s_A^2}\to1$. Now use
$r_A/s_A\to1$. As $A\downarrow0$, we have
$\cos r_A\leq A/A_0$, so $s_A\to1$ and
$\sin(\pi/2-r_A)/(A/A_0)=s_A^\zeta\to1$.

If we use the ordinary $C^{2,\alpha}$ norm, we can dispense
with the separate bound on the inverse metric and give an explicit
power of $\sin r$.

\begin{corollary}[Unweighted $C^{2,\alpha}$ norm]\label{cor:unweighted}
Let $n\geq3$ and $0<\alpha<1$. There is $B_0=B_0(n,\alpha)>0$
such that a smooth admissible metric $g$ on $D_r$, $0<r<\pi/2$,
is isometric to the round metric by a diffeomorphism fixing the
boundary whenever
\begin{equation}\label{eq:unweighted-allowance}
 \inf_{F\in\operatorname{Diff}_\partial(D_r)}
        \|F^*g-\gbar\|_{C^{2,\alpha}(\gbar)}
                  <B_0\frac{\cos r}{\sin^2r}.
\end{equation}
The order $\cos r$ near the hemisphere is optimal in this norm as well.
\end{corollary}

The bound in \eqref{eq:unweighted-allowance} is of order $r^{-2}$
at the pole. The fixed boundary metric and the scalar-curvature
inequality give the required pointwise control on $g-\gbar$ when
$r^2\|\nbar^2(g-\gbar)\|_{C^0}$ is small. We prove this in
Lemma~\ref{lem:ordinary-second-derivative}.
The exponent two at the pole is a sufficient bound and is not
asserted to be optimal.

Let us explain the relation with the small-cap theorem
of Zhang and Zhao~\cite{ZZ}. On $r\geq r_{\mathrm{ZZ}}$, we have
\[
 A_{r,2n}(g)\leq C(n,r_{\mathrm{ZZ}}) A_r(g).
\]
Indeed, the volume is bounded and the weight on the first
derivative is at least $\sin r_{\mathrm{ZZ}}$. Apply these two
bounds to each pullback and then take the infimum. Thus for any
fixed $\zeta>0$, choosing $CA_0<\delta(\sin r_{\mathrm{ZZ}})^\zeta$
reduces the rigidity assertion of Theorem~\ref{thm:global-main}
on this interval to Theorem~\ref{thm:first-order} with
$r_0=r_{\mathrm{ZZ}}$ and $p=2n$. The same
argument applies to Corollary~\ref{cor:unweighted}, with
$C B_0<\delta\sin^2 r_{\mathrm{ZZ}}$. For smaller radii the
theorem of Zhang and Zhao gives rigidity without a size restriction.
The examples for the upper bound are small even in the ordinary
$C^{2,\alpha}$ norm. Our purpose in giving a separate spinor proof
on small caps is to construct the coordinates and estimate the
metric in them directly from the spinors. This part of the
argument does not use~\cite{ZZ}.

We now describe the quadratic form which gives the lower bound
near the hemisphere. Write $R=\pi/2$ and let $N$ be the outward
unit normal. The first variations of the scalar curvature and
the outward mean curvature at $\gbar$ are denoted by
\[
 Lh=\divg\divg h-\Delta\tr h-k\tr h,
 \qquad Mh=DH_{\gbar}(h),
\]
where $\Delta=\divg\nabla$. We use the norm
\[
 \mathcal H_r(h)^2
 =\int_{D_r}\left(|\nbar h|^2+a^{-2}|h|^2\right)dv_{\gbar}
\]
and write $\mathcal W$ for the space of $H^1$ symmetric two-tensors
whose tangential restriction to $\Sigma$ vanishes. Put
\[
 Z_r=\{h\in\mathcal W:\ \divg h=0,\ Lh=0,\ Mh=0\}.
\]
Here and below, if $h$ is only in $H^1$, the last two equations mean
that, for every $\varphi\in H^1(D_r)$,
\begin{equation}\label{eq:intro-weak}
 \int_{D_r}\!\bigl\{\langle d\tr h-\divg h,d\varphi\rangle
                    -k(\tr h)\varphi\bigr\}\,dv_{\gbar}
       +\langle h(N,\cdot)^T,d_\Sigma\varphi\rangle_\Sigma=0 .
\end{equation}
The last term pairs the $H^{1/2}$ trace with the tangential
derivative of $\varphi|_\Sigma$ in $H^{-1/2}$. For smooth $h$ the
left side is $\int_{D_r}\varphi Lh\,dv_{\gbar}
+2\int_\Sigma\varphi Mh\,d\sigma$. This formulation lets us impose
both equations without taking a boundary trace of $\nbar h$.

On the doubled spinor bundle, let $\Gamma$ be the parallel
Hermitian involution anticommuting with Clifford multiplication,
and let $\Phi$ be a unitary frame of round Killing spinors satisfying
$\nbar_X\Phi=-\ccl(X)\Phi/2$. Here $\ccl$ denotes round Clifford
multiplication. Write $m$ for the number of spinors in the frame
and put $Q_0=\Phi(o)^*\Gamma\Phi(o)$.
Let $D_g$ be the Dirac operator of $g$. For a matrix $\Psi$ of
$m$ spinor columns, define its scalar height by
$b_\Psi=m^{-1}\Re\tr(Q_0\Psi^*\Gamma\Psi)$, where the star denotes
the Hermitian adjoint.
For the reference frame this gives $b_\Phi=\cos s$, where $s$ is
the distance from $o$, as we verify in Section~\ref{sec:identity}.
We will use the Killing covariant derivative of $\Psi$, its difference
from $\Phi$ on the boundary, and the boundary operator $S$. Write
\[
 W=\nabla^K_g\Psi,\qquad \eta=\Psi|_\Sigma-\Phi,
 \qquad
 S=\Gamma\left(\mathcal A+\frac{k}{2}C-\frac{H_0}{2}\right).
\]
Here $\nabla^K_{g,X}=\nabla^g_X+\ccl_g(X)/2$ is the Killing
connection in the direction $X$, where $\nabla^g$ is the spin
connection and $\ccl_g$ denotes Clifford multiplication. On the
boundary $C$ is Clifford multiplication by the inward unit normal,
and $\mathcal A$ is the intrinsic boundary Dirac operator. We
compare the two boundary frames by the identification that fixes
tangent vectors and matches the unit normals.
The spinor identity involves the expression
\begin{equation}\label{eq:intro-energy}
 \mathscr P_r(g,\Psi)=
 \frac1m\Re\int_{D_r}\tr(Q_0W^*\Gamma W)\,dv_g
 -\frac1m\Re\int_\Sigma\tr(Q_0\eta^*S\eta)\,d\sigma,
\end{equation}
where the first integrand is summed over an orthonormal tangent
frame.

For a smooth tensor $h$ with $h^T=0$, take $g_t=\gbar+th$ and
$\Psi_t=\Phi+t\phi+o(t)$ in $C^1$. We use the positive symmetric
identification of orthonormal frames in the interior and match the
normals when taking the boundary difference. At $(\gbar,\Phi)$
both $W$ and $\eta$ vanish. Hence the coefficient of $t^2$ in
$\mathscr P_r(g_t,\Psi_t)$ depends only on $h$ and $\phi$. We denote
it by $P_r(h,\phi)$. For $H^1$ variations we use the continuous
extension of this quadratic expression. Indeed, the first variation
of $W$ is in $L^2$, while that of $\eta$ is in $H^{1/2}(\Sigma)$
and is paired with its image under $S$ in $H^{-1/2}(\Sigma)$.

If $\Psi_t$ solves the Dirac equation, its derivative satisfies
\[
 (D_{\gbar}-n/2)\phi=-D'_{\gbar}[h]\Phi ,
 \qquad D'_{\gbar}[h]=\left.\frac{d}{dt}\right|_{t=0}D_{\gbar+th}.
\]
For $h\in Z_r$ the value of $P_r(h,\phi)$ is the same for every
solution of this linearized equation. We denote this common value
by $P_r(h)$. In the proof we will have to pair $h$ with variations
which need not satisfy the two curvature equations. For this reason
we make a real-linear choice $h\mapsto\phi_r(h)$ of solutions on
all of $\mathcal W$ and write
\begin{equation}\label{eq:chosen-quadratic}
\begin{aligned}
 \widehat P_r(h)&=P_r(h,\phi_r(h)),\\
 \mathcal B_r(h,t)&=\tfrac12\bigl\{\widehat P_r(h+t)
                         -\widehat P_r(h)-\widehat P_r(t)\bigr\}.
\end{aligned}
\end{equation}
Thus $\widehat P_r$ agrees with $P_r$ on $Z_r$. Its values away
from $Z_r$ can depend on the choice of the incoming spinors.

\begin{theorem}[Positivity of the spinor quadratic term]
\label{thm:spinorquadratic}
For $0<r\leq R$ and smooth $h\in Z_r$, the coefficient $P_r(h,\phi)$
is independent of the solution $\phi$ of the linearized Dirac
equation. The resulting quadratic form $P_r$ extends continuously
to $Z_r$ in the $H^1$ norm. There is a constant $\gamma_n>0$
independent of the radius such that
\begin{equation}\label{eq:main-quadratic}
 P_r(h)\geq\gamma_n\cos r\,\mathcal H_r(h)^2,
             \qquad h\in Z_r,\qquad 0<r<R .
\end{equation}
For $r$ near $R$, including $R$, the solutions $\phi_r(h)$ in
\eqref{eq:chosen-quadratic} can be chosen so that
\[
 \|\phi_r(h)\|_{H^1}\leq C\|h\|_{H^1},\qquad
 \|\phi_r(h)-\phi_R(h)\|_{H^1}\leq C(R-r)\|h\|_{H^1}.
\]
Here we identify the caps by radial dilation and use the corresponding
orthonormal frames. With this choice, for every $z\in Z_R$,
\[
 \mathcal B_R(z,u\gbar)=0,\qquad
 \mathcal B_R(z,\mathcal L_V\gbar)=0
\]
whenever $u\in H^1_0(D_R)$ and $V\in H^2(TD_R)$ has trace $fN$
with $f\in H^{3/2}(\Sigma)$.
\end{theorem}

Let us first explain the local argument. Suppose that, in coordinates
fixing the boundary, $g$ is already sufficiently close to $\gbar$.
The change of coordinates in Section~\ref{lem:gauge} then allows us
to write the pulled-back metric as $\gbar+h$ with
$\operatorname{div}_{\gbar}h=0$. Since the induced boundary metric
is fixed, we also have $h^T=0$. To use \eqref{eq:main-quadratic},
we still need the two curvature equations $Lh=0$ and $Mh=0$. The
hypotheses give inequalities for the curvatures of $g$. They allow
both first variations to be nonzero. We therefore look for a
tensor $v$ with the same first variations as $h$,
\[
                         Lv=Lh,\qquad Mv=Mh.
\]
Then $z=h-v$ satisfies $Lz=Mz=0$. To construct $v$, we take a
conformal variation $u\gbar$ and allow the boundary to move in its
normal direction. The conformal factor changes the scalar curvature
by $L(u\gbar)=-k(\Delta+n)u$. If $f$ is the outward normal speed
of the boundary, the displacement changes the boundary metric by
$2f\cot r\,\gbar^T$. We therefore impose $u|_\Sigma=-2f\cot r$.
With this boundary condition the two changes in the induced metric
cancel, and we solve for $u$ and $f$ to obtain $Lv=Lh$ and $Mv=Mh$.
Finally, we subtract a Lie derivative generated by
a vector field vanishing on the boundary. This makes $v$ divergence
free and preserves its two curvature variations. Thus $z\in Z_r$,
and \eqref{eq:main-quadratic} applies.

What is the cost of subtracting $v$? We have
\[
             \widehat P_r(h)=P_r(z)+2\mathcal B_r(z,v)+\widehat P_r(v).
\]
The first term controls $\cos r\,\|z\|_{H^1}^2$ near the hemisphere.
If we estimated the mixed term simply by the product of the two
norms, absorbing it would leave a coefficient of order $1/\cos r$
in front of $\|v\|_{H^1}^2$. We would lose a power of $\cos r$.

At the equator the condition $u|_\Sigma=-2f\cot r$ reduces to
$u|_\Sigma=0$. Moreover, the normal displacement alone preserves
the induced metric to first order, since the equator is totally
geodesic. These are precisely the two variations in the last
assertion of Theorem~\ref{thm:spinorquadratic}. The first mixed term
vanishes by the linearized Dirac equation. To see the role of
the boundary values in the second one, let $\beta_z$ denote the
first variation of the height in the direction $z\in Z_R$.
For a vector field $V$ whose value on the equator is $fN$ we obtain
\[
 \mathcal B_R(z,\mathcal L_V\gbar)
     =-\frac14\left\langle M(\mathcal L_V\gbar),
                                     \beta_z|_\Sigma\right\rangle .
\]
Here $M(\mathcal L_V\gbar)=-(\Delta_\Sigma+k)f$.
Thus it would not suffice to know that the integral of $\beta_z$
over the equator vanishes. We add to the linearized spinor a
solution of the homogeneous Dirac equation obtained from a
harmonic function. This removes the part of $\beta_z|_\Sigma$
of mean zero. The remaining constant vanishes by the two
linearized curvature equations and the divergence condition.

For $r$ close to $R$ we compare the constrained tensor, the correction
and the pairing with their values at $R$. Each difference contributes
a factor $R-r$, comparable to $\cos r$. This gives the extra factor
in the mixed term and keeps the coefficient of the squared curvature
error bounded.

To apply this estimate we use the spinor $\Phi+\phi_r(h)$,
where $\phi_r(h)$ solves the linearized Dirac equation. The terms
of order zero and one in its Dirac equation cancel. The error
enters the integral identity quadratically. Thus we can work
entirely with the linearized equation in this part of the proof.
The height of this spinor is bounded below by $\cos r/2$ when
$\|h\|_{W^{1,p}}$ is sufficiently small compared with $\cos r$.
This allows us to absorb the error in the two curvature equations
against the integral of the curvature differences.

Let us now turn to the construction of the coordinates on a small
cap. Here we use an exact solution of the Dirac equation. Put
$P_+=(I+iC)/2$, the orthogonal projection onto the $+1$ eigenspace
of $iC$. We prescribe the corresponding component of the round
frame on the boundary. We state the estimate separately since
it does not require either curvature inequality.

\begin{proposition}[Recovery of the metric from the spinors]
\label{prop:reconstruction}
Let $n\geq3$, $0<r\leq\pi/2$ and $0<\alpha<1$. Put
\begin{equation}\label{eq:theta}
 \beta=\alpha/2,\qquad \theta=\frac{\alpha}{n+3+2\alpha}.
\end{equation}
Suppose $g$ is a smooth metric on $D_r$, $g^T=\gbar^T$, and
for some $K\geq2$,
\begin{equation}\label{eq:metric-budget}
 K^{-1}\gbar\leq g\leq K\gbar,\qquad
 \|g-\gbar\|_{2,\alpha;r}\leq K .
\end{equation}
Let $\Psi$ be a smooth spinor matrix satisfying
\[
 (D_g-n/2)\Psi=0,\qquad P_+\Psi|_\Sigma=P_+\Phi|_\Sigma .
\]
With $a=\sin r$ and $k=n-1$, set
\begin{equation}\label{eq:recovery-size}
 \cE=a+a^{1-n/2}\|\nabla^K_g\Psi\|_{L^2(D_r,g)}
            +a^{-k/2}\|\Psi-\Phi\|_{L^2(\Sigma)} .
\end{equation}
There are constants $C,\epsilon_1>0$ and $1\leq N_*<\infty$,
depending only on $n,\alpha$, such that if
$CK^{N_*}\cE^\theta\leq\epsilon_1$, there is a smooth
diffeomorphism $F$ of $D_r$, equal to the identity on $\Sigma$,
for which
\begin{equation}\label{eq:reconstruction-conclusion}
             \|F^*g-\gbar\|_{2,\beta;r}\leq CK^{N_*}\cE^\theta .
\end{equation}
\end{proposition}

The last two terms in $\cE$ are the $L^2$ norms of the Killing
derivative and the boundary difference after scaling to the
unit ball. We include $a$ since the Killing term of the
rescaled connection is $a\ccl(X)/2$ in the direction $X$. We use the spinors to construct a family
of almost parallel one-forms. Replacing these forms by
differentials gives the coordinate functions. To make the
coordinate map agree with the identity on the boundary, we
use the spinorial Gauss formula to estimate the full second
fundamental form from the boundary trace of $\nabla_g^K\Psi$
and the tangential derivatives of $\Psi-\Phi$.

For an admissible metric, the first spinor identity gives
$\cE\leq C_n a$. This is how the curvature assumptions enter the
estimate. Consequently the smallness condition reduces to
$CK^{N_*}a^\theta\leq\epsilon_1$ after increasing $C$. This gives
the choice $\zeta=\theta/N_*$ in Theorem~\ref{thm:global-main}.
Once the metric is close to round in these coordinates, we put
it in divergence gauge and use the spinor
$(1-\frac14\tr_{\gbar}h)\Phi$. We will see that its Dirac error
contributes a nonnegative term to the second variation. On the
limiting Euclidean ball the quadratic form controls all
divergence-free variations with $h^T=0$.

We derive the two spinor identities in Section~\ref{sec:identity}.
In Section~\ref{sec:positivity} we estimate the quadratic form on
the constraint space. Section~\ref{sec:rigidity} gives the correction
of the two curvature equations and the change of coordinates.
We prove Theorem~\ref{thm:first-order} in Section~\ref{sec:wp}.
We give the independent argument on small caps in Section~\ref{sec:reconstruction} and combine the radius
estimates in Section~\ref{sec:assembly}. Appendix~\ref{sec:angular-radial}
contains the radial calculations for the angular decomposition.

\section{The comparison spinors}\label{sec:identity}

We construct the comparison spinors and derive two integral identities.
The first controls the Killing derivatives and the boundary values
of the spinors in terms of the radius. The second relates a
quadratic expression in the spinors to the two curvature differences.
All the identities in this section hold for $0<r\leq\pi/2$.
Unless a measure is indicated, we integrate with respect to $dv_g$
in the interior and the fixed round measure $d\sigma$ on the boundary.

\subsection{The Killing connection and the boundary identities}

We first specify our conventions. Clifford multiplication is skew-Hermitian and satisfies
$\ccl(X)\ccl(Y)+\ccl(Y)\ccl(X)=-2g(X,Y)$. We work on the direct
sum of two copies of the complex spinor bundle. On this bundle the
Clifford multiplication, the Dirac operator, and the endomorphism
used below are given by
\[
 \ccl(X)=
 \begin{pmatrix}c(X)&0\\0&-c(X)\end{pmatrix},
 \qquad D=\begin{pmatrix}D_0&0\\0&-D_0\end{pmatrix},
 \qquad
 \Gamma=\begin{pmatrix}0&I\\I&0\end{pmatrix}.
\]
The rank of this bundle is $m=2^{1+\lfloor n/2\rfloor}$. With this choice the same formulas apply in every dimension.
Indeed, $\Gamma$ is parallel and Hermitian, and it anticommutes
with both $\ccl$ and $D$. We regard a collection of spinors as a
matrix whose columns are the individual spinors. The squared norm
of such a matrix is the sum of the squared norms of its columns.
We indicate the average over the columns by the factor $1/m$.

Consider the real Killing connection
$\nabla^K_X=\nabla_X+\ccl(X)/2$. It preserves the Hermitian
product because Clifford multiplication is skew-Hermitian. Its
curvature on the unit round sphere is
$-\tfrac14[\ccl(X),\ccl(Y)]+\tfrac14[\ccl(X),\ccl(Y)]=0$.
The first term is the curvature of the spin connection. The second
comes from the two added Clifford terms. The terms containing one
Clifford factor cancel by compatibility of the spin connection and
the vanishing torsion of the Levi-Civita connection. Since the cap is
simply connected, parallel transport extends an orthonormal basis at
the pole to a full unitary parallel frame, denoted by $\Phi$. The parallel equation and its Clifford contraction give
\[
              \nabla_X\Phi=-\tfrac12\ccl(X)\Phi,
              \qquad D\Phi=\tfrac n2\Phi.
\]
We denote the inward-pointing unit normal by $\nu$, set
$N=-\nu$ for the outward-pointing unit normal, and write
$C=\ccl(\nu)$. When comparing two metrics with the same induced
boundary metric, we use the isometry that fixes tangent vectors
and sends the reference unit normal to the new unit normal. Its
spinor lift identifies the two boundary spinor bundles. Under
this identification, $C$, $\Gamma$, and the intrinsic boundary
Dirac operator $\mathcal A$ remain fixed. The spinorial Gauss
formula and the Clifford relations then give
\begin{equation}\label{eq:boundary-dirac}
 \mathcal A=H/2-CD-\nabla_\nu,\qquad
 \mathcal AC=-C\mathcal A,\qquad
 \mathcal A\Gamma=\Gamma\mathcal A.
\end{equation}
We also write $A=\mathcal A$ when no ambiguity is possible.
Applying this formula to the reference Killing frame gives
\begin{equation}\label{eq:reference-boundary}
       (\mathcal A+kC/2-H_0/2)\Phi=0.
\end{equation}
We record the relation of $\Phi$ to a Euclidean parallel frame
$\Phi_0$ with the same initial basis at the center. Along each
radius identify the two ordinary spin bundles by parallel transport
from the center. At the boundary this is the identification with
the Euclidean sphere of radius $a=\sin r$ which matches the unit
normals and the unit angular vectors. In a radially parallel frame,
$\ccl(\partial_s)$ is constant along the radius. Integrating
$\nabla_{\partial_s}\Phi=-\ccl(\partial_s)\Phi/2$ gives
\[
 \Phi|_\Sigma=e^{rC/2}\Phi_0|_\Sigma
 =\left(\cos\frac r2\,I+\sin\frac r2\,C\right)\Phi_0|_\Sigma .
\]
Here we used $C=-\ccl(\partial_s)$ and $C^2=-I$. The Euclidean
Gauss formula gives $\mathcal A\Phi_0=k\Phi_0/(2a)$.

\subsection{Solving the Dirac equation}

The projections $P_\pm=(I\pm iC)/2$ give the local MIT bag
boundary conditions for the Dirac operator. They are orthogonal
projections since $C^*=-C$ and $C^2=-I$. Clifford multiplication
by a unit tangent vector interchanges their ranges, so each has
rank $m/2$.

We explain the ellipticity of these conditions, since we will
use the boundary estimates in two different norms. Freeze the
principal part at a boundary point in orthonormal coordinates and
let $t$ be inward normal distance. At a nonzero tangential
frequency $\xi$, the normal equation becomes
\[
 (C\partial_t+i\ccl(\xi))v=0,\qquad
 \partial_t v=|\xi|K_\xi v,\qquad K_\xi=\frac{iC\ccl(\xi)}{|\xi|}.
\]
Here and below Clifford multiplication by a covector means
multiplication by its metric dual. We have $K_\xi^*=K_\xi$,
$K_\xi^2=I$ and $K_\xi C=-CK_\xi$. Thus the solutions decaying
as $t\to\infty$ have initial values in the $-1$ eigenspace of
$K_\xi$, which has dimension $m/2$. If $P_+v=0$ on this
eigenspace, then $Cv=iv$. But $C$ carries the $-1$ eigenspace
to the $+1$ eigenspace, so $v=0$. By dimension, $P_+$ maps the
decaying space isomorphically onto its range. The same proof
works for $P_-$. This is the complementing condition for the
first-order boundary problem~\cite{ADN,BB}.

We prescribe the plus component of the reference frame and solve

\begin{equation}\label{eq:original-MIT}
       (D_g-n/2)\Psi=0,\qquad P_+\Psi=P_+\Phi.
\end{equation}
Under the assumptions \eqref{eq:admissible}, this problem has a
unique solution. We verify this by considering the homogeneous
problem and its adjoint. Since the spectral parameter is
real, Green's formula implies that a solution with $P_+\Psi=0$
has zero full boundary trace. The adjoint boundary condition is
given by the opposite projection, for which the same argument
applies. For a solution of $D_g\Psi=n\Psi/2$, the integrated
Lichnerowicz identity reads
\begin{equation}\label{eq:positive-reilly}
 \int_{D_r}\left(|\nabla^K\Psi|^2+
       \frac{R[g]-nk}{4}|\Psi|^2\right)dv_g
 =\int_\Sigma\left(
       \Re\langle\mathcal A\Psi,\Psi\rangle
                   -\frac{H_g}{2}|\Psi|^2\right)d\sigma .
\end{equation}
For a solution of the homogeneous boundary problem, the right-hand
side vanishes. The scalar-curvature assumption makes the terms on
the left nonnegative, so the solution is parallel for the Killing
connection. Its zero boundary value then makes it zero everywhere.
The same reasoning gives a trivial adjoint kernel. Elliptic
Fredholm theory therefore gives existence as well as uniqueness.
Near a round reference metric, Green's formula and boundary
uniqueness give the same invertibility statement, which persists
under sufficiently small changes of the coefficients.

\subsection{The energy estimate}

Let $\omega_r=|\Sigma|$ denote the area of the round boundary.
Define the mean squared norm of the comparison frame, its squared
boundary difference, and the complex boundary pairing by
\[
 \rho=m^{-1}|\Psi|^2,\qquad
 e=m^{-1}\int_\Sigma|\Psi-\Phi|^2,\qquad
 z=m^{-1}\sum_A\int_\Sigma
          \langle P_-\Phi_A,P_-\Psi_A\rangle .
\]
In the definition of $z$, the Hermitian product is taken to be
linear in its first argument. We also define
\[
 \cD=m^{-1}\int_{D_r}|\nabla^K\Psi|^2
       +\frac14\int_{D_r}(R[g]-nk)\rho
       +\frac12\int_\Sigma(H_g-H_0)\rho .
\]
Each term in this expression is nonnegative by
\eqref{eq:admissible}. The relation between this interior quantity
and the boundary difference is given by the following proposition.

\begin{proposition}[The energy identity]\label{prop:exact-identity}
Let $g$ be admissible in the sense of \eqref{eq:admissible}, and
let $\Psi$ solve \eqref{eq:original-MIT}. Then
\begin{equation}\label{eq:positive-balance}
 \cD+\frac{H_0}{2}e=k\Im z,\qquad
 e=\omega_r-2\Re z,\qquad |z|\leq\omega_r/2.
\end{equation}
In particular, the boundary difference and the interior quantity
satisfy
\begin{equation}\label{eq:unconditional-bounds}
       e\leq2\omega_r a^2,\qquad
       \cD\leq \frac{k\omega_r}{2a}(1-c)\leq C_n a^n.
\end{equation}
\end{proposition}

\begin{proof}
Green's formula gives $\|P_+\psi\|_2^2=\|P_-\psi\|_2^2$ on
$\Sigma$ for each solution of the Dirac equation with real
eigenvalue $n/2$. Apply this first to the round Killing spinor
$\Phi_A$. Since $|\Phi_A|=1$, its two squared boundary norms
sum to $\omega_r$, so each equals $\omega_r/2$. Now apply the
same formula to $\Psi_A$. Its prescribed plus component agrees
with $P_+\Phi_A$, hence $\|P_\pm\Psi_A\|_2^2=\omega_r/2$.
Expanding the squared boundary difference and then applying the
Cauchy--Schwarz inequality gives the last two assertions in
\eqref{eq:positive-balance}.

To obtain the first identity, write $\eta=\Psi-\Phi$ on
$\Sigma$. The prescribed boundary value gives $P_+\eta=0$ and
hence $C\eta=i\eta$. Moreover, the quadratic $\mathcal A$
pairing of $\eta$ vanishes, since $\mathcal A$ interchanges the
two projections. After separating $H_g-H_0$ in
\eqref{eq:positive-reilly}, the boundary operator is
$\mathcal A-H_0/2$. Its pairing with $\Phi$ alone has zero real
part by \eqref{eq:reference-boundary}. Its pairing with $\eta$
alone gives $-H_0e/2$ after summing and dividing by $m$. By
self-adjointness the two mixed terms give
\[
 \cD+\frac{H_0}{2}e
 =-\frac{k}{m}\Re\sum_A\int_\Sigma
               \langle C\Phi_A,\eta_A\rangle\,d\sigma
 =-k\Re\bigl(i(z-\omega_r/2)\bigr)=k\Im z .
\]
Indeed, only $P_-\Phi_A$ pairs with $\eta_A$, and $C$ acts
on this subspace by $i$.

For the estimates, set $d=2a\cD/k$. The first identity becomes
$d+ce=2a\Im z$. Using the remaining two assertions of
\eqref{eq:positive-balance}, we obtain
\[
       (d+ce)^2\leq a^2(2\omega_re-e^2).
\]
Here we use the two curvature inequalities in \eqref{eq:admissible}.
They imply $\cD\geq0$, so $d\geq0$ and the left side is at least
$c^2e^2$. It follows that $(c^2+a^2)e^2\leq2a^2\omega_re$. Using
$c^2+a^2=1$, we obtain $e\leq2\omega_ra^2$.
Completing the square in the preceding inequality gives
\[
 (e+cd-a^2\omega_r)^2+a^2(d+c\omega_r)^2
                                      \leq a^2\omega_r^2.
\]
The second square gives $d\leq\omega_r(1-c)$.
Substituting $\omega_r=|\mathbb S^k|a^k$ and
$1-c=a^2/(1+c)$ proves \eqref{eq:unconditional-bounds}.
\end{proof}

\subsection{An identity involving the spherical height}

The preceding estimate gives control of the comparison spinors for
an admissible metric. For rigidity we use a second pairing. At the
round metric, its scalar value will be the height function
$b=\cos s$. The identities $\Hess b=-b\gbar$ and $b^2+|db|^2=1$ imply
that the endomorphism
\[
                  Q=(b+\ccl(db))\Gamma
\]
is a Hermitian involution which is parallel for $\nabla^K$.
Indeed, its ordinary covariant derivative is
$(db(X)-b\ccl(X))\Gamma$. The commutator with
$\ccl(X)/2$ has the opposite sign, so the two terms cancel in
the Killing covariant derivative. It follows that
$Q_0=\Phi^*Q\Phi$ is a constant Hermitian involution. Its action
on the reference frame gives the relations
\begin{equation}\label{eq:opposite-frame}
 \Gamma\Phi Q_0=(b-\ccl(db))\Phi,\qquad
 \Gamma\Phi Q_0|_\Sigma=(c-aC)\Phi.
\end{equation}
For two matrices of spinors, define the real pairing and its
associated scalar function by
\[
 q(U,V)=m^{-1}\Re\tr(Q_0U^*\Gamma V),\qquad
 b_\Psi=q(\Psi,\Psi).
\]
The pairing $q$ is real and symmetric. For the round Killing
frame, $b_\Phi=m^{-1}\Re\tr(b-\ccl(db))=b=\cos s$, since
Clifford multiplication by $db$ has zero trace. For the metric $g$,
$b_\Psi$ is the function obtained by using its comparison spinors
in the same pairing. It weights both curvature differences in the
following identity.

\begin{proposition}[The second spinor identity]\label{prop:dynamicidentity}
Let $(D_r,\bar g)\subset\mathbb S^n$ be the round cap of radius
$0<r\leq\pi/2$, with center $o$ and boundary $\Sigma$. Let $g$ induce
the round metric on $\Sigma$. Write $R[g]$ for its scalar curvature,
$H_g$ for its outward mean curvature, and $H_0=(n-1)\cot r$ for the
round value, taking mean curvature to be the sum of the principal
curvatures.

On the doubled spinor bundle let $\Gamma(u,v)=(v,u)$. Let $\Phi$ be
a unitary frame of $m$ round Killing spinors satisfying
$\nbar_X\Phi=-\ccl(X)\Phi/2$. Set $Q_0=\Phi(o)^*\Gamma\Phi(o)$,
where $*$ denotes the Hermitian adjoint.
Identify boundary spinors by matching tangent vectors and inward unit
normals. If $\mathcal A$ is the intrinsic boundary Dirac operator and
$C$ is Clifford multiplication by the inward unit normal, then
\[
 S=\Gamma\left(\mathcal A+\frac{n-1}{2}C-\frac{H_0}{2}I\right)
\]
is self-adjoint on $L^2(\Sigma)$ with domain $H^1(\Sigma)$ and
annihilates $\Phi|_\Sigma$. Here $I$ is the identity on boundary
spinors.

For a smooth matrix $\Psi$ of $m$ spinor columns, set
\[
 b_\Psi=\frac1m\Re\tr(Q_0\Psi^*\Gamma\Psi),\qquad
 \eta=\Psi|_\Sigma-\Phi|_\Sigma,\qquad
 W_i=\nabla^g_{e_i}\Psi+\tfrac12\ccl_g(e_i)\Psi,
\]
where $\{e_i\}_{i=1}^n$ is a local $g$-orthonormal frame,
$\nabla^g$ is the spin connection, and $\ccl_g$ is Clifford
multiplication. If $D_g\Psi=n\Psi/2$, where $D_g$ is the Dirac
operator of $g$, then for every such solution
\begin{equation}\label{eq:dynamicidentity}
\begin{aligned}
 \mathscr P_r(g,\Psi)
 &:=\frac1m\int_{D_r}\sum_{i=1}^n
       \Re\tr(Q_0W_i^*\Gamma W_i)\,dv_g
    -\frac1m\int_\Sigma\Re\tr(Q_0\eta^*S\eta)\,d\sigma\\
 &=-\frac14\int_{D_r}\bigl(R[g]-n(n-1)\bigr)b_\Psi\,dv_g
   -\frac12\int_\Sigma(H_g-H_0)b_\Psi\,d\sigma .
\end{aligned}
\end{equation}
Here $dv_g$ and $d\sigma$ are the volume measures of $g$ and its
induced boundary metric. The identity requires no boundary condition
on $\Psi$. For arbitrary smooth $\Psi$, set $Z=D_g\Psi-n\Psi/2$.
Then the curvature integrals in \eqref{eq:dynamicidentity} equal
\[
 \mathscr P_r(g,\Psi)
 +\frac1m\int_{D_r}\Re\tr(Q_0Z^*\Gamma Z)\,dv_g .
\]
\end{proposition}
\begin{proof}
Write $k=n-1$, and let $\nu$ denote the inward unit normal to
$\Sigma$. Thus $C=\ccl_g(\nu)$, while $H_g$ is computed with respect
to the outward unit normal $-\nu$. We use $D=D_g$ and
$\nabla=\nabla^g$ for the Dirac operator and the spin connection of
$g$. In boundary integrals we write $\Psi$ and $\Phi$ for their
restrictions to $\Sigma$.

We first verify the two assertions about the boundary operator
\[
 S=\Gamma\left(\mathcal A+\frac{k}{2}C-\frac{H_0}{2}I\right).
\]
The intrinsic boundary Dirac operator $\mathcal A$ is self-adjoint
and commutes with $\Gamma$. Hence $\Gamma\mathcal A$ is self-adjoint.
Clifford multiplication by the normal satisfies $C^*=-C$ and
$C\Gamma=-\Gamma C$, so
\[
 (\Gamma C)^*=C^*\Gamma=-C\Gamma=\Gamma C.
\]
Since $\Gamma$ is also self-adjoint, $S$ is a bounded self-adjoint
perturbation of $\Gamma\mathcal A$ and is therefore self-adjoint
on the same domain. To compute its action on the round Killing
frame, use the boundary formula \eqref{eq:boundary-dirac} for the
round metric. Since $D_{\bar g}\Phi=n\Phi/2$ and
$\nabla^{\bar g}_\nu\Phi=-C\Phi/2$, we obtain
\[
 \left(\mathcal A-\frac{H_0}{2}\right)\Phi
 =-CD_{\bar g}\Phi-\nabla^{\bar g}_\nu\Phi
 =-\frac{n}{2}C\Phi+\frac12 C\Phi
 =-\frac{k}{2}C\Phi.
\]
This gives $S\Phi=0$.

We now prove the integral identity for an arbitrary smooth spinor
matrix $\Psi$. Recall the real symmetric pairing
\[
 q(U,V)=\frac1m\Re\tr(Q_0U^*\Gamma V),
 \qquad b_\Psi=q(\Psi,\Psi).
\]
The sign in the calculation comes from the way Clifford
multiplication acts in this pairing. Indeed, for any tangent vector
$X$, write $c_X=\ccl_g(X)$. Since $c_X^*=-c_X$ and
$c_X\Gamma=-\Gamma c_X$, we have
\[
 q(c_XU,V)
 =\frac1m\Re\tr(Q_0U^*c_X^*\Gamma V)
 =\frac1m\Re\tr(Q_0U^*\Gamma c_XV)
 =q(U,c_XV).
\]
In particular, if $X$ is a unit vector, then $c_X^2=-I$ gives
$q(c_X\Psi,c_X\Psi)=-b_\Psi$.

Let $e_1,\ldots,e_n$ be a local $g$-orthonormal frame, and write
$\nabla_i=\nabla_{e_i}$ and $c_i=\ccl_g(e_i)$. Set
\[
 W_i=\nabla_i\Psi+\frac12c_i\Psi,
 \qquad Z=D\Psi-\frac n2\Psi.
\]
Expanding the first expression and using $D=\sum_i c_i\nabla_i$
gives
\begin{align*}
 \sum_i q(W_i,W_i)
 &=\sum_i q(\nabla_i\Psi,\nabla_i\Psi)
   +\sum_i q(\nabla_i\Psi,c_i\Psi)
   +\frac14\sum_i q(c_i\Psi,c_i\Psi)\\
 &=\sum_i q(\nabla_i\Psi,\nabla_i\Psi)
   +q(D\Psi,\Psi)-\frac n4 b_\Psi.
\end{align*}
The second expression gives
\[
 q(Z,Z)=q(D\Psi,D\Psi)-nq(D\Psi,\Psi)+\frac{n^2}{4}b_\Psi.
\]
Adding these two equalities and using $n^2-n=nk$, we obtain the
pointwise identity
\begin{align*}
 &\sum_i q(W_i,W_i)+q(Z,Z)+\frac{R[g]-nk}{4}b_\Psi\\
 &\qquad=\sum_i q(\nabla_i\Psi,\nabla_i\Psi)
      +q(D\Psi,D\Psi)+\frac{R[g]}4b_\Psi-kq(D\Psi,\Psi).
\end{align*}

We next integrate the right-hand side. To keep track of the boundary
sign, let $U,V$ be any two smooth spinor matrices and define a vector
field $J$ by $g(J,X)=q(\ccl_g(X)U,V)$. At a point where the
orthonormal frame is normal, compatibility of $\nabla$ with Clifford
multiplication gives
\[
 \operatorname{div}_g J
 =\sum_i\bigl(q(c_i\nabla_iU,V)+q(c_iU,\nabla_iV)\bigr)
 =q(DU,V)+q(U,DV).
\]
Here we used that $\Gamma$ is parallel and $Q_0$ is constant.
The outward normal is $-\nu$, so the divergence theorem gives
\[
 \int_{D_r}\bigl(q(DU,V)+q(U,DV)\bigr)\,dv_g
 =-\int_\Sigma q(CU,V)\,d\sigma.
\]
We use this formula twice.

First take $U=D\Psi$ and $V=\Psi$. The Lichnerowicz formula
$D^2\Psi=\nabla^*\nabla\Psi+R[g]\Psi/4$ gives
\[
 \int_{D_r}\left(
 q(\nabla^*\nabla\Psi,\Psi)+\frac{R[g]}4b_\Psi
 +q(D\Psi,D\Psi)\right)\,dv_g
 =-\int_\Sigma q(CD\Psi,\Psi)\,d\sigma.
\]
Integration by parts in the connection Laplacian gives
\[
 \int_{D_r}q(\nabla^*\nabla\Psi,\Psi)\,dv_g
 =\int_{D_r}\sum_iq(\nabla_i\Psi,\nabla_i\Psi)\,dv_g
   +\int_\Sigma q(\nabla_\nu\Psi,\Psi)\,d\sigma.
\]
Moving the last integral to the right combines the two boundary
terms into $-q((CD+\nabla_\nu)\Psi,\Psi)$. By
\eqref{eq:boundary-dirac},
$-CD-\nabla_\nu=\mathcal A-H_g/2$ on boundary traces. Consequently,
\begin{multline*}
 \int_{D_r}\left(
   \sum_iq(\nabla_i\Psi,\nabla_i\Psi)+q(D\Psi,D\Psi)
   +\frac{R[g]}4b_\Psi\right)\,dv_g\\
 =\int_\Sigma q\!\left(\Psi,
       \left(\mathcal A-\frac{H_g}{2}\right)\Psi\right)\,d\sigma.
\end{multline*}

Next take $U=V=\Psi$. Symmetry of $q$ gives
\[
 2\int_{D_r}q(D\Psi,\Psi)\,dv_g
 =-\int_\Sigma q(C\Psi,\Psi)\,d\sigma.
\]
Thus the remaining term $-kq(D\Psi,\Psi)$ in the pointwise identity
contributes $+(k/2)q(C\Psi,\Psi)$ on the boundary. Substitution yields
\begin{equation}\label{eq:arbitrary-spinor}
\begin{aligned}
 &\int_{D_r}\left\{\sum_iq(W_i,W_i)+q(Z,Z)
               +\frac{R[g]-nk}{4}b_\Psi\right\}\,dv_g\\
 &\qquad=\int_\Sigma q\!\left(\Psi,
       \left(\mathcal A+\frac{k}{2}C-\frac{H_g}{2}\right)\Psi
                    \right)\,d\sigma .
\end{aligned}
\end{equation}

It remains to express the boundary integral in terms of
$\eta=\Psi-\Phi$. Separating $H_g-H_0$ and using the definition
of $S$, we have
\[
 q\!\left(\Psi,
   \left(\mathcal A+\frac{k}{2}C-\frac{H_g}{2}\right)\Psi\right)
 =\frac1m\Re\tr(Q_0\Psi^*S\Psi)-\frac{H_g-H_0}{2}b_\Psi.
\]
Since $S\Phi=0$, we have $S\Psi=S\eta$. On substituting
$\Psi=\Phi+\eta$ in the first factor, the only term still containing
$\Phi$ vanishes after integration. Indeed, $Q_0$ is constant and
Hermitian, so self-adjointness of $S$ gives
\[
 \Re\int_\Sigma\tr(Q_0\Phi^*S\eta)\,d\sigma
 =\Re\int_\Sigma\tr\bigl((S(\Phi Q_0))^*\eta\bigr)\,d\sigma
 =0,
\]
because $S(\Phi Q_0)=(S\Phi)Q_0=0$. Hence the integrated term
containing $S$ is precisely
$m^{-1}\Re\int_\Sigma\tr(Q_0\eta^*S\eta)\,d\sigma$.

Moving this term to the left of \eqref{eq:arbitrary-spinor} and
using the definition of $\mathscr P_r(g,\Psi)$, we conclude that
\[
 \mathscr P_r(g,\Psi)+\int_{D_r}q(Z,Z)\,dv_g
 =-\frac14\int_{D_r}(R[g]-nk)b_\Psi\,dv_g
  -\frac12\int_\Sigma(H_g-H_0)b_\Psi\,d\sigma.
\]
For a solution of $D_g\Psi=n\Psi/2$, we have $Z=0$, which gives
\eqref{eq:dynamicidentity}. The boundary trace of $\Psi$ was arbitrary
throughout the calculation.
\end{proof}

For a solution of $D_g\Psi=n\Psi/2$ we also have two pointwise
identities. As above, write $c_i=\ccl_g(e_i)$,
$\nabla_i=\nabla^g_{e_i}$ and $W_i=\nabla_i\Psi+c_i\Psi/2$ in
a local $g$-orthonormal frame. Define the vector field $v$ by
\[
 v_i=g(v,e_i)
     =\frac1m\Re\tr(Q_0\Psi^*c_i\Gamma\Psi).
\]
With $k=n-1$ and $\Delta_g=\operatorname{div}_g\nabla$ on functions,
we claim that
\begin{equation}\label{eq:bilinear-equations}
 \begin{aligned}
  (\Delta_g+n)b_\Psi
     &=2\sum_{i=1}^n q(W_i,W_i)
       +\frac{R[g]-nk}{2}\,b_\Psi,\\
  \operatorname{div}_g v&=-nb_\Psi.
 \end{aligned}
\end{equation}
Here $R[g]$ denotes the scalar curvature of $g$.

We first explain how Clifford multiplication enters the calculation.
Since $c_i^*=-c_i$ and $c_i\Gamma=-\Gamma c_i$, we have
\[
 q(c_iU,V)
 =\frac1m\Re\tr(Q_0U^*c_i^*\Gamma V)
 =\frac1m\Re\tr(Q_0U^*\Gamma c_iV)
 =q(U,c_iV).
\]
In particular, $v_i=-q(\Psi,c_i\Psi)$. Since $q$ is symmetric,
$\Gamma$ is parallel, and $Q_0$ is constant, differentiating
$b_\Psi=q(\Psi,\Psi)$ gives
\[
 e_i(b_\Psi)
 =2q(\nabla_i\Psi,\Psi)
 =2q(W_i,\Psi)-q(c_i\Psi,\Psi)
 =2q(W_i,\Psi)+v_i.
\]
Thus $v_i$ is precisely the term that remains in the first
derivative of $b_\Psi$ when the ordinary spin covariant derivative
is written in terms of the Killing covariant derivative.

We compute the divergence at an arbitrary point $x$. Choose the
orthonormal frame so that $\nabla^g_{e_i}e_j=0$ at $x$. Compatibility
of the spin connection with Clifford multiplication then gives
$\nabla_i(c_j\Psi)=c_j\nabla_i\Psi$ at this point. Differentiating
$v_i=-q(\Psi,c_i\Psi)$ and summing over $i$, we obtain
\begin{align*}
 \operatorname{div}_g v
 &=-\sum_{i=1}^n
    \bigl(q(\nabla_i\Psi,c_i\Psi)+q(\Psi,c_i\nabla_i\Psi)\bigr)\\
 &=-2q\left(\sum_{i=1}^n c_i\nabla_i\Psi,\Psi\right)
  =-2q(D_g\Psi,\Psi)
  =-nb_\Psi.
\end{align*}
In the second line we used the symmetry of $q$ and the Clifford
identity above. The last equality uses the Dirac equation.

It remains to compute $\Delta_g b_\Psi$. At the same point $x$,
differentiate $e_i(b_\Psi)=2q(\nabla_i\Psi,\Psi)$ once more and
sum over $i$. The product rule gives
\[
 \Delta_g b_\Psi
 =2\sum_{i=1}^n q(\nabla_i\Psi,\nabla_i\Psi)
  -2q(\nabla^*\nabla\Psi,\Psi),
\]
where $\nabla^*\nabla$ is the connection Laplacian. The minus sign
appears because $\nabla^*\nabla\Psi=-\sum_i\nabla_i\nabla_i\Psi$
in a normal frame at $x$. By the Lichnerowicz formula and the
Dirac equation,
\[
 \nabla^*\nabla\Psi
 =D_g^2\Psi-\frac{R[g]}4\Psi
 =\frac{n^2-R[g]}4\Psi.
\]
Consequently,
\[
 \Delta_g b_\Psi
 =2\sum_{i=1}^n q(\nabla_i\Psi,\nabla_i\Psi)
   +\frac{R[g]-n^2}{2}\,b_\Psi.
\]

We now express the first term on the right in terms of $W_i$.
Since $c_i^2=-I$, we have
$q(c_i\Psi,c_i\Psi)=q(\Psi,c_i^2\Psi)=-b_\Psi$. Expanding
$W_i=\nabla_i\Psi+c_i\Psi/2$ therefore gives
\begin{align*}
 \sum_{i=1}^n q(W_i,W_i)
 &=\sum_{i=1}^n q(\nabla_i\Psi,\nabla_i\Psi)
   +\sum_{i=1}^n q(\nabla_i\Psi,c_i\Psi)-\frac n4 b_\Psi\\
 &=\sum_{i=1}^n q(\nabla_i\Psi,\nabla_i\Psi)
   +q(D_g\Psi,\Psi)-\frac n4 b_\Psi\\
 &=\sum_{i=1}^n q(\nabla_i\Psi,\nabla_i\Psi)+\frac n4 b_\Psi.
\end{align*}
Substituting this into the formula for $\Delta_g b_\Psi$ and adding
$nb_\Psi$ to both sides, we obtain
\[
 (\Delta_g+n)b_\Psi
 =2\sum_{i=1}^n q(W_i,W_i)
  +\frac{R[g]-n^2+n}{2}\,b_\Psi.
\]
Since $n^2-n=nk$, this is the first identity
in \eqref{eq:bilinear-equations}.

For the round Killing frame, $W_i=0$ and $R[\bar g]=nk$, so the
first identity reduces to the familiar equation
$\Delta_{\bar g}b_\Phi=-nb_\Phi$ for the spherical height
$b_\Phi=\cos s$, where $s$ is the distance from the center.
For a general solution, the pairing $q$ is indefinite, and
$\sum_iq(W_i,W_i)$ can have either sign. Thus the scalar-curvature
bound $R[g]\geq nk$ alone does not give a maximum-principle
estimate for $b_\Psi$. We instead estimate the integral of this
term together with the boundary contribution in
\eqref{eq:dynamicidentity}.

\subsection{The linearized spinor equations}\label{sec:linearized-spinors}

Let $g_t$ be a smooth family with $g_0=\gbar$ and
$g_t^T=\gbar^T$ on $\Sigma$. Identify the spinor bundles by the
positive symmetric map between orthonormal frames. Let $\Psi_t$
be differentiable at zero with $\Psi_0=\Phi$, and put
\[
 h=\dot g_0,\qquad \tau=\tr_{\gbar}h,\qquad \phi=\dot\Psi_0.
\]
For the pointwise differentiation of the equations we take the
spinor variation in $C^2$ in the space variables. To compute the
quadratic coefficient itself, differentiability in $C^1$ suffices.
All dots below denote derivatives at $t=0$.

We first compute the variation in the interior. Fix a point and
choose a $\gbar$-orthonormal frame $e_1,\ldots,e_n$ which is normal
at that point. Write $c_i=\ccl(e_i)$, and sum over repeated frame
indices. The positive symmetric identification takes $e_i$ to the
$g_t$-orthonormal vector
\[
 e_i(t)=e_i-\frac t2h_{ij}e_j+O(t^2).
\]
Indeed, the first variation of $g_t(e_i(t),e_j(t))$ is
$h_{ij}-h_{ij}/2-h_{ji}/2=0$. In the corresponding spinor
identification, Clifford multiplication by $e_i(t)$ is represented
by the fixed matrix $c_i$.

To differentiate the spin connection, we first differentiate the
Levi-Civita connection coefficients in this moving frame. For fixed
vector fields, differentiation of the Koszul formula gives
\[
 2\left\langle
   \left.\frac{d}{dt}\right|_0\nabla^{g_t}_{e_i}e_j,e_\ell
 \right\rangle_{\gbar}
 =\nbar_i h_{j\ell}+\nbar_j h_{i\ell}-\nbar_\ell h_{ij}.
\]
In the moving frame there is also the derivative of $e_j(t)$.
At the chosen point this contributes
$\langle\nbar_i\dot e_j,e_\ell\rangle=-\nbar_i h_{j\ell}/2$.
The terms from varying the metric in the inner product, the direction
$e_i(t)$, and the last vector $e_\ell(t)$ vanish there because the
reference frame is normal. Thus
\[
 \left.\frac{d}{dt}\right|_0
 g_t\bigl(\nabla^{g_t}_{e_i(t)}e_j(t),e_\ell(t)\bigr)
 =\frac12\bigl(\nbar_jh_{i\ell}-\nbar_\ell h_{ij}\bigr).
\]
In the spin connection, each such coefficient multiplies
$c_jc_\ell/4$. There is also a contribution from differentiating
the direction in which the spinor components are differentiated.
For the reference Killing frame this is
\[
 \nbar_{\dot e_i}\Phi
 =-\frac12h_{ij}\nbar_{e_j}\Phi
 =\frac14h_{ij}c_j\Phi.
\]
The Clifford term $c_i/2$ in the Killing connection is fixed in
the moving frame. We therefore obtain
\begin{equation}\label{eq:connection-first}
 \delta\nabla_i^K\Phi
 =\left(\Omega_i(h)+\frac14h_{ij}c_j\right)\Phi,
 \qquad
 \Omega_i(h)=\frac18
       \bigl(\nbar_jh_{i\ell}-\nbar_\ell h_{ij}\bigr)c_jc_\ell .
\end{equation}
Here $\delta\nabla_i^K\Phi$ is the derivative arising from the
metric alone. When the spinor also varies, its derivative contributes
the additional term $\nabla_i^K\phi$. Hence
\[
 w_i:=\dot W_i=\nabla_i^K\phi+\delta\nabla_i^K\Phi.
\]

We now contract \eqref{eq:connection-first} to compute the variation
of the Dirac operator. Since
$\sum_i c_i\nabla_i^K=D_{\gbar}-n/2$ and the $c_i$ are fixed under
the identification, we have
$\delta D_h\Phi=\sum_i c_i\,\delta\nabla_i^K\Phi$.
For the term without derivatives of $h$, symmetry gives
\[
 h_{ij}c_ic_j=\frac12h_{ij}(c_ic_j+c_jc_i)=-\tau I.
\]
For the derivative term, interchange $j$ and $\ell$ in the second
summand of $\Omega_i(h)$ and use
$c_\ell c_j=-c_jc_\ell-2\delta_{j\ell}I$. This gives
\[
 4\sum_i c_i\Omega_i(h)
 =\sum_{i,j,\ell}\nbar_jh_{i\ell}
       \bigl(c_ic_jc_\ell+\delta_{j\ell}c_i\bigr).
\]
Since $h_{i\ell}=h_{\ell i}$, we may average the triple product
over $i$ and $\ell$. The Clifford relations give
\[
 \frac12(c_ic_jc_\ell+c_\ell c_jc_i)
 =\delta_{i\ell}c_j-\delta_{ij}c_\ell-\delta_{j\ell}c_i.
\]
The last term cancels the $\delta_{j\ell}c_i$ in the preceding
display. The two remaining contractions are
$(\nbar_j\tau)c_j$ and $-(\nbar_i h_{i\ell})c_\ell$, respectively.
Thus, with $(\divg h)_\ell=\nbar_i h_{i\ell}$, we obtain
\[
 \delta D_h\Phi
 =-\frac{\tau}{4}\Phi
   +\frac14\ccl(d\tau-\divg h)\Phi.
\]
In particular, for $Z_t=(D_{g_t}-n/2)\Psi_t$, the linearized
Dirac equation is
\[
 \dot Z=(D_{\gbar}-n/2)\phi+\delta D_h\Phi=0.
\]

On the boundary we must compare the symmetric identification used
to define $\phi$ with the identification used to define $\eta$.
The latter fixes tangent vectors and carries the round inward unit
normal $\nu$ to the inward $g_t$-unit normal $\nu_t$. Choose
$e_1,\ldots,e_{n-1}$ tangent to $\Sigma$. Differentiating
$g_t(\nu_t,e_\alpha)=0$ and $g_t(\nu_t,\nu_t)=1$ gives
\[
 \langle\dot\nu,e_\alpha\rangle_{\gbar}=-h_{\nu\alpha},
 \qquad
 \langle\dot\nu,\nu\rangle_{\gbar}=-\frac12h_{\nu\nu}.
\]
The symmetric image of $\nu$, on the other hand, is
\[
 \nu-\frac t2h_{\nu\alpha}e_\alpha
     -\frac t2h_{\nu\nu}\nu+O(t^2).
\]
Thus the further rotation needed to reach $\nu_t$ sends $\nu$
in the direction $-h_{\nu\alpha}e_\alpha/2$. Since $h^T=0$,
the symmetric image of $e_\alpha$ is
$e_\alpha-th_{\nu\alpha}\nu/2+O(t^2)$. The same rotation sends it
back to $e_\alpha$, as required by the boundary identification.

Recall that $C=\ccl(\nu)$. On spinors the generator of this
rotation is $B_h=h_{\nu\alpha}c_\alpha C/4$. Indeed, its
commutators with Clifford multiplication are
\[
 [B_h,C]=-\frac12h_{\nu\alpha}c_\alpha,\qquad
 [B_h,c_\beta]=\frac12h_{\nu\beta}C,
\]
which give precisely the normal and tangential variations just
computed. To express a spinor in the boundary-adapted frame, we
apply the \emph{inverse} spin rotation to its components in the
symmetric frame. Consequently its boundary components are
\[
 (I-tB_h)(\Phi+t\phi|_\Sigma)+o(t)
 =\Phi+t(\phi|_\Sigma-B_h\Phi)+o(t).
\]
Subtracting the fixed reference trace gives
\begin{equation}\label{eq:boundaryrotation}
 B_h=\frac14h_{\nu\alpha}c_\alpha C,\qquad
 \dot\eta=\phi|_\Sigma-B_h\Phi.
\end{equation}

Suppose now that $\dot Z=0$. We derive the three equations for $w$
before using them in the quadratic expression. First, for every $t$,
the Clifford contraction of $W$ is $Z_t$, since
\[
 \sum_i c_i W_i=D_{g_t}\Psi_t+\frac12\sum_i c_i^2\Psi_t
                =(D_{g_t}-n/2)\Psi_t.
\]
Differentiation gives $\sum_i c_iw_i=\dot Z=0$.

For the interior equation, expand the connection Laplacian in a
normal frame. Since $\nabla_i^K=\nabla_i+c_i/2$ and $c_i^2=-I$,
\[
 (\nabla^K)^*\nabla^K
 =\nabla^*\nabla-D+\frac n4
 =D^2-D+\frac{n-R[g]}4,
\]
where the second equality is the Lichnerowicz formula. Factoring
the terms containing $D$, we obtain, for any spinor matrix,
\[
 (\nabla^K)^*W
 =\left(D+\frac n2-1\right)Z-\frac{R[g]-nk}{4}\Psi.
\]
At the round metric, $W=Z=0$ and $R[\gbar]=nk$. Thus differentiating
the adjoint on the left gives zero because it acts on $W=0$.
On the right, the derivative of the first term is
$(D_{\gbar}+n/2-1)\dot Z=0$. The only surviving term is
$-(Lh)\Phi/4$, where $Lh$ is the first variation of scalar curvature.

For the boundary equation, recall that $N=-\nu$ is the outward
unit normal. The boundary formula \eqref{eq:boundary-dirac} gives
\[
 \begin{aligned}
 W_N
 &=-\nabla_\nu\Psi-\frac12C\Psi\\
 &=\left(\mathcal A-\frac{H_g}{2}\right)\Psi
       +CD_g\Psi-\frac12C\Psi\\
 &=\left(\mathcal A+\frac{k}{2}C-\frac{H_g}{2}\right)\Psi+CZ.
 \end{aligned}
\]
In the boundary-adapted identification, $\mathcal A$ and $C$ are
fixed, and the derivative of the spinor trace is $\dot\eta$.
On the left, the variation of $N$ is paired with $W=0$ and hence
makes no contribution. Differentiating, using $\dot Z=0$ and
$\Gamma S=\mathcal A+kC/2-H_0/2$, gives
$w_N=\Gamma S\dot\eta-(Mh)\Phi/2$, where $Mh$ is the first
variation of outward mean curvature. We have therefore proved
\begin{equation}\label{eq:linear-spinor-system}
 \sum_i c_iw_i=0,\qquad
 (\nabla^K)^*w=-\frac14(Lh)\Phi,\qquad
 w_N=\Gamma S\dot\eta-\frac12(Mh)\Phi.
\end{equation}

We now compute the coefficient of $t^2$ for an arbitrary first
variation, without imposing $\dot Z=0$. Since $\Phi$ is parallel
for the round Killing connection and $\eta_0=0$, we have
\[
 W_i(t)=tw_i+o(t),\qquad
 \eta_t=t\dot\eta+o(t).
\]
The first expansion holds in $C^0$ and the second in $C^1$, so
we can also apply the first-order operator $S$ to the second one.
Each pairing is quadratic. Its coefficient of $t^2$ is obtained
by inserting $w_i$ and $\dot\eta$ and evaluating the coefficients
and measures at the round metric. For example,
$dv_{g_t}=(1+t\tau/2+O(t^2))\,dv_{\gbar}$, so its first variation
multiplies an integrand already of order $t^2$. The boundary
measure is fixed because $g_t^T=\gbar^T$. We obtain
\begin{equation}\label{eq:quadraticdefinition}
 P_r(h,\phi)
 =\int_{D_r}\sum_i q(w_i,w_i)\,dv_{\gbar}
  -\frac1m\Re\int_\Sigma\tr(Q_0\dot\eta^*S\dot\eta)\,d\sigma .
\end{equation}

Finally, suppose $Lh=Mh=0$, and keep the metric path $g_t$ fixed.
We show exactly which quadratic coefficient is independent of
$\phi$. Write $\ddot R$ and $\ddot H$ for the second derivatives
of $R[g_t]$ and $H_{g_t}$ at $t=0$. The two curvature differences
have zero constant and linear terms, so
\[
 R[g_t]-nk=\frac{t^2}{2}\ddot R+O(t^3),\qquad
 H_{g_t}-H_0=\frac{t^2}{2}\ddot H+O(t^3).
\]
Since $b_{\Psi_t}=b_\Phi+O(t)$, replacing it by $b_\Phi$ in
these two curvature integrals introduces an error of order $t^3$.
On the other side, $Z_0=0$ gives
$q(Z_t,Z_t)=t^2q(\dot Z,\dot Z)+o(t^2)$. Comparing the
coefficients of $t^2$ in Proposition~\ref{prop:dynamicidentity}
for an arbitrary spinor matrix now gives
\begin{equation}\label{eq:constrained-coefficient}
 P_r(h,\phi)+\int_{D_r}q(\dot Z,\dot Z)\,dv_{\gbar}
 =-\frac18\int_{D_r}\ddot R\,b_\Phi\,dv_{\gbar}
  -\frac14\int_\Sigma\ddot H\,b_\Phi\,d\sigma .
\end{equation}
The right-hand side depends only on the metric path. Thus on the
constraint space we may compute this coefficient with any convenient
first spinor variation $\phi$, provided we retain the displayed
$q(\dot Z,\dot Z)$ term. For a solution of the linearized Dirac
equation, $\dot Z=0$ and the coefficient is $P_r(h,\phi)$ itself.
For exact Dirac solutions $Z_t$ vanishes for every $t$. Notice
that the argument has used $h^T=0$ and $Lh=Mh=0$ but no
divergence condition. We will use the notation $P_r(h)$ for this
common coefficient also before imposing the divergence condition.

\section{Positivity of the quadratic form}\label{sec:positivity}

Gong and Wei~\cite{GW} proved positivity on the constraint space
for each fixed proper cap. Here we need to compare the quadratic
term with the full $H^1$ norm as the radius varies. In particular,
we have to determine how much is lost as the cap approaches the
hemisphere. In the scalar case the first change of coordinates
divides by $\cos s$. We can use it to compute the quadratic
form for each fixed $r$, but this division becomes a problem
when we try to estimate the norm. A second change of coordinates
will allow us to estimate all the modes with the same constant
and to use $\cos s\geq\cos r$ just once.

For the radial calculations write
\[
 a_s=\sin s,\qquad b_s=\cos s,\qquad q_s=\cot s,
 \qquad a=\sin r,\qquad c=\cos r.
\]
Throughout this section, norms and derivatives are taken with
respect to $\gbar=ds^2+a_s^2\sigma$. We denote the scalar-curvature
and mean-curvature variations by $Lh=DR_{\gbar}(h)$ and
$Mh=DH_{\gbar}(h)$. The normal $N=\partial_s$ points outward,
while $C=\ccl(-N)$ denotes Clifford multiplication by the inward
normal. With these conventions, the estimate is as follows.

\begin{proposition}[Positivity of the quadratic form]\label{prop:quadraticbound}
There is a constant $\gamma_n>0$, independent of $r$, such that
for $0<r<\pi/2$ we have
\begin{equation}\label{eq:spinorquadratic-bound}
 P_r(h)\geq\gamma_n\cos r\,\mathcal H_r(h)^2,
 \qquad
 \mathcal H_r(h)^2=
 \int_{D_r}\bigl(|\nbar h|^2+a^{-2}|h|^2\bigr),
\end{equation}
whenever
\[
 h^T=0,\qquad \operatorname{div}_{\gbar}h=0,
 \qquad Lh=0,\qquad Mh=0.
\]
For smooth $h$ we use $P_r(h,\phi)$ for any solution $\phi$
of the linearized Dirac equation through $\Phi$. For $h\in H^1$ we use the continuous
extension of this coefficient and understand $Lh=Mh=0$ in the
sense of \eqref{eq:intro-weak}. In particular the lower bound is
uniformly positive relative to $\mathcal H_r(h)^2$ on every
interval $0<r\leq r_1<\pi/2$.
\end{proposition}

We prove the estimate for smooth tensors. For each fixed $r$,
Lemma~\ref{lem:weak-density} gives an approximation in $H^1$ by
smooth tensors satisfying the same constraints. By continuity,
the estimate then holds on the weak constraint space.

\subsection{The spinor identity and changes of coordinates}

Recall that the identity \eqref{eq:constrained-coefficient} allows
us to choose the first variation of the spinor freely if we keep
the term $q(\dot Z,\dot Z)$. We use it in two ways. First we
identify the form with the one in~\cite{GW}. Then we set the
spinor variation equal to zero to compute the form directly.

Write $b=\cos s$, so that $b=c$ on $\Sigma$.
For a metric inducing the round boundary metric, put
\[
 I(g)=\int_{D_r}b\bigl(R[g]-nk\bigr)\,dv_g
              +2c\int_\Sigma(H_g-H_0)\,d\sigma .
\]
Take a smooth $h\in Z_r$ and set $g_t=\gbar+th$. Since the curvature
differences and their first derivatives vanish at zero, the
derivatives of the measure make no contribution to the second
derivative of $I(g_t)$ at $t=0$. Using \eqref{eq:constrained-coefficient} with
$\dot Z=0$, followed by~\cite[Lemma~3.1, (3.2)]{GW}, gives
\[
 P_r(h)=-\tfrac18 D^2I_{\gbar}[h,h]=\tfrac14 Q(h),
\]
where $Q$ is the Brendle--Marques quadratic form in the
normalization of Gong and Wei.

We will remove some components of $h$ by a change of coordinates.
Suppose only that $h^T=0$ and $Lh=Mh=0$. Let $F_t$ be the flow
of a smooth vector field $V$ vanishing on $\Sigma$. The derivative
at zero of $F_t^*(\gbar+th)$ is $h+\mathcal L_V\gbar$. Since
$F_t$ fixes the boundary and $R[\gbar]$ is constant, this variation
again satisfies all three conditions. Pull back the spinor family
by the same flow, using the spin lift through the identity. The
two integrals defining $\mathscr P_r$ and the integral of
$q(Z,Z)$ are unchanged by this simultaneous pullback.
As $W=\eta=Z=0$ at $t=0$, the quadratic coefficient depends only
on the first variations. Independence of the spinor variation now
gives
\begin{equation}\label{eq:positivity-gauge}
 P_r(h+\mathcal L_V\gbar)=P_r(h)
 \quad\text{if }\ V|_\Sigma=0,\quad h^T=0,\quad Lh=Mh=0.
\end{equation}

\subsection{The quadratic term of the identity}

\begin{lemma}[The interior and boundary contractions]
Suppose $h$ is smooth, $h^T=0$ on $\Sigma$ and $Lh=Mh=0$.
In a $\gbar$-orthonormal frame write
\[
 \tau=\tr_{\gbar}h,\qquad
 \omega_i=\nbar_i\tau-\nbar_jh_{ji},\qquad
 B=\nbar_i h_{j\ell}\,\nbar_jh_{i\ell},\qquad
 U_i=h_{j\ell}\,\nbar_jh_{i\ell}.
\]
Thus $\omega$ and $U$ are one-forms. On $\Sigma$, let $x$ be the
tangential one-form given by $x(X)=h(N,X)$ for $X\in T\Sigma$.
Then the constrained quadratic coefficient is
\begin{equation}\label{eq:positivity-local-form}
\begin{aligned}
 16P_r(h)
 ={}&\int_{D_r}
 b\left(|\nbar h|^2-B-|h|^2+\tau^2-|\omega|^2\right)
 \,dv_{\gbar}\\
 &+\int_{D_r}\left\{
       -\langle db,d|h|^2\rangle
       +2\langle db,U\rangle
       +2\tau\langle db,\omega\rangle
       \right\}\,dv_{\gbar}\\
 &-\left(a-\frac{(k-1)c^2}{a}\right)
                         \int_\Sigma |x|^2\,d\sigma .
\end{aligned}
\end{equation}
All contractions are taken with $\gbar$. In particular, the formula
holds for arbitrary $\operatorname{div}_{\gbar}h$.
\end{lemma}

\begin{proof}
Take $g_t=\gbar+th$ and keep $\Psi_t=\Phi$ in the positive
symmetric identification. Since $\phi=0$, the coefficient for
this family is $P_r(h,0)$. To obtain $P_r(h)$ we must add the
Dirac term from \eqref{eq:constrained-coefficient}. Thus
\[
 P_r(h)=\int_{D_r}\left\{\sum_i q(w_i,w_i)+q(\dot Z,\dot Z)\right\}
           \,dv_{\gbar}
    -\frac1m\Re\int_\Sigma\tr(Q_0\dot\eta^*S\dot\eta)\,d\sigma .
\]
In a round orthonormal frame put $c_i=\ccl(e_i)$. The connection
variation \eqref{eq:connection-first} and its Clifford contraction
give
\begin{equation}\label{eq:positivity-first-variations}
\begin{aligned}
 w_i&=\left(\Omega_i+\tfrac14h_{ij}c_j\right)\Phi,\qquad
 \Omega_i=\tfrac18(\nbar_jh_{i\ell}-\nbar_\ell h_{ij})c_jc_\ell,\\
 \dot Z&=\sum_i c_iw_i
           =\tfrac14\bigl(-\tau I+\ccl(\omega)\bigr)\Phi .
\end{aligned}
\end{equation}
The term $\dot Z$ need not vanish for this choice of spinors.
We next evaluate the pairings. Write
$\tr_m(T)=m^{-1}\operatorname{Re}\tr(T)$. The identity
$\Phi Q_0\Phi^*=(bI+\ccl(db))\Gamma$ and cyclicity of the trace
give, for endomorphisms $P,Q$,
\[
 q(P\Phi,Q\Phi)
   =\tr_m\!\left((bI+\ccl(db))\Gamma P^*\Gamma Q\right).
\]
Two elementary trace rules will be used below. First, the trace
of a product of an odd number of Clifford vectors vanishes,
since conjugation by $\Gamma$ changes its sign. Second, the
Clifford relation and cyclicity give
\[
          \tr_m\bigl(\ccl(v)\ccl(w)\bigr)=-\langle v,w\rangle .
\]

For the first pairing put
\[
 F_{ij\ell}=\nbar_jh_{i\ell}-\nbar_\ell h_{ij},
 \qquad V_i=h_{ij}c_j .
\]
Then $4\Omega_i=\sum_{j<\ell}F_{ij\ell}c_jc_\ell$ and
$4w_i=(4\Omega_i+V_i)\Phi$. Both $4\Omega_i$ and $V_i$ are
skew-adjoint. The former commutes with $\Gamma$, while the
latter anticommutes with $\Gamma$. Consequently,
\[
\begin{aligned}
 16q(w_i,w_i)
 =\tr_m\!\left((bI+\ccl(db))
       \bigl(-(4\Omega_i)^2+V_i^2+[V_i,4\Omega_i]\bigr)\right),
\end{aligned}
\]
where $[P,Q]=PQ-QP$.

For $j<\ell$, the matrices $c_jc_\ell$ are orthonormal for the
normalized real Hilbert--Schmidt product. Indeed,
$(c_jc_\ell)^*(c_jc_\ell)=I$. For two distinct ordered pairs,
the product reduces, up to sign, to a product of two or four
distinct Clifford vectors. Conjugating by any one of those
vectors changes its sign, so its trace vanishes. It follows that
\[
\begin{aligned}
 \sum_i\tr_m\bigl(-(4\Omega_i)^2\bigr)
 &=\frac12\sum_{i,j,\ell}
       (\nbar_jh_{i\ell}-\nbar_\ell h_{ij})^2\\
 &=|\nbar h|^2
       -\sum_{i,j,\ell}\nbar_jh_{i\ell}\,\nbar_\ell h_{ij}
  =|\nbar h|^2-B .
\end{aligned}
\]
The last equality follows by relabeling the summed indices and
using $h_{ij}=h_{ji}$. Also $V_i^2=-\sum_jh_{ij}^2 I$, so
$\sum_i\tr_m(V_i^2)=-|h|^2$. Multiplying either square by
$\ccl(db)$ gives zero trace by the odd-product rule.

It remains to compute the commutator. Directly from
$c_jc_p+c_pc_j=-2\delta_{jp}I$,
\[
 [c_jc_\ell,c_p]
       =2\delta_{jp}c_\ell-2\delta_{\ell p}c_j .
\]
Since $F_{ij\ell}=-F_{i\ell j}$, this gives
\[
 [4\Omega_i,V_i]
 =\frac12 F_{ij\ell}h_{ip}[c_jc_\ell,c_p]
 =2F_{ij\ell}h_{ij}c_\ell .
\]
Its trace against $bI$ vanishes. Its contribution against
$\ccl(db)$, with the commutator in the order $[V_i,4\Omega_i]$,
is
\[
\begin{aligned}
 \sum_i\tr_m\bigl(\ccl(db)[V_i,4\Omega_i]\bigr)
 &=2(\nbar_\ell b)h_{ij}
              (\nbar_jh_{i\ell}-\nbar_\ell h_{ij})\\
 &=2\langle db,U\rangle-\langle db,d|h|^2\rangle .
\end{aligned}
\]
Indeed, $h_{ij}\nbar_jh_{i\ell}=U_\ell$ and
$2h_{ij}\nbar_\ell h_{ij}=\nbar_\ell|h|^2$.

For the second pairing in the interior, put
$P=-\tau I+\ccl(\omega)$. Then $\Gamma P^*\Gamma=P$, and hence
\[
 P^2=(\tau^2-|\omega|^2)I-2\tau\ccl(\omega).
\]
Taking the trace against $bI+\ccl(db)$ gives the two interior
identities
\begin{equation}\label{eq:positivity-clifford-traces}
\begin{aligned}
 16\sum_iq(w_i,w_i)
 &=b\bigl(|\nbar h|^2-B-|h|^2\bigr)
      -\langle db,d|h|^2\rangle+2\langle db,U\rangle,\\
 16q(\dot Z,\dot Z)
 &=b(\tau^2-|\omega|^2)+2\tau\langle db,\omega\rangle .
\end{aligned}
\end{equation}

Although the spinor was kept fixed in the interior identification,
its boundary representative varies with the unit normal. In a
tangential orthonormal frame $e_\alpha$, put $c_\alpha=\ccl(e_\alpha)$.
Since $h_{\nu\alpha}=-x_\alpha$, \eqref{eq:boundaryrotation} gives
\[
\begin{gathered}
 \dot\eta=-B_h\Phi=\tfrac14 x_\alpha c_\alpha C\Phi
                =\tfrac14 E\Phi,\\
 E=\gamma_\Sigma(x),\qquad
 \gamma_\Sigma(e_\alpha)=-Cc_\alpha=c_\alpha C .
\end{gathered}
\]
For brevity write $\gamma_\alpha=\gamma_\Sigma(e_\alpha)$ and
$q_r=c/a$. On the round boundary the shape operator is
$q_r\Id$. The spinorial Gauss formula applied to the round
Killing equation therefore gives
\[
 \nabla^\Sigma_\alpha\Phi
          =-\frac{q_r}{2}\gamma_\alpha\Phi
           -\frac12c_\alpha\Phi .
\]
Choose the tangential frame geodesic at the boundary point.
Since $\mathcal A=\sum_\alpha\gamma_\alpha\nabla^\Sigma_\alpha$,
differentiating $E\Phi$ gives
\[
 \mathcal A(E\Phi)
 =\left\{
    \gamma_\alpha\gamma_\beta\nabla^\Sigma_\alpha x_\beta
    -\frac{q_r}{2}\sum_\alpha\gamma_\alpha E\gamma_\alpha
    -\frac12\sum_\alpha\gamma_\alpha E c_\alpha
   \right\}\Phi .
\]
The boundary Clifford relation gives
$\gamma_\alpha E=-E\gamma_\alpha-2x_\alpha I$. Multiplying
by $\gamma_\alpha$ on the right and summing yields
\[
 \sum_\alpha\gamma_\alpha E\gamma_\alpha
       =kE-2\sum_\alpha x_\alpha\gamma_\alpha=(k-2)E .
\]
Also $c_\alpha=C\gamma_\alpha$, and $C$ commutes with
$\gamma_\alpha E$ since it anticommutes with each factor.
Therefore
$\sum_\alpha\gamma_\alpha E c_\alpha=(k-2)CE$. Using
$H_0=kq_r$, we obtain
\[
 \left(\mathcal A+\frac k2C-\frac{H_0}{2}\right)(E\Phi)
 =\left\{\gamma_\alpha\gamma_\beta\nabla^\Sigma_\alpha x_\beta
                     -(k-1)q_rE+CE\right\}\Phi .
\]

It remains to take the boundary trace. On $\Sigma$ we have $b=c$
and $\nabla b=-aN=a\nu$, so $\ccl(db)=aC$. Also $E^*=-E$
and $\Gamma E\Gamma=E$, since $E$ is a product of two ambient
Clifford vectors. Substituting $\dot\eta=E\Phi/4$ gives
\begin{multline*}
 \frac{16}{m}\operatorname{Re}\tr\bigl(Q_0(\dot\eta)^*S\dot\eta\bigr)\\
 =-\tr_m\!\left((cI+aC)E
   \left\{\gamma_\alpha\gamma_\beta\nabla^\Sigma_\alpha x_\beta
                    -(k-1)q_rE+CE\right\}\right).
\end{multline*}
The derivative term vanishes pointwise. Indeed, $C$ commutes
with $cI+aC$ and anticommutes with each of $E,\gamma_\alpha,
\gamma_\beta$. Conjugating their product by $C$ changes its
sign and preserves its trace. This proves the cancellation
without any integration by parts on $\Sigma$.

For the two remaining terms,
\[
 E^2=-|x|^2I,\qquad ECE=-CE^2=|x|^2C.
\]
Since $\tr_m(C)=0$ and $C^2=-I$, we have
$\tr_m(cI+aC)=c$ and $\tr_m((cI+aC)C)=-a$. The boundary
integrand is consequently
\[
 (k-1)q_r\,\tr_m\bigl((cI+aC)E^2\bigr)
       -\tr_m\bigl((cI+aC)ECE\bigr)
 =\left(a-(k-1)q_rc\right)|x|^2 .
\]
Integrating and using $q_r=c/a$ gives
\begin{equation}\label{eq:positivity-boundary-trace}
 \frac{16}{m}\operatorname{Re}\int_\Sigma
                \tr\bigl(Q_0(\dot\eta)^*S\dot\eta\bigr)\,d\sigma
 =\left(a-\frac{(k-1)c^2}{a}\right)
                       \int_\Sigma|x|^2\,d\sigma .
\end{equation}
The quadratic coefficient is the sum of the two interior
pairings minus this boundary pairing. Substitution gives
\eqref{eq:positivity-local-form}.
\end{proof}

\subsection{Angular decomposition and changes of coordinates}

We first separate the angular variables. This will allow us to
see which components of $h$ we can remove by a change of
coordinates fixing the boundary, even before we impose the
equations $Lh=Mh=0$. We use the angular decomposition of Gong
and Wei~\cite[Sections~3.1--3.3]{GW}. In the angular calculations
$D$ denotes the Levi-Civita connection of the unit sphere
$(\mathbb S^k,\sigma)$, and all angular inner products and
integrals are taken with respect to $\sigma$.

Let $Y$ be a real scalar spherical harmonic of degree $\ell$,
normalized by $\int_{\mathbb S^k}Y^2\,dv_\sigma=1$. Thus
\[
                  -\Delta_\sigma Y=\mu Y,\qquad
                  \mu=\ell(\ell+k-1).
\]
The trace-free part of its angular Hessian is
\[
                  Y^\circ=D^2Y+\frac{\mu}{k}Y\sigma,
\]
since $\tr_\sigma D^2Y=-\mu Y$. The scalar component belonging
to $Y$ has the form
\[
 h=u_0Y\,ds^2
   +v_0(ds\otimes dY+dY\otimes ds)
   +a_s^2\bigl(pY\sigma+zY^\circ\bigr),
\]
where $u_0,v_0,p,z$ depend only on $s$.

For the vector components we use coexact one-forms $W$ on
$\mathbb S^k$ satisfying
\[
 D^\alpha W_\alpha=0,\qquad
 -D^\alpha D_\alpha W=(\mu-1)W,\qquad
 \int_{\mathbb S^k}|W|^2\,dv_\sigma=1 ,
\]
where $\ell\geq1$. Since $k\geq2$, the sphere has no harmonic
one-forms, so every divergence-free one-form is coexact.
To see why $\mu-1$ occurs here, regard $W^\sharp$ as a tangent
vector field on $\mathbb S^k\subset\mathbb R^{k+1}$. At
$\xi\in\mathbb S^k$ its Euclidean derivative in the unit tangent
direction $e_\alpha$ is $D_{e_\alpha}W^\sharp-W_\alpha\xi$.
Differentiating once more in a geodesic frame and summing gives,
with $\Delta_\sigma$ acting on each Cartesian component,
\[
 \Delta_\sigma W^\sharp
    =D^\alpha D_\alpha W^\sharp-W^\sharp
                       -2(\divg_\sigma W)\xi .
\]
Thus for any divergence-free eigenform of $-D^\alpha D_\alpha$,
the nonzero Cartesian components of $W^\sharp$ are scalar
harmonics with eigenvalue one greater than the eigenvalue of
the one-form. Degree zero is excluded since a constant vector
tangent to the sphere at every point must vanish.

Write
\[
                  S(W)_{\alpha\beta}
                       =D_\alpha W_\beta+D_\beta W_\alpha .
\]
Its trace vanishes. The component belonging to $W$ consists of
a radial multiple of $ds\otimes W+W\otimes ds$ and a radial
multiple of $a_s^2S(W)$. The remaining tensor components have
the form $a_s^2t(s)T$, where $T$ is an angular symmetric tensor
satisfying
\[
                    \tr_\sigma T=0,\qquad
                    \operatorname{div}_\sigma T=0 .
\]

Let us see why these three families account for every component.
At fixed $s$, the radial component is a function on the sphere
and therefore has a scalar harmonic expansion. The mixed component
is a one-form. Its exact part is spanned by the $dY$. Since
$D^\alpha D_\alpha(dY)=D\Delta_\sigma Y+(k-1)dY$, the rough
Laplacian preserves the exact forms and, by self-adjointness,
their orthogonal complement. Its eigenforms on this complement
are precisely the coexact harmonics just described.

It remains to decompose the angular tensor. Its trace has a
scalar harmonic expansion. For its trace-free part, which we
denote temporarily by $J$, decompose the one-form
$\operatorname{div}_\sigma J$ into exact and coexact harmonics.

The tensors which produce these two parts of the divergence can
be found explicitly. Since $\operatorname{Ric}_\sigma=(k-1)\sigma$,
commuting angular derivatives gives
\[
\begin{aligned}
 D^\alpha Y^\circ_{\alpha\beta}
 &=D_\beta\Delta_\sigma Y+(k-1)D_\beta Y
                              +\frac{\mu}{k}D_\beta Y\\
 &=-\frac{k-1}{k}(\mu-k)D_\beta Y,\\
 D^\alpha S(W)_{\alpha\beta}
 &=D^\alpha D_\alpha W_\beta
         +D_\beta(D^\alpha W_\alpha)+(k-1)W_\beta\\
 &=-(\mu-k)W_\beta .
\end{aligned}
\]
Thus when $\ell\geq2$ we can recover the coefficients of
$Y^\circ$ and $S(W)$ by dividing the corresponding components
of $\operatorname{div}_\sigma J$ by the two nonzero factors
above. Subtracting these tensors leaves a trace-free tensor
of zero divergence.

There are two low degrees to check. At degree zero, $Y$ is
constant, so $dY=Y^\circ=0$. At degree one, $Y$ is the
restriction of a linear function and $D^2Y=-Y\sigma$, so again
$Y^\circ=0$. The missing degree-one divergence component is
automatically zero, since
\[
 \int_{\mathbb S^k}
   \langle\operatorname{div}_\sigma J,dY\rangle\,dv_\sigma
 =-\int_{\mathbb S^k}\langle J,D^2Y\rangle\,dv_\sigma
 =\int_{\mathbb S^k}Y\tr_\sigma J\,dv_\sigma=0.
\]
For a degree-one coexact harmonic, $\mu=k$, and the second
divergence identity gives
\[
 \int_{\mathbb S^k}|S(W)|^2\,dv_\sigma
 =-2\int_{\mathbb S^k}
      \langle W,\operatorname{div}_\sigma S(W)\rangle\,dv_\sigma
 =0 .
\]
Hence $W$ is Killing. In this case
\[
 \int_{\mathbb S^k}
     \langle\operatorname{div}_\sigma J,W\rangle\,dv_\sigma
 =-\frac12\int_{\mathbb S^k}\langle J,S(W)\rangle\,dv_\sigma=0.
\]
This explains precisely what disappears at degree one. The mixed
components belonging to $dY$ and to a Killing one-form $W$ are
still present.

We shall need orthogonality both in $L^2$ and after taking one
derivative. First observe that
\[
 \int_{\mathbb S^k}\langle dY,W\rangle\,dv_\sigma=0,\qquad
 \int_{\mathbb S^k}\langle Y^\circ,S(W)\rangle\,dv_\sigma
 =-2\int_{\mathbb S^k}
       \langle\operatorname{div}_\sigma Y^\circ,W\rangle\,dv_\sigma
 =0 .
\]
A transverse-trace-free tensor is orthogonal to $Y\sigma$ by
its trace condition, and to $D^2Y$ and $S(W)$ by integration
by parts using its divergence condition. These identities give
the angular $L^2$ orthogonality. To check the derivative terms
in \eqref{eq:positivity-local-form}, it is useful to record how
the angular derivatives of the three polar components enter.

Let $\widetilde e_A$ be an orthonormal frame for $\sigma$ and
put $e_0=\partial_s$, $e_A=a_s^{-1}\widetilde e_A$. In this
$\gbar$-orthonormal frame write $u=h_{00}$, $w_A=h_{0A}$ and
$J_{AB}=h_{AB}$. Here $J$ denotes the full tangential component.
The frame is parallel along the radial geodesics, so radial
differentiation acts on the coefficients alone. The warped product
connection gives
\[
\begin{aligned}
 (\nbar_Ah)_{00}
   &=a_s^{-1}D_Au-2q_s w_A,\\
 (\nbar_Ah)_{0B}
   &=a_s^{-1}D_Aw_B+q_s(u\sigma_{AB}-J_{AB}),\\
 (\nbar_Ah)_{BC}
   &=a_s^{-1}D_AJ_{BC}
              +q_s(\sigma_{AB}w_C+\sigma_{AC}w_B).
\end{aligned}
\]
For example, the two copies of $-q_s w_A$ in the first line
come from differentiating the two radial arguments of $h$.
A term with a single angular derivative therefore pairs $Du$
with an angular one-form, pairs $Dw$ with a symmetric tensor,
or involves a trace or a divergence. In the second case we use
\[
              \int_{\mathbb S^k}J^{AB}D_Aw_B\,dv_\sigma
            =-\int_{\mathbb S^k}
                    (\operatorname{div}_\sigma J)^B w_B\,dv_\sigma .
\]
Thus the divergence formulas above give the required
orthogonality for all such terms.

For terms with two angular derivatives, the contractions in
$|\nbar h|^2$ pair corresponding derivative indices. After
integration by parts they involve the angular rough Laplacian.
Writing $\Delta=D^AD_A$ for this operator, we have
\[
\begin{aligned}
 -\Delta(dY)&=(\mu-k+1)dY,
 &-\Delta(Y\sigma)&=\mu Y\sigma,\\
 -\Delta Y^\circ&=(\mu-2k)Y^\circ,
 &-\Delta S(W)&=(\mu-k-2)S(W).
\end{aligned}
\]
To check the last two identities, commute the derivatives on a
one-form $w$ using $[D_i,D_j]w_l=\sigma_{il}w_j-\sigma_{jl}w_i$.
When we commute derivatives on $D_iw_l$, the curvature acts
on both indices. Thus
\[
\begin{aligned}
 D^iD_i D_j w_l-D_j D^iD_i w_l
 &=D^i([D_i,D_j]w_l)+[D^i,D_j]D_iw_l\\
 &=(k-1)D_jw_l+2D_lw_j-2\sigma_{jl}D^iw_i .
\end{aligned}
\]
Adding the same equation with $j$ and $l$ interchanged gives
\[
 \Delta S(w)
    =S(\Delta w)+(k+1)S(w)-4(\operatorname{div}_\sigma w)\sigma .
\]
For $w=W$ the last term vanishes, giving the equation for $S(W)$.
For $w=dY$ we have $S(dY)=2D^2Y$, so
\[
       \Delta D^2Y=(2k-\mu)D^2Y+2\mu Y\sigma .
\]
Taking the trace-free part gives the equation for $Y^\circ$.
The rough Laplacian also preserves the transverse-trace-free
space by self-adjointness, so we choose an orthonormal eigenbasis
on that space.

The contraction $B$ interchanges two derivative indices. For
angular one-forms $w,\widetilde w$ and symmetric tensors
$J,\widetilde J$, the two crossed contractions reduce to
\[
\begin{aligned}
 \int_{\mathbb S^k}D_Aw_B\,D^B\widetilde w^A\,dv_\sigma
 &=\int_{\mathbb S^k}\bigl\{
   (\operatorname{div}_\sigma w)(\operatorname{div}_\sigma\widetilde w)\\
 &\qquad\quad {}-(k-1)\langle w,\widetilde w\rangle\bigr\}\,dv_\sigma,\\
 \int_{\mathbb S^k}D_AJ_{BC}\,D^B\widetilde J^{AC}\,dv_\sigma
 &=\int_{\mathbb S^k}\bigl\{
   \langle\operatorname{div}_\sigma J,
                        \operatorname{div}_\sigma\widetilde J\rangle\\
 &\qquad\quad {}-k\langle J,\widetilde J\rangle
   +(\tr_\sigma J)(\tr_\sigma\widetilde J)\bigr\}\,dv_\sigma .
\end{aligned}
\]
Indeed, integrate $D_A$ by parts and commute it past $D^B$.
The contracted curvature terms are $(k-1)\widetilde w_B$ and
$k\widetilde J_{BC}-\sigma_{BC}\tr_\sigma\widetilde J$,
respectively. A second integration by parts gives the displayed
divergence terms. All pairings on the right have already been
seen to vanish between different families. Finally, $db$ is
radial and the boundary term in \eqref{eq:positivity-local-form}
pairs only mixed components. This proves the orthogonality for
both $P_r$ and the full $H^1$ norm. Within each family we use
orthonormal harmonics, so distinct modes are orthogonal as well.

Before working with an individual mode we check that its
projection is smooth even at the center. Let $\mathcal P$ be the
angular projection onto one mode, keeping the radial, mixed and
tangential entries of that mode together. On any annulus the
orthogonality proved above gives
\[
 \|\mathcal P h\|_{H^1}^2+\|h-\mathcal P h\|_{H^1}^2
                                      =\|h\|_{H^1}^2 .
\]
The same holds for any finite sum of these projections.
Letting the inner radius decrease to zero shows that
$\mathcal P h$ and its first derivatives are square integrable
off the center. They give the weak derivatives across the center
as well. Indeed, if we cut a smooth test field off on a ball
of radius $\varepsilon$, the $L^2$ norm of the derivative of
the cutoff is $O(\varepsilon^{(n-2)/2})$, which tends to zero.

Put $\mathcal D=\nbar^*\nbar$. On an annulus the $L^2$ and
gradient orthogonalities give, for a smooth test tensor $\varphi$
supported there,
\[
 \int\langle\nbar\mathcal P h,\nbar\varphi\rangle
 =\int\langle\nbar h,\nbar\mathcal P\varphi\rangle
 =\int\langle\mathcal P\mathcal D h,\varphi\rangle .
\]
The same cutoff argument extends this equality across the center.
Applying it with $h$ replaced by $\mathcal D^j h$ shows that
$\mathcal D^j\mathcal P h=\mathcal P\mathcal D^j h$ is locally
in $L^2$ for every $j$. Interior elliptic regularity therefore
gives smoothness at the center. Near $\Sigma$ this follows
directly from the angular projections.

The divergence, trace and boundary variation formulas preserve
the angular families. In particular a single mode of a tensor
satisfying the constraints satisfies the same constraints.
The angular expansions converge in $H^1$ on each closed annulus
by the spherical eigenfunction expansion and the formulas for
the radial and angular derivatives. On an inner ball the squared
norm of the omitted modes is bounded by the squared norm of $h$
there, which tends to zero with the radius. This proves $H^1$
convergence on the entire cap.

\subsection{The scalar terms}

We now consider a scalar mode of degree $\ell\geq2$. We look for
a vector field
\[
                   V=\alpha(s)Y\,\partial_s
                         +\beta(s)\nabla_\sigma Y
\]
such that $h-\mathcal L_V\gbar$ has zero tangential component.
The radial part of $V$ differentiates $a_s^2$ in the tangential
metric and the angular part gives
$\mathcal L_{\nabla_\sigma Y}\sigma=2D^2Y$. Evaluating the Lie
derivative on the coordinate vectors gives
\begin{equation}\label{eq:positivity-scalar-gauge}
\begin{aligned}
 (\mathcal L_V\gbar)_{ss}&=2\alpha'Y,\\
 (\mathcal L_V\gbar)_{sA}&=(\alpha+a_s^2\beta')D_AY,\\
 a_s^{-2}(\mathcal L_V\gbar)^T
   &=2q_s\alpha Y\sigma+2\beta D^2Y\\
   &=\left(2q_s\alpha-\frac{2\mu}{k}\beta\right)Y\sigma
                                                +2\beta Y^\circ .
\end{aligned}
\end{equation}
Matching first the trace-free part and then the trace gives
\[
             \beta=\frac z2,\qquad
             \alpha=\frac{a_s}{2b_s}
                              \left(p+\frac{\mu}{k}z\right).
\]
Since $r<\pi/2$, we have $b_s>0$ throughout the cap. On $\Sigma$,
the condition $h^T=0$ gives $p(r)=0$ by taking the trace, and
then $z(r)=0$ because $Y^\circ$ is nonzero for $\ell\geq2$.
Thus $V|_\Sigma=0$.

Let us check what happens at the center. Since we use the Lie
derivative in the $H^1$ norm and in the quadratic form, it
suffices to approximate $V$ in $H^2$ by smooth fields vanishing
on $\Sigma$. The same observation applies to the vector modes.

In geodesic normal coordinates $x=s\xi$, $|\xi|=1$, write
$h=H_{ij}(x)\,dx^i\otimes dx^j$. Since $dx^i=\xi_i\,ds+s\,d\xi_i$,
the three polar components after rescaling are
\[
\begin{aligned}
 h_{ss}&=H_{ij}(s\xi)\xi_i\xi_j,\\
 a_s^{-1}h(\partial_s,\cdot)^T
     &=\frac{s}{a_s}H_{ij}(s\xi)\xi_i\,d\xi_j,\\
 a_s^{-2}h^T&=\left(\frac{s}{a_s}\right)^2
                         H_{ij}(s\xi)\,d\xi_i\otimes d\xi_j .
\end{aligned}
\]
Projecting onto the fixed harmonics shows that $u_0,v_0/a_s,p,z$
are smooth functions of the radial variable up to $s=0$.
Consequently $\alpha/s$ and $\beta$ are smooth there as functions
of $s$. The Cartesian components of $V$ are those of
$\alpha Y\xi+s\beta\nabla_\sigma Y$, where the angular gradient
is viewed as a vector tangent to the unit sphere in $\mathbb R^n$.
Each derivative of $\xi=x/|x|$ costs a factor of $s^{-1}$. Hence
\[
     |V|\leq Cs,\qquad |\partial V|\leq C,\qquad
     |\partial^2 V|\leq C/s .
\]
Here the constants may depend on the mode. Take a smooth cutoff
$\chi$ which vanishes on $[0,1]$ and equals one on $[2,\infty)$.
On $\varepsilon\leq s\leq2\varepsilon$, the terms from
differentiating $\chi(s/\varepsilon)V$ twice are bounded by
$C(s^{-1}+\varepsilon^{-1}+\varepsilon^{-2}s)\leq C'/s$.
Writing $V_\varepsilon=\chi(s/\varepsilon)V$, we obtain, for
$0<\delta<\varepsilon$,
\[
 \|V_\varepsilon-V_\delta\|_{H^2}^2
 \leq C\int_0^{2\varepsilon}(s^2+1+s^{-2})s^{n-1}\,ds
                                      \leq C'\varepsilon^{n-2}.
\]
Since $n\geq3$, the fields converge in $H^2$ and the limit
agrees with $V$ away from the center.

The Lie derivatives therefore converge in $H^1$. The interior
terms of \eqref{eq:positivity-local-form} are continuous in this
norm by Cauchy--Schwarz, and the boundary integral is continuous
by the trace theorem. Passing to the limit in
\eqref{eq:positivity-gauge} gives
$P_r(h)=P_r(h-\mathcal L_V\gbar)$. The reduced tensor is
\[
\begin{gathered}
 h-\mathcal L_V\gbar
   =uY\,ds^2+v(ds\otimes dY+dY\otimes ds),\\
 u=u_0-2\alpha',\qquad
 v=v_0-\alpha-a_s^2\beta' .
\end{gathered}
\]
In particular $u$ and $v/a_s$ are smooth functions of $s$
up to zero. On the punctured cap the two curvature constraints
still hold, and they hold weakly on the whole cap by the same
approximation.

\begin{proposition}[Positivity of the scalar terms]
Let $Y$ be a scalar spherical harmonic of degree $\ell\geq2$
with $\int_{\mathbb S^k}Y^2\,dv_\sigma=1$ and eigenvalue
$\mu=\ell(\ell+k-1)$. Suppose the reduced tensor
\[
 h=u(s)Y\,ds^2+v(s)(ds\otimes dY+dY\otimes ds)
\]
satisfies $Lh=0$ for $0<s<r$ and $Mh=0$ on $\Sigma$,
with $u$ and $v/a_s$ smooth on $[0,r]$. Put
\[
 \theta(s)=\mu v(s)-\frac{k}{2}a_sb_su(s),
 \qquad y(s)=b_s\theta(s).
\]
Then $y(r)=0$, and the quadratic form is given by
\begin{equation}\label{eq:positivity-scalar-factor}
 P_r(h)=\frac{k(k-1)}{4\mu(\mu-k)}
 \int_0^r a_s^{k-2}b_s
 \left\{(y')^2+
       \left(\frac{\mu+k-2}{a_s^2}+k-2\right)y^2\right\}\,ds .
\end{equation}
In particular, $P_r(h)\geq0$, with equality if and only if
$u=v=0$.
\end{proposition}

\begin{proof}
We first explain the choice of $\theta$. Its boundary value is
determined by the mean curvature constraint, and its derivative
determines $u$ through the scalar curvature constraint. Thus
both coefficients of $h$ can be recovered from this one function.

To shorten the radial calculations in this proof, write
$A=\sin s$, $b=\cos s$, and $q=\cot s$. Then
\[
 A'=b,\qquad b'=-A,\qquad q=\frac bA,\qquad
 q'=-\frac1{A^2},\qquad A^2+b^2=1 .
\]
Primes denote derivatives with respect to $s$. In our radially
parallel orthonormal frame, with $Y_\alpha=D_\alpha Y$ in the
unit-sphere frame, we have
\[
          h_{00}=uY,\qquad h_{0\alpha}=\frac vA Y_\alpha,
          \qquad h_{\alpha\beta}=0 .
\]
Substituting these entries in the formulas for the warped
product connection gives
\[
\begin{aligned}
 (\divg_{\gbar}h)_0 &= (u'+kqu-\mu v/A^2)Y,\\
 (\divg_{\gbar}h)_\beta
 &=\frac{v'-qv+(k+1)qv}{A}Y_\beta .
\end{aligned}
\]
Since $\tau=uY$, subtracting this divergence from $d\tau$
and returning to angular coordinates gives
\[
 \omega
 =\left(-kqu+\frac{\mu v}{A^2}\right)Y\,ds
                     +(u-v'-kqv)\,dY .
\]
Since the reference metric has $\operatorname{Ric}_{\gbar}=k\gbar$,
the scalar curvature variation is $Lh=-\operatorname{div}\omega-k\tau$.
For a one-form $f(s)Y\,ds+g(s)dY$, its divergence is
$(f'+kqf-\mu g/A^2)Y$. Applying this to $\omega$ yields
\[
 A^2Lh
 =\left\{kAbu'
       +[k(k+1)b^2+\mu-2k]u
       -2\mu[v'+(k-1)qv]\right\}Y .
\]
Put $\lambda_\ell=\mu-k=(\ell-1)(\ell+k)>0$. Differentiation of
$\theta=\mu v-kAbu/2$ gives
\[
 2\{\theta'+(k-1)q\theta\}
 =2\mu\{v'+(k-1)qv\}
   -kAbu'-k\{(k+1)b^2-1\}u .
\]
Comparison with the preceding display shows that
\[
              A^2Lh=\bigl(\lambda_\ell\,u-2\theta'-2(k-1)q\theta\bigr)Y .
\]

For the boundary constraint, consider the coordinate spheres
for $g_t=\gbar+th$. Their induced metric is $A^2\sigma$ for
every $t$, since the reduced tensor has zero tangential
component on every sphere. Differentiating the unit-length and
orthogonality conditions for the outward normal gives
\[
 \left.\frac{d}{dt}\right|_0N_t
       =-\frac{uY}{2}\partial_s-\frac{v}{A^2}\nabla_\sigma Y .
\]
Now $H_{g_t}$ is one half of the tangential trace of
$\mathcal L_{N_t}g_t$. The tangential part of
$\mathcal L_{\partial_s}h$ vanishes. The radial part of $N'_0$
therefore contributes $-kquY/2$, and its angular part contributes
$-v\Delta_\sigma Y/A^2=\mu vY/A^2$. Evaluating at $s=r$ gives
\[
                      Mh=\frac{\theta(r)}{a^2}Y .
\]
The two constraints are consequently equivalent to
\begin{equation}\label{eq:positivity-theta}
 u=\frac{2}{\lambda_\ell}\{\theta'+(k-1)q\theta\},\qquad
 v=\frac1\mu\left(\theta+\frac{k}{2}Abu\right),
 \qquad \theta(r)=0 .
\end{equation}
In particular, $y(r)=0$. At the center, $u=O(1)$ and $v=O(s)$
give $\theta=O(s)$ and $y=O(s)$.

It remains to compute the integral. The useful combination
is $w=A^{k-2}y$. Indeed, by \eqref{eq:positivity-theta},
\[
\begin{aligned}
 w'
 &=A^{k-2}b\bigl(\theta'+(k-2)q\theta\bigr)
                                      -A^{k-1}\theta\\
 &=\frac{\lambda_\ell}{2} A^{k-2}b\,u-A^{k-3}\theta .
\end{aligned}
\]
Thus the derivative of $w$ involves only $u$ and $\theta$.
In Appendix~\ref{sec:angular-radial} we carry out the contractions
in \eqref{eq:positivity-local-form} and obtain
\[
 4P_r(h)=\frac{k(k-1)}{\mu\lambda_\ell}\int_0^r
             \bigl\{bA^{2-k}(w')^2+\mu bA^{-k}w^2\bigr\}\,ds .
\]
This already gives positivity. The formula agrees with
Gong and Wei~\cite[Proposition~3.8, (3.30)]{GW} in the
normalization $Q=4P_r$. Indeed, their radial coefficients $u,v$
are $u/2,v$ in our notation, and their function $\theta$ equals
$-w$. Thus both squares in their formula agree with the ones above.

We now express the integral in terms of $y$. Write $\rho=A^{k-2}b$. Since
$w=A^{k-2}y$, the integrand inside the last display is
\[
            \rho\left\{\bigl(y'+(k-2)qy\bigr)^2
                                  +\frac{\mu}{A^2}y^2\right\}.
\]
The mixed term in the square is
\[
 2(k-2)\rho qyy'
     =\bigl((k-2)\rho qy^2\bigr)'-(k-2)(\rho q)'y^2 .
\]
Its primitive vanishes at $r$, since $y(r)=0$, and at the
center, since $\rho qy^2=O(s^{k-1})$. Finally,
\[
 \frac{(\rho q)'}{\rho}
     =\left((k-2)q-\frac{A}{b}\right)q+q'
     =(k-2)q^2-1-\frac1{A^2}.
\]
The coefficient of $y^2$ after integration by parts is therefore
\[
 \frac{\mu}{A^2}+(k-2)^2q^2
             -(k-2)\frac{(\rho q)'}{\rho}
       =\frac{\mu+k-2}{A^2}+k-2 .
\]
This proves \eqref{eq:positivity-scalar-factor}. All endpoint
calculations may be carried out first on $[\varepsilon,r]$ and
then passed to the limit using the bounds above.

Since $0<r<\pi/2$, the weight $a_s^{k-2}b_s$ is positive on
$(0,r)$, and the coefficient of $y^2$ is strictly positive
for $k\geq2$. Equality therefore forces $y=0$ throughout
$(0,r)$. It follows that $\theta=0$, and
\eqref{eq:positivity-theta} gives first $u=0$ and then $v=0$.
The converse follows immediately from the formula.
\end{proof}

\subsection{The vector terms and the remaining tensors}

\begin{proposition}[Positivity of the vector terms]
Let $W$ be a coexact one-form of degree $\ell\geq1$ on
$\mathbb S^k$, normalized by
\[
 \int_{\mathbb S^k}|W|_\sigma^2\,dv_\sigma=1,
 \qquad -D^\alpha D_\alpha W=(\mu-1)W,
 \qquad \mu=\ell(\ell+k-1).
\]
Consider a smooth vector component
\[
 h_0=v_0(s)(ds\otimes W+W\otimes ds)
                         +\sin^2s\,z(s)S(W)
\]
satisfying $h_0^T=0$ on $\Sigma$. For $\ell\geq2$, put
$v=v_0-\sin^2s\,z'$. For $\ell=1$, put $v=v_0$, since $W$ is
Killing and $S(W)=0$. Then the quadratic form is given by
\begin{equation}\label{eq:positivity-vector-factor}
 P_r(h_0)=\frac{\mu-k}{8}
              \int_0^r\cos s\,\sin^{k-4}s\,v^2\,ds .
\end{equation}
In particular, $P_r(h_0)\geq0$. For $\ell\geq2$, equality holds
if and only if the reduced coefficient $v$ vanishes identically.
For $\ell=1$, the quadratic form vanishes identically.
\end{proposition}

\begin{proof}
The linearized curvature constraints are automatic here.
Indeed, $\tr_{\gbar}h_0=0$, and taking the divergence in
angular coordinates gives
\[
\begin{aligned}
 (\operatorname{div}_{\gbar}h_0)_s
   &=\frac{v_0}{\sin^2s}\operatorname{div}_\sigma W
                       -z\cot s\,\tr_\sigma S(W)=0,\\
 (\operatorname{div}_{\gbar}h_0)_\alpha
   &=\bigl(v_0'+k\cot s\,v_0\bigr)W_\alpha
                    +zD^\beta S(W)_{\beta\alpha}\\
   &=\bigl(v_0'+k\cot s\,v_0-(\mu-k)z\bigr)W_\alpha .
\end{aligned}
\]
This one-form has zero divergence, so $Lh_0=0$. Also $h_0(N,N)=0$
and the variation of the outward normal is
$N'=-v_0(r)W^\sharp/a^2$. Taking the tangential trace of the
variation of $\mathcal L_N\gbar$ gives
\[
  2Mh_0=\frac{(a_s^2z)'|_{s=r}}{a^2}\tr_\sigma S(W)
              -\frac{2v_0(r)}{a^2}\divg_\sigma W=0.
\]

Suppose first that $\ell\geq2$. We remove the tangential
component of $h_0$ by taking
\[
                         V=z(s)W^\sharp ,
\]
where the index of $W$ is raised using $\sigma$. Since $V$ is
tangential to the coordinate spheres, its Lie derivative has
components
\[
\begin{aligned}
 (\mathcal L_V\gbar)_{ss}&=0,\\
 (\mathcal L_V\gbar)_{s\alpha}
   &=\sin^2s\,\sigma_{\alpha\beta}
                       \partial_s(zW^\beta)
     =\sin^2s\,z'W_\alpha,\\
 (\mathcal L_V\gbar)_{\alpha\beta}
   &=\sin^2s\,z(D_\alpha W_\beta+D_\beta W_\alpha)
     =\sin^2s\,zS(W)_{\alpha\beta}.
\end{aligned}
\]
We have $z(r)=0$, since $h_0^T=0$ on $\Sigma$ and $S(W)$ is
nonzero for $\ell\geq2$. Hence $V$ vanishes on the boundary,
and subtraction gives
\[
 h=h_0-\mathcal L_V\gbar
   =v(ds\otimes W+W\otimes ds),\qquad
 v=v_0-\sin^2s\,z'.
\]

Projecting the rescaled mixed and tangential components onto
$W$ and $S(W)$, respectively, shows that $v_0/a_s$ and $z$ are smooth in $s$ up to zero.
In Cartesian coordinates $V=s z(s)W^\sharp(\xi)$, so the same
cutoff estimate as in the scalar case gives $V\in H^2\cap H^1_0$
and $P_r(h)=P_r(h_0)$. For $\ell=1$ the tensor already has this
form. In either case $v=O(s)$ and $v'=O(1)$.

For this reduced tensor the interior integrand of
\eqref{eq:positivity-local-form}, after angular integration
and multiplication by $a_s^k$, is
\[
 2(\mu-k)b_s a_s^{k-4}v^2
       +\left\{a_s^{k-1}\bigl(1-(k-1)q_s^2\bigr)v^2\right\}' .
\]
The computation is given in Appendix~\ref{sec:angular-radial}.
The primitive is $O(s^{k-1})$ at zero. At $r$ we have
$x=v(r)W$ and $\int_\Sigma|x|^2\,d\sigma=a^{k-2}v(r)^2$.
The value of the primitive is therefore
\[
 \left(a-\frac{(k-1)c^2}{a}\right)\int_\Sigma|x|^2\,d\sigma ,
\]
which cancels the boundary term. Dividing by $16$ proves
\eqref{eq:positivity-vector-factor}. Its coefficient vanishes
exactly at $\ell=1$. For $\ell\geq2$ the weight is positive
on $(0,r)$, so equality forces $v=0$. Finally,
\[
 \int_{\mathbb S^k}|S(W)|^2\,dv_\sigma
 =-2\int_{\mathbb S^k}\langle W,\divg_\sigma S(W)\rangle\,dv_\sigma
 =2(\mu-k),
\]
which gives the normalization $4P_r=Q$ in
\cite[Lemma~3.6, (3.21)]{GW}.
\end{proof}

Consider now a purely tangential tensor $h$ with $h^T|_\Sigma=0$
whose angular trace and divergence vanish on every sphere.
Let $e_1,\ldots,e_k$ be an orthonormal frame on the sphere of
radius $\sin s$ and let $N=\partial_s$. Since
$h(N,\cdot)=0$ and $\nbar_{e_\alpha}N=\cot s\,e_\alpha$, we have
\[
 (\divg_{\gbar}h)(N)=
 \sum_{\alpha=1}^k(\nbar_{e_\alpha}h)(e_\alpha,N)
       =-\cot s\sum_{\alpha=1}^k h(e_\alpha,e_\alpha)=0 .
\]
For a tangential argument the radial derivative contributes
nothing, and the normal components of the derivatives of
$e_\alpha$ drop out because $h(N,\cdot)=0$. The remaining sum
is the angular divergence. Thus
\[
                 \tr_{\gbar}h=0,\qquad \divg_{\gbar}h=0 .
\]
In particular $Lh=0$. The radial and mixed components vanish
identically, so the variation of the unit normal is zero. The
variation of the mean curvature is therefore one half the radial
derivative of the tangential trace, which is again zero. Moreover,
$h^T|_\Sigma=0$ now gives $h|_\Sigma=0$. Thus $\tau$, $\omega$
and the boundary term in \eqref{eq:positivity-local-form} all
vanish.

We compute the integral of $B$ by taking the divergence of $U$.
In a round orthonormal frame parallel at the point of calculation,
\[
 \nbar_i U_i
 =\nbar_i h_{j\ell}\,\nbar_j h_{i\ell}
                       +h_{j\ell}\nbar_i\nbar_j h_{i\ell}.
\]
On the unit sphere the two tensor indices in the curvature
commutator contribute, respectively, $(n-1)h_{j\ell}$ and
$h_{j\ell}-\delta_{j\ell}\tr h$. Since $\nbar_i h_{i\ell}=0$,
this gives
\[
 \nbar_i\nbar_jh_{i\ell}
 =\nbar_j\nbar_i h_{i\ell}+nh_{j\ell}
                         -\delta_{j\ell}\tr h=nh_{j\ell},
 \qquad \divg U=B+n|h|^2 .
\]
Recall that $b=\cos s$ satisfies $\nbar^2b=-b\gbar$ and
$\Delta_{\gbar}b=-nb$. Integrating in the $j$ index and using
$\nbar_jh_{j\ell}=0$, we obtain
\[
\begin{aligned}
 \int_{D_r}\langle db,U\rangle\,dv_{\gbar}
 &=\int_{D_r}(\nbar_i b)h_{j\ell}\nbar_jh_{i\ell}\,dv_{\gbar}\\
 &=-\int_{D_r}(\nbar_j\nbar_i b)h_{j\ell}h_{i\ell}\,dv_{\gbar}
   =\int_{D_r} b|h|^2\,dv_{\gbar}.
\end{aligned}
\]
The boundary term contains $h|_\Sigma$ and hence vanishes.
Integrating the divergence of $bU$ and then that of
$|h|^2\nbar b$ gives
\[
\begin{aligned}
 \int_{D_r} bB\,dv_{\gbar}
 &=-\int_{D_r}\bigl(\langle db,U\rangle+nb|h|^2\bigr)\,dv_{\gbar}
   =-(n+1)\int_{D_r}b|h|^2\,dv_{\gbar},\\
 \int_{D_r}\langle db,d|h|^2\rangle\,dv_{\gbar}
 &=n\int_{D_r}b|h|^2\,dv_{\gbar}.
\end{aligned}
\]
Consequently the coefficient of $b|h|^2$ in the integral for
$16P_r(h)$ is $(n+1)-1-n+2=2$. We have proved
\begin{equation}\label{eq:positivity-tensor-factor}
 P_r(h)=\frac1{16}\int_{D_r}
             \cos s\,\bigl(|\nbar h|^2+2|h|^2\bigr)\,dv_{\gbar}.
\end{equation}
This agrees with the tensor formula of
\cite[Lemma~3.7, (3.28)]{GW} in the normalization $4P_r=Q$.

We still have to examine the scalar modes of degrees zero and
one and the Killing vector modes. We show that in each case the
constraints leave only a Lie derivative by a vector field
vanishing on $\Sigma$.

For both scalar degrees we have $Y^\circ=0$. The vector field
$\frac12 p(s)\tan s\,Y\partial_s$ removes the tangential term
$\sin^2s\,p(s)Y\sigma$. Indeed,
$2\cot s\,(p(s)\tan s/2)=p(s)$ and $p(r)=0$. To check smoothness
at the center, use geodesic normal coordinates $x=s\xi$. The
coefficient $p$ is the projection of the rescaled tangential
trace against $Y$, divided by $k$. The trace at signed radius
$-s$ is the trace at $s$ composed with the antipodal map. Thus
$p$ is smooth and even for degree zero and smooth and odd for
degree one. At degree zero the vector field has Cartesian
expression $\frac12 p(s)(\tan s/s)Yx$. At degree one write
$Y=A\cdot\xi$ for a constant vector $A$. The expression becomes
\[
                  \frac{p(s)\tan s}{2s^2}(A\cdot x)x .
\]
In both cases the radial coefficient multiplying the polynomial
in $x$ is smooth in $s^2$.

At degree zero the reduced tensor is $uY\,ds^2$. Taking $\mu=0$
in the scalar curvature variation gives
\[
 \sin s\cos s\,u'+\bigl((k+1)\cos^2s-2\bigr)u=0 .
\]
Dividing by $\sin s\cos s$ gives the integrating factor directly,
\[
 u'+\bigl((k-1)\cot s-2\tan s\bigr)u=0,\qquad
                  (\sin^{k-1}s\cos^2s\,u)'=0 .
\]
The constant is zero because $u$ is bounded at the center and
$k\geq2$.

At degree one, $\mu=k$, and we use the scalar curvature equation
before division by $\mu-k$. With
$\theta=kv-\frac{k}{2}\sin s\cos s\,u$, it reads
\[
        \theta'+(k-1)\cot s\,\theta=0,\qquad \theta(r)=0 .
\]
Thus $\sin^{k-1}s\,\theta$ is constant and vanishes at $r$.
It follows that $v=\frac12\sin s\cos s\,u$. For the remaining
two components take
\[
 V=\alpha Y\partial_s+\alpha\cot s\,\nabla_\sigma Y,
 \qquad \alpha(s)=-\frac12\int_s^r u(t)\,dt .
\]
By \eqref{eq:positivity-scalar-gauge} the radial coefficient of
$\mathcal L_V\gbar$ is $2\alpha'=u$, and the mixed coefficient is
\[
 \alpha+\sin^2s\,(\alpha\cot s)'
   =\sin s\cos s\,\alpha'=v .
\]
The tangential component vanishes since $D^2Y=-Y\sigma$.
Moreover, $V|_\Sigma=0$. The projection of the radial component
onto $Y$ is odd in the signed radius, so $u$ is smooth and odd,
and $\alpha$ is smooth and even. In Cartesian coordinates
\[
 V=\alpha(s)\left\{s\cot s\,A+
             \frac{1-s\cot s}{s^2}(A\cdot x)x\right\}.
\]
Since $s\cot s=1-s^2/3+O(s^4)$ is even, this field is smooth
at the center as well.

For a Killing one-form $W$, the tangential term $S(W)$ vanishes.
The mixed coefficient of $\mathcal L_{\beta W^\sharp}\gbar$
is $\sin^2s\,\beta'$, so we take
\[
                     \beta(s)=-\int_s^r\frac{v(t)}{\sin^2t}\,dt .
\]
We verify the behavior of this integral at zero. On the unit
sphere $W^\sharp(\xi)=A\xi$ for a skew-symmetric matrix $A$.
Writing the Cartesian components of the smooth tensor as
$h_{ij}$ and using $\|W\|_{L^2(\sigma)}=1$, the mixed projection
gives
\[
       \frac{v(s)}s=\int_{\mathbb S^k}
             h_{ij}(s\xi)\xi_i(A\xi)_j\,dv_\sigma .
\]
The integral is even in $s$. At zero it is a constant multiple of
$h_{ij}(0)A_{ji}=0$, since
$\int_{\mathbb S^k}\xi_i\xi_j\,dv_\sigma
       =|\mathbb S^k|\delta_{ij}/n$.
Thus $v(s)=s^3F(s^2)$ with $F$ smooth. It follows that
$\beta'$ is smooth and odd, so the field $\beta(s)Ax$ is smooth
at zero and vanishes at $r$.

In all three cases, if the original component $h=\mathcal L_V\gbar$
also satisfies $\divg_{\gbar}h=0$, then
\[
 \int_{D_r}|h|^2\,dv_{\gbar}
 =2\int_{D_r}h_{ij}\nbar_i V_j\,dv_{\gbar}
 =-2\int_{D_r}\langle\divg_{\gbar}h,V\rangle\,dv_{\gbar}=0 .
\]
Here the vanishing boundary value of $V$ removes the boundary
term. Thus all the exceptional modes vanish in divergence gauge.

\subsection{The estimate with its dependence on the radius}

\begin{proof}[Proof of Proposition~\ref{prop:quadraticbound} for smooth tensors]
We have computed $P_r$ after subtracting Lie derivatives. We now
need to estimate the full norm of the original divergence-free
tensor. For a scalar mode the formula for $u$ contains $\theta'$, so
differentiating $u$ would require a second derivative of
$\theta$. One more change of coordinates avoids this difficulty.

Fix a scalar harmonic of degree $\ell\geq2$ and write
$\lambda_\ell=\mu-k\geq k+2$. Recall that $y=\cos s\,\theta$ and
\[
 u=\frac{2}{\lambda_\ell}\bigl(\theta'+(k-1)\cot s\,\theta\bigr),\qquad
 \mu v=\theta+\frac{k}{2}\sin s\cos s\,u,\qquad \theta(r)=0 .
\]
From the reduced tensor subtract the Lie derivative along
\[
 V_2=\frac{\theta}{\lambda_\ell}Y\partial_s
            +\frac{k\cot s\,\theta}{\mu\lambda_\ell}\nabla_\sigma Y .
\]
Its radial component removes $2\theta'/\lambda_\ell$ from $u$. For the
mixed component, \eqref{eq:positivity-scalar-gauge} gives the
coefficient to be subtracted as
\[
 \frac{\theta}{\lambda_\ell}
  +\frac{k\sin^2s}{\mu\lambda_\ell}(\cot s\,\theta)'
  =\frac{\theta}{\mu}+\frac{k\sin s\cos s}{\mu\lambda_\ell}\theta'.
\]
Subtracting this from $v$ leaves
$k(k-1)\cos^2s\,\theta/(\mu\lambda_\ell)$. In the tangential component
the trace coefficient is zero, since
$2\cot s\,\theta/\lambda_\ell=(2\mu/k)(k\cot s\,\theta/(\mu\lambda_\ell))$.
The resulting tensor $\widehat h$ has components
\begin{equation}\label{eq:positivity-estimate-gauge}
\begin{aligned}
 \widehat h_{ss}&=\frac{2(k-1)y}{\lambda_\ell\sin s}Y,
 &\widehat h_{s\alpha}
   &=\frac{k(k-1)\cos s\,y}{\mu\lambda_\ell}D_\alpha Y,\\
 \frac{\widehat h_{\alpha\beta}}{\sin^2s}
   &=-\frac{2ky}{\mu\lambda_\ell\sin s}Y^\circ_{\alpha\beta}.
\end{aligned}
\end{equation}
All three coefficients now depend on $y$ alone. In particular,
none contains a division by $\cos s$.

The field $V_2$ vanishes at $r$ and belongs to $H^2\cap H^1_0$.
Indeed, $u$ and $v/\sin s$ are smooth functions of $s$ up to
zero, so $\theta=O(s)$, $\theta'=O(1)$ and $\theta''=O(1)$.
The Cartesian components of $V_2$ are sums of smooth angular functions times
$\theta$ and $s\cot s\,\theta$, with constant factors depending
on the mode. Their derivatives of orders $0,1,2$ are bounded by
$Cs,C,C/s$, respectively. Cutting off at distance $\varepsilon$
from the center costs at most
$C\int_0^{2\varepsilon}s^{n-3}\,ds$ in the squared $H^2$ norm.
In particular the subtraction above is legitimate in $H^1$.

For the next calculation let $\|\cdot\|_2$ denote the angular
$L^2$ norm on the unit sphere. Integrating the angular Laplace
equations for $Y$, $dY$, and $Y^\circ$ against the corresponding
fields gives
\[
\begin{aligned}
 \|Y\|_2^2&=1,& \|dY\|_2^2&=\mu,\\
 \|D^2Y\|_2^2&=\mu(\mu-k+1),&
 \|Y^\circ\|_2^2&=\mu(\mu-k+1)-\frac{\mu^2}{k}
                        =\frac{k-1}{k}\mu\lambda_\ell,\\
 \|DY^\circ\|_2^2&=(\mu-2k)\|Y^\circ\|_2^2 .
\end{aligned}
\]
For example, the identity for $\|DY^\circ\|_2^2$ follows by
testing $-D^\alpha D_\alpha Y^\circ=(\mu-2k)Y^\circ$ against
$Y^\circ$. Put $f=y/\sin s$. When we pass from angular
coordinates to the orthonormal frame, each mixed entry in
\eqref{eq:positivity-estimate-gauge} is divided by $\sin s$.
Counting both mixed entries, we obtain
\[
 \|\widehat h\|_2^2
 = f^2\left\{\frac{4(k-1)^2}{\lambda_\ell^2}
   +\frac{2k^2(k-1)^2\cos^2s}{\mu\lambda_\ell^2}
   +\frac{4k(k-1)}{\mu\lambda_\ell}\right\}
 \leq\frac{C_n}{\mu\lambda_\ell}f^2 .
\]
Here $\mu/\lambda_\ell=1+k/\lambda_\ell\leq2$. Angular
differentiation on the unit sphere multiplies the three squared
norms by $\mu$,
$\mu-k+1$ and $\mu-2k$, respectively. Radial differentiation
replaces $f$ by $f'$ in the first and third terms, and
$\cos s\,f$ by $\cos s\,f'-\sin s\,f$ in the mixed term.
Consequently
\[
 \|D\widehat h\|_2^2\leq \frac{C_n}{\lambda_\ell}f^2,\qquad
 \|\nbar_{\partial_s}\widehat h\|_2^2
       \leq\frac{C_n}{\mu\lambda_\ell}\bigl((f')^2+\sin^2s\,f^2\bigr).
\]
Here $D$ acts on the scalar, one-form and tensor entries
separately. To obtain the angular part of $\nbar\widehat h$,
the warped product connection divides $D$ by $\sin s$ and
adds terms bounded by $C_n|\cot s||\widehat h|$. Thus
\[
 \sum_{\alpha=1}^k\|\nbar_{e_\alpha}\widehat h\|_2^2
 \leq\frac{C_n}{\sin^2s}\bigl(\|D\widehat h\|_2^2+
                                  \|\widehat h\|_2^2\bigr)
 \leq\frac{C_n f^2}{\lambda_\ell\sin^2s}.
\]
The zeroth order term satisfies the same bound because
$\sin s\leq\sin r=a$. Using
\[
        (f')^2
       =\left(\frac{y'}{\sin s}-\frac{y\cos s}{\sin^2s}\right)^2
       \leq\frac{2(y')^2}{\sin^2s}+\frac{2y^2}{\sin^4s},
\]
and multiplying by the volume factor $\sin^ks$, we conclude that
\begin{equation}\label{eq:positivity-scalar-norm}
\begin{aligned}
 \mathcal H_r(\widehat h)^2
 &\leq \frac{C_n}{\mu\lambda_\ell}\int_0^r\sin^{k-2}s
       \left((y')^2+\frac{\mu+1}{\sin^2s}y^2\right)\,ds\\
 &\leq\frac{C_n}{\cos r}P_r(h).
\end{aligned}
\end{equation}
Indeed, $\mu+1\leq2(\mu+k-2)$ for the degrees under consideration,
and the weight $\cos s$ in \eqref{eq:positivity-scalar-factor}
is at least $\cos r$. The $h$ in the last line is the original
scalar component, whose quadratic form agrees with that of its
first reduction.

To recover $h$ from $\widehat h$, let
$\Pi t=t-\mathcal L_Z\gbar$, where $Z$ solves
\[
        \divg_{\gbar}\mathcal L_Z\gbar=\divg_{\gbar}t,
        \qquad Z|_\Sigma=0 .
\]
We show that $\mathcal H_r(\Pi t)\leq C_n\mathcal H_r(t)$
with a constant independent of $r$. The negative of the
operator on the left has symbol
$|\xi|^2Z+\xi^\sharp\langle\xi,Z\rangle$ and is strongly elliptic.
For a field vanishing on $\Sigma$, integration by parts gives
\[
 -\int_{D_r}\langle\divg_{\gbar}\mathcal L_Z\gbar,Z\rangle\,dv_{\gbar}
               =\frac12\int_{D_r}|\mathcal L_Z\gbar|^2\,dv_{\gbar}.
\]
An element of the kernel is therefore a Killing field vanishing
on $\Sigma$. Its tangential derivatives vanish there, and the
Killing equation then gives its normal derivative as well.
Along any geodesic a Killing field satisfies the Jacobi equation.
Zero initial value and derivative imply that the field vanishes.
The self-adjoint Dirichlet problem is consequently invertible.

To follow the constant as $r$ varies, put $F_r(y)=\exp_o(ry)$
on $B_1$, where $o$ is the center, and set
\[
 \gamma_r=r^{-2}F_r^*\gbar
       =d\rho^2+\left(\frac{\sin(r\rho)}r\right)^2\sigma,
 \quad \rho=|y|,\qquad t_r=r^{-2}F_r^*t .
\]
In Cartesian coordinates the radial eigenvalue of $\gamma_r$
is one and the tangential eigenvalue is
$(\sin(r\rho)/(r\rho))^2$. The latter is smooth in $r^2\rho^2$
and its difference from one is divisible by $\rho^2$.
Thus the coefficients extend smoothly at the center and to the
Euclidean metric at $r=0$. Their eigenvalues lie between
$4/\pi^2$ and one for $0\leq r\leq\pi/2$.
For the pulled-back vector field $\widetilde Z=(dF_r)^{-1}Z\circ F_r$
the equation becomes
\[
        \divg_{\gamma_r}\mathcal L_{\widetilde Z}\gamma_r
                        =\divg_{\gamma_r}t_r .
\]
The Dirichlet estimate on this compact family gives
\[
 \|\widetilde Z\|_{H^2}
 \leq C_n\bigl(\|\divg_{\gamma_r}t_r\|_2+\|\widetilde Z\|_2\bigr),
\]
with the norms now on $B_1$. If the $L^2$ term could not be
removed, a sequence with $H^2$ norm one and right sides tending
to zero would have a subsequence converging in $H^1$ to a kernel
field of a limiting metric. The kernel calculation applies also
at both limiting radii. The limit would be zero, contradicting
the estimate with the $L^2$ term. It follows that
\[
       \|t_r-\mathcal L_{\widetilde Z}\gamma_r\|_{H^1(\gamma_r)}
                         \leq C_n\|t_r\|_{H^1(\gamma_r)} .
\]
Under constant rescaling the volume contributes $r^n$ and the
squared norm of a covariant derivative contributes $r^{-2}$.
In particular,
\[
 \mathcal H_r(t)^2=r^{n-2}\int_{B_1}
 \left\{|\nabla^{\gamma_r}t_r|^2
                  +\left(\frac r{\sin r}\right)^2|t_r|^2\right\}
                  dv_{\gamma_r}.
\]
Since $1\leq r/\sin r\leq\pi/2$, applying this identity to $t$
and $\Pi t$ proves the uniform bound for $\Pi$. The projection
fixes divergence-free tensors and annihilates Lie derivatives
by $H^2$ vector fields with zero trace, by uniqueness of the
Dirichlet solution. Thus $\Pi\widehat h=h$. Together with
\eqref{eq:positivity-scalar-norm} this proves the scalar estimate.

For a non-Killing vector mode we work directly with the original
divergence equation. Write
\[
 h=v_0(ds\otimes W+W\otimes ds)+\sin^2s\,z S(W),
 \qquad v=v_0-\sin^2s\,z',\qquad \lambda_\ell=\mu-k .
\]
The mixed coefficient in \eqref{eq:positivity-vector-factor}
is $v$. The original coefficients satisfy
\[
               v_0'+k\cot s\,v_0=\lambda_\ell\,z,\qquad z(r)=0 .
\]
We show that $\int_0^r\sin^{k-4}s\,v^2\,ds$ controls the
derivatives of both original coefficients. Denote this integral
by $I$. On expanding the square we obtain
\[
 I=\int_0^r\left(\sin^ks\,(z')^2+\sin^{k-4}s\,v_0^2
                             -2\sin^{k-2}s\,v_0z'\right)ds .
\]
Integrating the last term by parts gives
\[
\begin{aligned}
 -2\int_0^r\sin^{k-2}s\,v_0z'\,ds
 &=2\int_0^r\sin^{k-2}s
              \bigl(v_0'+(k-2)\cot s\,v_0\bigr)z\,ds\\
 &=2\int_0^r\sin^{k-2}s\bigl(\lambda_\ell\,z^2-2\cot s\,v_0z\bigr)\,ds .
\end{aligned}
\]
The endpoint term vanishes at $r$ since $z(r)=0$, and at zero
since $v_0=O(s)$ and $z=O(1)$. Completing the square in $v_0$
now gives
\[
\begin{aligned}
 I={}&\int_0^r\sin^ks\,(z')^2\,ds
    +\int_0^r\sin^{k-4}s\,(v_0-2\sin s\cos s\,z)^2\,ds\\
    &+\int_0^r\sin^{k-2}s\,(2\lambda_\ell-4\cos^2s)z^2\,ds .
\end{aligned}
\]
Here $\lambda_\ell\geq k+2\geq4$, so
$2\lambda_\ell-4\cos^2s\geq\lambda_\ell$. In particular,
\[
 \int_0^r\sin^ks\,(z')^2\,ds\leq I,\qquad
 \lambda_\ell\int_0^r\sin^{k-2}s\,z^2\,ds\leq I .
\]
Using $v_0=(v_0-2\sin s\cos s\,z)+2\sin s\cos s\,z$ and then
the divergence equation gives
\[
\begin{aligned}
 \int_0^r \sin^{k-4}s\,v_0^2\,ds
    &\leq 2I+\frac{8}{\lambda_\ell}I\leq4I,\\
 \int_0^r\sin^{k-2}s\,(v_0')^2\,ds
    &\leq 2\lambda_\ell^2\int_0^r\sin^{k-2}s\,z^2\,ds
                 +2k^2\int_0^r\sin^{k-4}s\,v_0^2\,ds\\
    &\leq C_n\lambda_\ell\,I .
\end{aligned}
\]
To estimate the angular derivatives of the original tensor,
recall the commutation formula for $S(W)$. Since $D^iW_i=0$
and $D^iD_iW=-(\mu-1)W$, we have
\[
 D^iD_i S(W)=\bigl(-(\mu-1)+(k-1)+2\bigr)S(W).
\]
Also $\divg_\sigma S(W)=-(\mu-k)W$. Hence
\[
 \int_{\mathbb S^k}|S(W)|^2\,dv_\sigma
 =-2\int_{\mathbb S^k}\langle W,\divg_\sigma S(W)\rangle\,dv_\sigma
 =2\lambda_\ell .
\]
Testing the two Laplace equations against $W$ and $S(W)$
respectively, we obtain
\[
\begin{aligned}
 \|DW\|_2^2&=\mu-1,\qquad \|S(W)\|_2^2=2\lambda_\ell,\\
 \|DS(W)\|_2^2&=(\mu-k-2)\|S(W)\|_2^2=2\lambda_\ell(\lambda_\ell-2).
\end{aligned}
\]
In the radially parallel orthonormal frame the mixed component is
$v_0 W/\sin s$ and the tangential component is $zS(W)$. Thus
\[
\begin{aligned}
 \|\nbar_{\partial_s}h\|_2^2
  &=\frac{2}{\sin^2s}(v_0'-\cot s\,v_0)^2+2\lambda_\ell(z')^2,\\
 \sum_\alpha\|\nbar_{e_\alpha}h\|_2^2
  &\leq\frac{C_n}{\sin^2s}\bigl(\|Dh\|_2^2+\|h\|_2^2\bigr)
    \leq C_n\left(\frac{\lambda_\ell\,v_0^2}{\sin^4s}
                            +\frac{\lambda_\ell^2z^2}{\sin^2s}\right).
\end{aligned}
\]
In the second line we used $\mu\leq2\lambda_\ell$. Integrating with weight
$\sin^ks$ bounds the full gradient integral by $C_n\lambda_\ell\,I$. Also
\[
 \frac1{a^2}\int_{D_r}|h|^2\,dv_{\gbar}
 \leq 2\int_0^r\sin^{k-4}s\,v_0^2\,ds
       +2\lambda_\ell\int_0^r\sin^{k-2}s\,z^2\,ds\leq10I .
\]
Since \eqref{eq:positivity-vector-factor} gives
$P_r(h)\geq \lambda_\ell I\cos r/8$, we have the desired estimate
$\mathcal H_r(h)^2\leq C_nP_r(h)/\cos r$ for every such mode.

For a purely tangential tensor mode of zero trace and divergence
we have $h|_\Sigma=0$. The vector field $X=s\partial_s$ satisfies
$|X|\leq r$ and $\divg X=1+ks\cot s\geq1$. Integrating
$\divg(|h|^2X)$ over the ball gives
\[
 \int_{D_r}|h|^2\,dv_{\gbar}
 \leq -2\int_{D_r}\langle\nbar_Xh,h\rangle\,dv_{\gbar}
 \leq 2r\|\nbar h\|_{L^2(D_r)}\|h\|_{L^2(D_r)} .
\]
It follows that $a^{-2}\|h\|_{L^2(D_r)}^2\leq
\pi^2\|\nbar h\|_{L^2(D_r)}^2$, since $2r/\sin r\leq\pi$.
Equation~\eqref{eq:positivity-tensor-factor} now yields the same
estimate as for the scalar and vector components.

The constants in these inequalities depend only on $n$. The
exceptional modes vanish in the divergence-free gauge, and
orthogonality allows us to add the estimates for any finite
sum of modes. The $H^1$ convergence proved above gives convergence
of the interior integrals in \eqref{eq:positivity-local-form}
by Cauchy--Schwarz, and of the boundary term by the trace
theorem. Passing to the limit proves
\eqref{eq:spinorquadratic-bound} for smooth tensors.
\end{proof}

The factor $\cos r$ can be seen directly by concentrating a
vector mode near the boundary. Fix $0<r<\pi/2$, a non-Killing
coexact harmonic $W$ of unit $L^2$ norm and a nonzero function
$\psi\in C^\infty_c((1,2))$. Take
\[
 v_0(s)=\psi\left(\frac{r-s}{\varepsilon}\right),\qquad
 z(s)=\frac{v_0'(s)+k\cot s\,v_0(s)}{\lambda_\ell},\qquad \lambda_\ell=\mu-k .
\]
For $0<2\varepsilon<r$ the resulting tensor $h_\varepsilon$ is
supported in $r-2\varepsilon<s<r-\varepsilon$. It is trace free
and satisfies the divergence equation by construction, hence
$Lh_\varepsilon=0$. Since it vanishes near $\Sigma$,
$Mh_\varepsilon=0$ as well.

The largest term in its gradient comes from the radial derivative
of the tangential component. To compute it, put
$J_\varepsilon=\int_0^r\sin^ks\,(z')^2\,ds$. For
$t=(r-s)/\varepsilon$,
\[
 \lambda_\ell\,z'=\varepsilon^{-2}\psi''(t)
      -k\varepsilon^{-1}\cot s\,\psi'(t)
      -\frac{k}{\sin^2s}\psi(t).
\]
For the fixed radius all trigonometric coefficients are bounded
on the support as $\varepsilon\downarrow0$. Using
$\sin^ks=a^k+O(\varepsilon)$ there and changing variables gives
\[
 J_\varepsilon=
 \frac{a^k}{\lambda_\ell^2\varepsilon^3}\int_1^2|\psi''(t)|^2\,dt
                         +O(\varepsilon^{-2}).
\]
All other terms in the tensor norm contain only $v_0,v_0'$ and
$z$, bounded respectively by $C,C/\varepsilon,C/\varepsilon$
on an interval of length $\varepsilon$. Thus
\[
      \mathcal H_r(h_\varepsilon)^2
               =2\lambda_\ell\,J_\varepsilon+O(\varepsilon^{-1}) .
\]
In the vector formula the square is
$(v_0-\sin^2s\,z')^2$. The $v_0^2$ integral is $O(\varepsilon)$,
and Cauchy--Schwarz bounds the mixed integral by
$C\varepsilon^{1/2}J_\varepsilon^{1/2}$. In the $(z')^2$ term
replacing $\cos s$ by $\cos r$ costs $O(\varepsilon J_\varepsilon)$.
We conclude that
\[
 P_r(h_\varepsilon)
   =\frac{\lambda_\ell}{8}\cos r\,J_\varepsilon+o(J_\varepsilon),\qquad
 \lim_{\varepsilon\downarrow0}
 \frac{P_r(h_\varepsilon)}{\mathcal H_r(h_\varepsilon)^2}
                 =\frac{\cos r}{16}.
\]
Taking the limit for each fixed $r$, we see that any coefficient
in a lower bound valid for all the constrained modes is at most
$\cos r/16$. In particular, the order $\cos r$ cannot be improved
as $r$ tends to $\pi/2$.

\section{Correcting the linearized curvature equations}\label{sec:rigidity}

The metric difference in the rigidity problem need not satisfy
either linearized curvature equation. We first show how to subtract
a tensor which accounts for both errors. Near the hemisphere it
matters which tensor we subtract. We choose it so that at the
hemisphere it is the sum of a conformal variation vanishing on
the boundary and a Lie derivative whose vector field is normal
there. These are the two variations for which we can compute the
mixed terms of the spinor expression.

\subsection{The two linearized curvature equations}
\label{sec:hemisphere-correction}

Let $R=\pi/2$. We identify $D_R$ with $D_r$ by sending the
point at distance $s$ along a radial geodesic to the point at
distance $rs/R$ along the same geodesic. This is a smooth map at
the center, as is seen in geodesic normal coordinates. We denote
the round metric on the cap by $\bar g_r$ and retain its original
scale. On any interval $r_0\leq r\leq R$ with $r_0>0$, the
pulled-back metrics form a smooth family of positive definite
metrics on a fixed ball. In particular, we can use the same
Sobolev spaces throughout this interval, with uniformly equivalent
norms. Near $R$ we shall use
\[
                 \cos r=\sin(R-r),\qquad
                 \cos r\leq R-r\leq\tfrac\pi2\cos r .
\]
We write $\kappa_r=\cot r$, so the second fundamental form of
$\Sigma$ with respect to its outward unit normal $N$ is
$\kappa_r\bar g_r^T$ and its mean curvature is $k\kappa_r$.

Recall that $\mathcal W$ consists of the $H^1$ symmetric
two-tensors with $h^T=0$ on $\Sigma$. The radial identification
preserves this space. Write
\[
 V_r=\{h\in\mathcal W:\divg_{\bar g_r}h=0\},\qquad
 Z_r=\{h\in V_r:L_rh=0,\ M_rh=0\}.
\]
We give a name to the functional in \eqref{eq:intro-weak} and
verify its relation with the two curvature variations.
Write $\tau_h=\tr_{\bar g_r}h$ and $X_h=h(N,\cdot)^T$. For
$h\in\mathcal W$ and $\varphi\in H^1(D_r)$ define
\begin{equation}\label{hc:weakconstraint}
 \begin{aligned}
 (\Lambda_rh)(\varphi)
   ={}&\int_{D_r}\bigl\{\langle d\tau_h-\divg h,d\varphi\rangle
                                -k\tau_h\varphi\bigr\}\,dv_{\bar g_r}
       +\langle X_h,d_\Sigma\varphi\rangle_\Sigma .
 \end{aligned}
\end{equation}
Here $d_\Sigma\varphi$ is the derivative of the trace. The last
term denotes the dual pairing on the boundary. Indeed,
\[
 |\langle X_h,d_\Sigma\varphi\rangle_\Sigma|
 \leq C\|X_h\|_{H^{1/2}(\Sigma)}
                \|d_\Sigma\varphi\|_{H^{-1/2}(\Sigma)}
 \leq C\|h\|_{H^1}\|\varphi\|_{H^1}.
\]
The interior integral has the same bound by Cauchy--Schwarz.
Thus $\Lambda_r$ is bounded from $\mathcal W$ to $Y=(H^1)^*$.

For smooth $h$, the interior scalar curvature variation is
$L_rh=-\divg(d\tau_h-\divg h)-k\tau_h$. To see the boundary
term, extend $N$ along the normal geodesics. The variation of
the normal is $-X_h^\sharp-h(N,N)N/2$. Differentiating the
tangential trace of $\mathcal L_N\bar g_r/2$ and using $h^T=0$
gives
\[
 2M_rh=\tr_\Sigma(\nbar_Nh)-2\divg_\Sigma X_h
                                -k\kappa_r h(N,N).
\]
On the other hand, in a tangential orthonormal frame we have
\[
 (\divg h)(N)=(\nbar_Nh)(N,N)+\divg_\Sigma X_h
                                      +k\kappa_r h(N,N).
\]
The last term comes from the normal components of the derivatives
of the tangential frame vectors. Subtracting this formula from
$\partial_N\tau_h$ gives
$(d\tau_h-\divg h)(N)=2M_rh+\divg_\Sigma X_h$. The divergence
term cancels the last pairing in \eqref{hc:weakconstraint} after
integration by parts on $\Sigma$. We conclude that
\begin{equation}\label{hc:jointformula}
 (\Lambda_rh)(\varphi)
    =\int_{D_r}\varphi L_rh\,dv_{\bar g_r}
                        +2\int_\Sigma\varphi M_rh\,d\sigma .
\end{equation}
Testing first in the interior and then with arbitrary boundary
values recovers both equations. We therefore impose
$\Lambda_r h=0$ in $Y=(H^1(D_r))^*$, that is,
$(\Lambda_rh)(\varphi)=0$ for every $\varphi\in H^1(D_r)$.
In particular $Z_r=\ker(\Lambda_r|_{V_r})$.

There is a compatibility condition on the right-hand side of
the equation $\Lambda_r h=F$. For smooth $\varphi$, moving the
derivatives in \eqref{hc:weakconstraint} onto $\varphi$ gives
\[
 \begin{aligned}
 (\Lambda_rh)(\varphi)
 ={}&\int_{D_r}\langle h,\nbar^2\varphi
                     -(\Delta\varphi+k\varphi)\bar g_r\rangle
                                                     \,dv_{\bar g_r}\\
    &+\int_\Sigma\{\tau_h\partial_N\varphi
          -h(N,\nbar\varphi)+\langle X_h,d_\Sigma\varphi\rangle\}
                                                       \,d\sigma .
 \end{aligned}
\]
The boundary integrand reduces to
$(\tau_h-h(N,N))\partial_N\varphi=0$. The interior tensor
paired with $h$ is $L_r^*\varphi$. Taking its trace shows that
$L_r^*\varphi=0$ implies $\Delta\varphi=-n\varphi$, and the
equation then becomes $\nbar^2\varphi=-\varphi\bar g_r$.
On each unit speed geodesic from the center this is the equation
$\varphi''=-\varphi$. The value and the gradient at the center
determine the solution, and the $n+1$ coordinate functions of
the ambient sphere give all the possibilities. Thus, with
$\omega_i$ the coordinate functions of the unit angular sphere,
\[
 N_r=\ker L_r^*
 =\operatorname{span}\{\cos s,\sin s\,\omega_1,\ldots,
                                      \sin s\,\omega_n\}.
\]
Writing $Y_r=\{F\in Y:F(\varphi)=0\text{ for every }\varphi\in N_r\}$,
we have proved $\Lambda_r(\mathcal W)\subset Y_r$. The calculation with
smooth test functions applies also to $h\in\mathcal W$ by the $H^1$
integration by parts formula.

\begin{proposition}[A uniform correction]\label{hc:rightinverse}\label{lem:constraintinverse}
For $r$ sufficiently close to $R$, including $r=R$, there is a
bounded linear map $K_r:Y_r\to V_r$ such that
\begin{equation}\label{hc:rightinversebound}
       \Lambda_r K_rF=F,\qquad
       \|K_rF\|_{H^1}\leq C\|F\|_Y .
\end{equation}
The maps extend to $Y$ and depend smoothly on $r$ in operator
norm under the fixed identifications. In particular,
\begin{equation}\label{hc:smoothinverse}
                    \|K_r-K_R\|_{Y\to H^1}\leq C\cos r .
\end{equation}
At $R$ the correction is obtained from
$u\bar g_R+\mathcal L_V\bar g_R$ by subtracting a Lie derivative
whose vector field vanishes on $\Sigma$. Here
$u|_\Sigma=0$, $V|_\Sigma=fN$, and
\begin{equation}\label{hc:correctionregularity}
       \|u\|_{H^1}+\|f\|_{H^{3/2}(\Sigma)}+\|V\|_{H^2}
                                             \leq C\|F\|_Y .
\end{equation}
For smooth interior and boundary densities in the right-hand
side of \eqref{hc:jointformula}, the correction is smooth.
\end{proposition}

\begin{proof}
First we construct a correction with zero tangential boundary
value. We can impose the divergence condition afterwards because
a change of coordinates fixing the boundary preserves both
curvature equations.

Choose a bounded right inverse $E_r$ of the trace from $H^2(D_r)$
to $H^{3/2}(\Sigma)$. For example, one can take the harmonic
extension for a fixed smooth metric on the identified ball.
Multiplying $E_rf$ by a smooth extension of $N$ from a collar,
cut off in the interior, gives a vector field $B_rf$ with trace
$fN$. In particular,
\[
 \|E_rf\|_{H^2}+\|B_rf\|_{H^2}\leq C\|f\|_{H^{3/2}(\Sigma)} .
\]
These extensions take smooth data to smooth fields and vary
smoothly with $r$.

A normal displacement $fN$ changes the boundary metric by
$2\kappa_r f\bar g_r^T$. To cancel this change, the conformal
part of our correction must have boundary value $-2\kappa_r f$.
Accordingly, for
$(u_0,f)\in X=H^1_0(D_R)\oplus H^{3/2}(\Sigma)$ put
\[
 u=u_0-2\kappa_rE_rf,\qquad
 C_r(u_0,f)=u\bar g_r+\mathcal L_{B_rf}\bar g_r .
\]
The tangential restriction is $(u+2\kappa_rf)\bar g_r^T=0$.
Since a Lie derivative uses one derivative of the vector field,
\[
 \|C_r(u_0,f)\|_{H^1}
         \leq C\bigl(\|u_0\|_{H^1}+\|f\|_{H^{3/2}(\Sigma)}\bigr).
\]

For smooth $u$ we have $\tr(u\bar g_r)=nu$ and
$\divg(u\bar g_r)=du$, whence
$L_r(u\bar g_r)=-k(\Delta u+nu)$. For the mean curvature,
the conformal change $e^{tu}\bar g_r$ gives
\[
 H_{e^{tu}\bar g_r}
      =e^{-tu/2}\bigl(k\kappa_r+\tfrac{kt}{2}\partial_Nu\bigr),
 \qquad
 M_r(u\bar g_r)=\tfrac{k}{2}(\partial_Nu-\kappa_r u).
\]
The scalar curvature of $\bar g_r$ is constant, so its derivative
along $B_rf$ vanishes. To compute the other variation, move the
boundary by the flow of a smooth extension of $B_rf$. Its initial
velocity is $fN$. For a tangent vector $X$ carried by the flow,
the covariant derivative along the variation is
$\nbar_X(fN)=(Xf)N+\kappa_rfX$. Differentiating
$\langle N,X\rangle=0$ and $|N|^2=1$ therefore gives the normal
variation $-\nabla^\Sigma f$. In differentiating
$\mathrm{II}(X,Y)=\langle\nbar_X N,Y\rangle$, the derivative of
$N$ gives the Hessian term, the curvature commutator gives
$-f\langle X,Y\rangle$ on the unit sphere, and the derivative of
$Y$ gives $\kappa_r^2 f\langle X,Y\rangle$. Thus
\[
       \mathrm{II}'=-\nabla_\Sigma^2 f+
                                   (\kappa_r^2-1)f\bar g_r^T .
\]
Taking the trace and including the variation of the inverse
induced metric gives
\[
 M_r(\mathcal L_{B_rf}\bar g_r)
   =-\Delta_\Sigma f+k(\kappa_r^2-1)f-2k\kappa_r^2 f
   =-\Delta_\Sigma f-k(1+\kappa_r^2)f .
\]
The conformal boundary value contributes
$-k\kappa_r u/2=k\kappa_r^2 f$. Thus the two terms involving
$\kappa_r^2 f$ cancel, and
\begin{equation}\label{hc:strongcorrection}
 \begin{aligned}
 L_r C_r(u_0,f)&=-k(\Delta u+nu),\\
 M_r C_r(u_0,f)&=\tfrac{k}{2}\partial_Nu-(\Delta_\Sigma+k)f .
 \end{aligned}
\end{equation}
Insert these expressions in \eqref{hc:jointformula}. Integration
of $-k\Delta u$ against $\varphi$ contributes
$-k\int_\Sigma\varphi\partial_Nu$, which cancels the normal
derivative coming from $2M_r$. Integrating the remaining
boundary Laplacian by parts gives the operator $T_r=\Lambda_rC_r$
in the form
\begin{equation}\label{hc:correctionoperator}
 \begin{aligned}
 (T_r(u_0,f))(\varphi)
  ={}&k\int_{D_r}\bigl(\langle du,d\varphi\rangle-nu\varphi\bigr)
                                                       \,dv_{\bar g_r}\\
    &+2\langle d_\Sigma f,d_\Sigma\varphi\rangle_\Sigma
                  -2k\int_\Sigma f\varphi\,d\sigma .
 \end{aligned}
\end{equation}
This expression is continuous on $X\times H^1$, since
$d_\Sigma f\in H^{1/2}$ and $d_\Sigma\varphi\in H^{-1/2}$.
It extends to all of $X$ by density. The cancellation of the
normal derivatives is what allows us to solve for $u$ in $H^1$.

At $r=R$ the equator is totally geodesic and $u=u_0$. Testing
against functions in $H^1_0$ first determines the interior
equation. Its Dirichlet operator $-\Delta-n$ has kernel spanned
by $b=\cos s$. Indeed $b$ is positive in the interior and
vanishes on the equator, so it is a first Dirichlet eigenfunction
of $-\Delta$. The first eigenvalue is simple. On the $L^2$
orthogonal complement of $b$, the second Dirichlet eigenvalue
$\lambda_2>n$ gives
\[
 \int_{D_R}(|dv|^2-nv^2)\,dv_{\bar g_R}
   \geq (1-n/\lambda_2)\|dv\|_2^2
   \geq C^{-1}\|v\|_{H^1}^2 .
\]
Given $F\in Y_R$, we have $F(b)=0$. Solving on this complement
by coercivity therefore gives a unique $u_0\perp b$ in $H^1_0$
such that
\begin{equation}\label{hc:bulksolve}
 \begin{aligned}
 k\int_{D_R}(\langle du_0,dv\rangle-nu_0v)\,dv_{\bar g_R}
     &=F(v)\qquad (v\in H^1_0),\\
 \|u_0\|_{H^1}&\leq C\|F\|_Y .
 \end{aligned}
\end{equation}
The equality holds also in the direction $b$, since both sides
vanish there.

For $\psi\in H^{1/2}(\Sigma)$ choose an $H^1$ extension
$\varphi$ and set
\[
 \beta(\psi)=F(\varphi)
      -k\int_{D_R}(\langle du_0,d\varphi\rangle-nu_0\varphi)
                                                     \,dv_{\bar g_R}.
\]
Two such extensions differ by an element of $H^1_0$, so
\eqref{hc:bulksolve} makes this definition independent of the
extension. Using one with
$\|\varphi\|_{H^1}\leq C\|\psi\|_{H^{1/2}}$ shows that
$\|\beta\|_{H^{-1/2}}\leq C\|F\|_Y$. The static function
$x_i=\sin s\,\omega_i$ restricts to $\omega_i$ on the equator.
Since $u_0$ has zero trace, the interior integral for
$\varphi=x_i$ equals $-k\int u_0(\Delta+n)x_i=0$.
Also $F(x_i)=0$, and hence $\beta(\omega_i)=0$.

The only kernel of $-2(\Delta_\Sigma+k)$ on the equator consists
of these first harmonics. We can therefore solve
\[
 -2(\Delta_\Sigma+k)f=\beta,\qquad f\perp\omega_i
                                      \quad(1\leq i\leq n).
\]
In fact, on a normalized spherical harmonic with eigenvalue
$\mu\ne k$ the coefficient of $f$ is the corresponding
coefficient of $\beta$ divided by $2(\mu-k)$. Since
$(1+\mu)/|\mu-k|$ is bounded on these degrees, summation gives
\[
 \|f\|_{H^{3/2}}^2
 \leq C\sum_{\mu\ne k}(1+\mu)^{-1/2}\|\beta_\mu\|_2^2
 \leq C\|\beta\|_{H^{-1/2}}^2 ,
\]
where $\beta_\mu$ denotes the projection on the eigenspace of
$\mu$. Thus $T_R(u_0,f)=F$ and the range of $T_R$ is $Y_R$.

To see how to continue the solution to nearby radii, consider
first $T_R(u_0,f)=0$. The interior equation gives $u_0=A b$.
Since $\partial_N b=-1$ at the equator, the boundary equation
is $-kA-2(\Delta_\Sigma+k)f=0$. Thus
\begin{equation}\label{hc:kernel}
 \ker T_R=\{(A b,-A/2+Y_1): A\in\mathbb R,\quad
                                Y_1\text{ a first harmonic}\}.
\end{equation}
The conditions $u_0\perp b$ and $f\perp\omega_i$ remove exactly
this freedom. Denote by $P:X\to\mathbb R^{n+1}$ the fixed map
with components $\int_{D_R}u_0 b$ and $\int_\Sigma f\omega_i$,
using the hemisphere measures. Its restriction to the kernel is
an isomorphism.

Pull back the displayed basis of $N_r$ to the fixed ball and
write $\ell_{r,j}\in Y$, $0\leq j\leq n$, for the Riesz
functionals of these basis elements in one fixed $H^1$ inner
product. Their evaluations on the basis give its positive
definite Gram matrix. Hence every $F\in Y$ decomposes uniquely
as an element of $Y_r$ plus a linear combination of the
$\ell_{r,j}$. Consider the map
\[
 \mathcal A_r(x,\eta)
   =\left(T_rx+\sum_{j=0}^n\eta_j\ell_{r,j},\ Px\right)
 \quad\text{from }X\oplus\mathbb R^{n+1}
                 \text{ to }Y\oplus\mathbb R^{n+1}.
\]
At $R$, the decomposition just described determines $\eta$.
The two equations we solved give $x$ with $Px=0$, and adding
the unique element of \eqref{hc:kernel} with any prescribed
$P$-value gives the general solution. Thus $\mathcal A_R$ is
invertible with bounded inverse.

The coefficients, measures, and extensions in
\eqref{hc:correctionoperator} vary smoothly on the fixed ball.
The same product and trace estimates used there give
$\|\mathcal A_r-\mathcal A_R\|\leq C|r-R|$. For $r$ near $R$,
$\|\mathcal A_R^{-1}(\mathcal A_r-\mathcal A_R)\|\leq1/2$.
The Neumann series and the inverse identity then give
\[
 \begin{aligned}
 \|\mathcal A_r^{-1}\|&\leq2\|\mathcal A_R^{-1}\|,\\
 \mathcal A_r^{-1}-\mathcal A_R^{-1}
   &=\mathcal A_r^{-1}(\mathcal A_R-\mathcal A_r)\mathcal A_R^{-1}.
 \end{aligned}
\]
In particular the inverse varies smoothly, with difference at
most $C\cos r$ in operator norm. Let $x_r(F)$ be the $X$
component of $\mathcal A_r^{-1}(F,0)$. Since $T_r$ takes values
in $Y_r$, testing on $N_r$ shows that the auxiliary coefficients
$\eta_j$ vanish for $F\in Y_r$. For general $F$ we have
$T_rx_r(F)=\mathcal P_rF$, where $\mathcal P_r$ is the projection
onto $Y_r$ along the span of the Riesz functionals.

For smooth interior and boundary densities the solutions are
smooth. To verify this, use the Dirichlet value $-2\kappa_r f$
in the first equation of \eqref{hc:strongcorrection}. Starting
with $f\in H^{3/2}$, Dirichlet regularity gives $u\in H^2$,
so $\partial_N u\in H^{1/2}$. The second equation then gives
$f\in H^{5/2}$ by elliptic regularity on $\Sigma$. Each
repetition gains one derivative. For the extension to all of
$Y$, the Riesz functionals have smooth densities as well, by
integration by parts in the fixed smooth $H^1$ inner product.

Finally we impose the divergence condition. Given $h\in\mathcal W$,
solve
\[
 \divg_{\bar g_r}\mathcal L_Z\bar g_r=\divg_{\bar g_r}h,
 \qquad Z|_\Sigma=0,qquad
 \Pi_r^{\mathrm{div}}h=h-\mathcal L_Z\bar g_r .
\]
This is the Dirichlet projection $\Pi$ used in the proof of
Proposition~\ref{prop:quadraticbound}. We indicate its dependence
on $r$ here since we shall compare the projections at different
radii. The estimate proved there, on a compact interval away
from zero, reads
\[
 \|Z\|_{H^2}\leq C\|\divg h\|_2\leq C\|h\|_{H^1},
 \qquad \|\Pi_r^{\mathrm{div}}h\|_{H^1}\leq C\|h\|_{H^1}.
\]
On the fixed ball the operator varies smoothly from
$H^2\cap H^1_0$ to $L^2$. Applying the same inverse identity as
above gives smooth dependence of the projection and uniform
bounds on compact radius intervals away from zero.

The flow of a smooth $Z$ vanishing on $\Sigma$ fixes each boundary
point. Pullback by this flow preserves the constant scalar curvature
and the boundary mean curvature. It follows by differentiation,
and then by $H^2$ approximation, that
$\Lambda_r\Pi_r^{\mathrm{div}}h=\Lambda_rh$. We may thus take
\[
                  K_rF=\Pi_r^{\mathrm{div}}C_r x_r(F).
\]
The three factors are bounded and vary smoothly with the radius.
This proves \eqref{hc:rightinversebound} and \eqref{hc:smoothinverse}.
At $R$, $u=u_0$ has zero boundary value and $V=B_Rf$ has trace
$fN$. The estimates for $u_0,f$ and the trace extension give
\eqref{hc:correctionregularity}.
\end{proof}

\subsubsection{The correction on a proper cap}

\begin{lemma}[The correction away from the hemisphere]\label{hc:globalcorrection}
For every $r_0>0$ and $r_0\leq r\leq R$, there is a bounded
right inverse $K_r:Y_r\to V_r$ taking smooth interior and boundary
densities to smooth tensors, with
\[
 \|K_rF\|_{H^1}\leq C\|F\|_Y,\qquad
 \operatorname{dist}_{H^1}(h,Z_r)
       \leq C\|\Lambda_rh\|_Y\quad(h\in V_r).
\]
The constant depends only on $n$ and $r_0$.
\end{lemma}

\begin{proof}
It suffices to work on a compact interval of radii strictly
between $0$ and $R$, since Proposition~\ref{hc:rightinverse}
covers a neighborhood of $R$. On a proper cap the first Dirichlet
eigenvalue of $-\Delta$ is strictly larger than $n$. Indeed, any
Dirichlet test function extends by zero to the hemisphere and
has the same Rayleigh quotient there. Equality would force an
extended first eigenfunction to be a multiple of $\cos s$, which
is positive throughout the interior of the hemisphere. The
Dirichlet eigenvalue at the largest radius in the interval
therefore gives a uniform gap above $n$.

Given $F\in Y_r$, solve
\[
 k\int_{D_r}(\langle du_0,dv\rangle-nu_0v)\,dv_{\bar g_r}=F(v)
                    \qquad(v\in H^1_0),\qquad u_0\in H^1_0.
\]
The gap gives $\|u_0\|_{H^1}\leq C\|F\|_Y$. Subtracting the
left-hand side from $F$ on all of $H^1$ leaves a functional
$\beta$ of the boundary trace, with
$\|\beta\|_{H^{-1/2}}\leq C\|F\|_Y$ by the extension argument
in the preceding proof. For $\varphi\in N_r$ the integral
vanishes, since $(\Delta+n)\varphi=0$ and $u_0$ has zero trace.
Also $F(\varphi)=0$. The boundary values of the static functions
are $\cos r$ and $\sin r\,\omega_i$. Both $\cos r$ and $\sin r$
are nonzero here, so $\beta$ annihilates the constants as well
as the first harmonics.

The conformal part must have trace $-2\kappa_r f$ if the normal
displacement is $f$. For this purpose let $u_f$ solve
\[
              (\Delta+n)u_f=0,\qquad u_f|_\Sigma=f,
              \qquad \mathcal D_rf=\partial_Nu_f .
\]
The Dirichlet estimate and the normal trace theorem give
\[
             \|u_f\|_{H^2}+\|\mathcal D_rf\|_{H^{1/2}}
                         \leq C\|f\|_{H^{3/2}} .
\]
Taking $u=u_0-2\kappa_r u_f$ preserves the interior equation.
For any test function $\varphi$,
\[
 \int_{D_r}(\langle du_f,d\varphi\rangle-nu_f\varphi)\,dv_{\bar g_r}
                        =\int_\Sigma (\mathcal D_rf)\varphi\,d\sigma.
\]
Thus \eqref{hc:correctionoperator} reduces the remaining equation
to
\[
           2\mathcal J_rf=\beta,\qquad
           \mathcal J_rf=-\Delta_\Sigma f-kf-k\kappa_r\mathcal D_rf.
\]
Interchanging $u_f$ and $u_\psi$ in the last integral formula
shows that $\mathcal D_r$ is symmetric. The map
$\mathcal J_r:H^{3/2}\to H^{-1/2}$ is a compact perturbation of
$-\Delta_\Sigma+1$, since $\mathcal D_r$ maps into $H^{1/2}$.
It is therefore Fredholm of index zero. To solve the boundary
equation we determine its kernel.

For a spherical harmonic of degree $\ell$ and eigenvalue
$\mu=\ell(\ell+k-1)$, the radial factor of the extension is
$F_\ell(s)/F_\ell(r)$, where
\[
 F_\ell''+k\cot s\,F_\ell'
        +\left(n-\frac{\mu}{\sin^2s}\right)F_\ell=0,
 \qquad F_\ell(s)=s^\ell(1+O(s^2)) .
\]
The order at zero follows from the indicial equation
$\lambda(\lambda+k-1)=\mu$ and regularity at the center. A first
zero in $(0,R)$ would give a Dirichlet eigenfunction of
eigenvalue $n$ on a proper cap, so $F_\ell$ stays positive.
Writing $\alpha_\ell=F_\ell'/F_\ell$, the eigenvalue of
$\mathcal J_r$ on this harmonic is
\[
 B_\ell=\frac{\mu}{\sin^2 r}-k-k\cot r\,\alpha_\ell(r).
\]
For $\ell=0$ and $1$ the solutions are $\cos s$ and $\sin s$,
respectively, giving $B_0=B_1=0$.

For $\ell\geq2$ we want to show that $B_\ell>0$. Solving the
equality $B_\ell=0$ for the logarithmic derivative suggests the
comparison function
\[
 \beta_\ell(s)=\frac{\mu/k}{\sin s\cos s}-\tan s
              =\frac{\mu}{k}\cot s+
                    \left(\frac{\mu}{k}-1\right)\tan s .
\]
Then $B_\ell=k\cot r\,(\beta_\ell(r)-\alpha_\ell(r))$.
Near zero $\alpha_\ell=\ell/s+O(s)$ and
$\beta_\ell=(\mu/k)/s+O(s)$. Since
$\mu/k-\ell=\ell(\ell-1)/k>0$, we have
$\alpha_\ell<\beta_\ell$ there. Dividing the radial equation
by $F_\ell$ gives
\[
 \alpha_\ell'=-\alpha_\ell^2-k\cot s\,\alpha_\ell
                                -n+\mu/\sin^2s .
\]
At a point of equality, $k\cot s\,\beta_\ell=\mu/\sin^2s-k$,
so the right-hand side reduces to $-\beta_\ell^2-1$. On the
other hand, differentiating the expression in $\cot s$ and
$\tan s$ gives
\[
 \beta_\ell'+\beta_\ell^2+1
 =\frac{\mu}{k}\left(\frac{\mu}{k}-1\right)
                     (\cot^2s+2+\tan^2s)
 =\frac{(\mu/k)(\mu/k-1)}{\sin^2s\cos^2s}>0 .
\]
At a first contact from below, $(\alpha_\ell-\beta_\ell)'$
would be nonnegative. The two derivative formulas make it
strictly negative. Thus $B_\ell>0$ for all $\ell\geq2$.

We conclude that the kernel consists precisely of constants and
first harmonics. By symmetry the range annihilates this kernel,
and the index-zero property gives equality with its annihilator.
The restriction to the orthogonal complement of these harmonics
has a bounded inverse. Under the angular identification this
complement is fixed. The Dirichlet extension and normal derivative
vary continuously in operator norm on our compact interval, by
the Dirichlet gap and the inverse identity. Thus the inverses on
the complement are locally bounded and hence uniformly bounded.
We obtain
\[
 \|f\|_{H^{3/2}}\leq C\|\beta\|_{H^{-1/2}}\leq C\|F\|_Y,
 \qquad
 \|u\|_{H^1}+\|B_rf\|_{H^2}\leq C\|F\|_Y.
\]
For smooth data the boundary equation gains one derivative at
each step, since its leading term is the Laplacian and
$\mathcal D_r$ loses only one derivative. The Dirichlet extension
and the divergence projection then preserve smoothness.

Taking $K_rF=\Pi_r^{\mathrm{div}}(u\bar g_r+\mathcal L_{B_rf}\bar g_r)$
gives the asserted right inverse. For $h\in V_r$, the tensor
$h-K_r\Lambda_rh$ belongs to $Z_r$, so the distance from $h$
to $Z_r$ is at most $\|K_r\Lambda_rh\|_{H^1}$. This proves the
second estimate.
\end{proof}

\subsection{Passage to the weak constraint space}

The correction of the two curvature variations also gives an
approximation by smooth constrained tensors. We only need its
boundedness for each fixed radius in this argument.

\begin{lemma}[Approximation preserving the constraints]\label{lem:weak-density}
Let $0<r\leq\pi/2$. Suppose that $h\in H^1(D_r)$ is a symmetric
two-tensor with $h^T=0$, $\divg_{\gbar}h=0$ and
$(\Lambda_r h)(\varphi)=0$ for every $\varphi\in H^1(D_r)$.
There are smooth symmetric tensors $h_j$ on the closed cap such
that
\[
 h_j^T=0,\qquad \divg_{\gbar}h_j=0,\qquad L_rh_j=M_rh_j=0,
 \qquad \|h_j-h\|_{H^1(D_r)}\longrightarrow0 .
\]
\end{lemma}

\begin{proof}
We first approximate $h$ in $H^1$ by smooth tensors $t_j$ having
zero tangential boundary value. In a boundary chart use a smooth
frame with last vector normal and all other vectors tangent on
$\Sigma$. After localization by a partition of unity, each
tangential-tangential coefficient has zero trace on the flat
face of the chart. Extend these coefficients oddly across that
face and the remaining coefficients evenly. The extensions
belong to $H^1$ because their traces agree from both sides.
Convolution with a kernel even in the normal coordinate preserves
the odd symmetry, so the smoothed tangential coefficients still
vanish on the face. Interior smoothing and summation over the
charts complete the construction of $t_j$.

Write $\Pi=\Pi_r^{\mathrm{div}}$ at this fixed radius.
The Dirichlet projection preserves the tangential boundary
value because the projecting vector field vanishes there. It
also preserves smoothness, and $\Pi h=h$. Hence
$\|\Pi t_j-h\|_{H^1}\leq C_r\|t_j-h\|_{H^1}$. Now put
\[
                         h_j=\Pi t_j-K_r\Lambda_r\Pi t_j .
\]
The functional $\Lambda_r\Pi t_j$ annihilates the static
functions and has smooth interior and boundary densities by
\eqref{hc:jointformula}. On a proper cap we use the right inverse of
Lemma~\ref{hc:globalcorrection}. At the hemisphere we use
Proposition~\ref{hc:rightinverse} directly. In particular,
we never have to invert the scalar Dirichlet operator on its
kernel at the hemisphere. In both cases the correction is
smooth, has zero tangential boundary value and is divergence free. Applying $\Lambda_r$ to the last display
gives $\Lambda_rh_j=0$. Testing \eqref{hc:jointformula} first
with interior test functions gives $L_rh_j=0$. Testing next with
arbitrary smooth boundary values gives $M_rh_j=0$.

Since $\Lambda_r h=0$, the norm of the correction is bounded by
\[
 \|K_r\Lambda_r\Pi t_j\|_{H^1}
 \leq C_r\|\Lambda_r(\Pi t_j-h)\|_{(H^1)^*}
 \leq C_r\|\Pi t_j-h\|_{H^1}.
\]
It follows that $\|h_j-h\|_{H^1}\leq C_r\|t_j-h\|_{H^1}\to0$.
\end{proof}

In \eqref{eq:positivity-local-form} the interior products contain
at most one derivative on each factor. For example,
$d|h|^2=2\langle\nbar h,h\rangle$ is a product of two $L^2$
fields, and the boundary term involves only the $L^2$ trace of
$h(N,\cdot)^T$. By polarization, Cauchy--Schwarz and the trace
inequality the difference of the two values at $h_j$ and $h$ is
bounded by
\[
          C_r(\|h_j\|_{H^1}+\|h\|_{H^1})\|h_j-h\|_{H^1}.
\]
Thus the integral formula gives the continuous extension of $P_r$
to the weak constraint space. For $0<r<\pi/2$, applying the
smooth estimate to $h_j$ and passing to the limit gives
\[
                     P_r(h)\geq\gamma_n\cos r\,\mathcal H_r(h)^2.
\]
The radius was fixed only for the approximation, so the constant
$\gamma_n$ is the same for all proper caps. This completes the
proof of Proposition~\ref{prop:quadraticbound} and the lower
bound in Theorem~\ref{thm:spinorquadratic}.

\subsection{A change of coordinates fixing the boundary}\label{lem:gauge}

Suppose $g^T=\gbar^T$ on $\Sigma$. For $0<\beta<1$ and
$\|g-\gbar\|_{2,\beta;r}$ sufficiently small, there is a
$C^{3,\beta}$ diffeomorphism $F$ fixing $\Sigma$ pointwise such that
\begin{equation}\label{eq:divergence-gauge}
 \begin{aligned}
 h&=F^*g-\gbar,\qquad \divg_{\gbar}h=0,\qquad h^T=0,\\
 \|h\|_{2,\beta;r}&\leq C\|g-\gbar\|_{2,\beta;r}.
 \end{aligned}
\end{equation}
The threshold and $C$ are uniform for $0<r\leq R$.

On $r_0\leq r\leq R$, with $r_0>0$ and $n<p<\infty$, we
also have a uniform estimate using only one derivative. For smooth
$g$ with $\|g-\gbar\|_{W^{1,p}(\gbar)}$ sufficiently small we can
impose the same divergence and boundary conditions with
\begin{equation}\label{eq:sobolev-gauge}
 \|F^*g-\gbar\|_{W^{1,p}(\gbar)}
              \leq C\|g-\gbar\|_{W^{1,p}(\gbar)} .
\end{equation}
In both assertions $F$ is smooth up to the boundary when $g$ is smooth.

Pull the two metrics back to the unit ball by $y\mapsto\exp_o(ry)$
and divide by $r^2$. Write the resulting metrics as $G$ and $G+H$,
where in polar coordinates $y=\rho\omega$ we have
\[
 G=d\rho^2+r^{-2}\sin^2(r\rho)\,\sigma .
\]
In Cartesian coordinates the family is smooth down to the Euclidean
limit at $r=0$. Indeed, the radial eigenvalue is one and the
tangential eigenvalue differs from one by $r^2\rho^2$ times a
smooth even function of $r\rho$. Since $2r/\pi\leq\sin r\leq r$,
the component norm $\|H\|_{C^{2,\beta}}$ is uniformly equivalent
to $\|g-\gbar\|_{2,\beta;r}$. For $r\geq r_0$ the same holds for
$\|H\|_{W^{1,p}}$ and $\|g-\gbar\|_{W^{1,p}(\gbar)}$.

We solve for the inverse change of coordinates $Y=\Id+V$ on the
unit ball. The equation is
\[
 \mathcal F(V,H)=\divg_{Y^*G}(G+H-Y^*G)=0,
 \qquad V|_{\partial B_1}=0 .
\]
Only the smooth reference metric is composed with $Y$. Indeed,
\[
 (Y^*G)_{ij}=G_{ab}(Y)\,\partial_iY^a\,\partial_jY^b .
\]
With zero trace imposed on $V$, the two maps
\[
 \begin{aligned}
 \mathcal F\colon W^{2,p}\times W^{1,p}&\longrightarrow L^p,\\
 \mathcal F\colon C^{3,\beta}\times C^{2,\beta}&\longrightarrow C^{1,\beta}
 \end{aligned}
\]
are smooth near zero.
For the first map, $W^{1,p}$ is an algebra embedded in $C^0$,
and taking the divergence introduces at most one factor in $L^p$,
either $D^2V$ or $DH$. The second map follows from the same
product and chain rules.

At the origin the derivative in $V$ is
$\mathcal L V=-\divg_G\mathcal L_VG$. Its symbol is
$|\xi|_G^2\Id+\xi^\sharp\otimes\xi$. The Dirichlet system is
strongly elliptic and self-adjoint, and integration by parts gives
\[
 \int_{B_1}\langle\mathcal L V,V\rangle_G\,dv_G
       =\tfrac12\int_{B_1}|\mathcal L_VG|_G^2\,dv_G .
\]
A Killing field vanishing on the boundary has zero tangential
derivatives there. The Killing equation then gives zero normal
derivative as well, so the field vanishes by uniqueness along
geodesics. This applies also at $r=0$. Fredholm theory and the
Dirichlet estimates~\cite{ADN} give an inverse in both pairs of
spaces. The maps depend smoothly on $r$ on the fixed ball.
The implicit function theorem with parameter and compactness of
$[0,R]$ therefore give uniform thresholds and bounds
\[
 \|V\|_{W^{2,p}}\leq C\|H\|_{W^{1,p}},\qquad
 \|V\|_{C^{3,\beta}}\leq C\|H\|_{C^{2,\beta}}
\]
under the respective smallness assumptions.

We verify smoothness for smooth $H$ even when only the Sobolev
norm is small. Write the equation as $A D^2V+B=0$, where $A$
depends smoothly on $y,V,DV,H$ and $B$ may also involve $DH$.
Write $\mathcal L=A_0D^2+B_1$ with $B_1$ of order at most one.
For $0<\gamma<1-n/p$, Morrey's estimate makes $A-A_0$ small
in $C^{0,\gamma}$. Freeze the coefficients at the solution and write
\[
 \bigl(\mathcal L+(A-A_0)D^2\bigr)V=B_1V-B .
\]
The right side belongs to $C^{0,\gamma}$, with no smallness
required of its norm. The operator on the left is invertible by
perturbation in both the $W^{2,p}$ and $C^{2,\gamma}$ Dirichlet
problems. Uniqueness in $W^{2,p}$ identifies $V$ with the
$C^{2,\gamma}$ solution. Each further application of boundary
Schauder regularity gains one derivative, since $A$ and $B$
involve at most $DV$. This also gives smoothness starting from
the $C^{3,\beta}$ solution.

Finally $\|DV\|_\infty<1/2$ gives injectivity, and the homotopy
$\Id+tV$ fixing the boundary gives surjectivity by degree.
Put $F=Y^{-1}$. Pulling back the equation by $F$ gives
$\divg_G(F^*(G+H)-G)=0$. Since $F$ fixes the boundary, its
differential fixes the tangential vectors there. To estimate the
pullback, differentiate $Y\circ F=\Id$ twice to obtain
\[
 DF=(DY\circ F)^{-1},\qquad
 D^2F=-DF\,(D^2V\circ F)[DF,DF].
\]
The Jacobians are uniformly bounded above and away from zero. These
formulas and $F-\Id=-V\circ F$ give
$\|F-\Id\|_{W^{2,p}}\leq C\|V\|_{W^{2,p}}$. One more
differentiation gives the corresponding $C^{3,\beta}$ bound.
In the product
\[
 F^*(G+H)=(DF)^t\bigl(G\circ F+H\circ F\bigr)DF
\]
composition with $F$ is bounded on $W^{1,p}$ by change of
variables. In the H\"older case the chain rule gives boundedness
on $C^{2,\beta}$. The difference $G\circ F-G$ is bounded in each norm by
$C$ times the corresponding norm of $F-\Id$, since $G$ is smooth.
Expanding the product and restoring the scale proves
\eqref{eq:divergence-gauge} and \eqref{eq:sobolev-gauge}.

\section{Rigidity with a bound on one derivative}\label{sec:wp}

We now prove Theorem~\ref{thm:first-order}. Throughout this section
$n<p<\infty$ and $r_0\leq r\leq R=\pi/2$, where $r_0>0$ is fixed.
There are two places where the number of derivatives matters.
We need the spinor height to be positive, even though its round
boundary value $\cos r$ is tending to zero. For this we estimate
the spinors in $W^{1,p}$. We also have to estimate the two
curvature differences. Here we will use their sign before
estimating their size.

\subsection{Choosing the boundary spinors}\label{sec:normalization}

Let us explain what we need from the choice of the incoming
spinors. If the metric varies in a direction $z\in Z_r$, we want
the first variation of $b_\Psi$ to vanish on $\Sigma$. Indeed,
a normal displacement of the equator changes the mean curvature,
and its mixed term with $z$ pairs this change with the boundary
value of the height variation. We are free to choose the incoming
data for this purpose, since the quadratic form on $Z_r$ is
independent of which solution of the linearized Dirac equation
we choose. We shall make the choice for every $h$ with $h^T=0$, as we also need to evaluate
the quadratic form on metrics which satisfy the curvature
inequalities.

As before, we identify the caps by radial dilation.
The induced boundary measures then differ by constant factors.
In particular the space of functions of mean zero on the boundary
is the same for all these radii. Put $\lambda=n/2$ and write
\[
 \Xi=\Gamma\Phi Q_0,\qquad
 \mathcal F_r u=\frac2m\operatorname{Re}\tr(\Xi^*u),\qquad
 \mathcal P_0 f=f-\frac1{|\Sigma|}\int_\Sigma f\,d\sigma .
\]
For $\Psi_t=\Phi+t\phi+o(t)$, differentiation of the two
spinor factors in the height gives
\[
 \left.\frac d{dt}\right|_0 b_{\Psi_t}
 =\frac1m\operatorname{Re}\tr
       \bigl(Q_0\phi^*\Gamma\Phi+Q_0\Phi^*\Gamma\phi\bigr)
 =\mathcal F_r\phi .
\]
The two traces have equal real parts because $Q_0$ and $\Gamma$
are Hermitian. The matrix $\Xi$ is unitary and
\eqref{eq:opposite-frame} gives
\begin{equation}\label{norm:Xi-boundary}
             \Xi=(c-aC)\Phi\quad\text{on }\Sigma,
             \qquad c=\cos r,\qquad a=\sin r.
\end{equation}

Suppose that we have already solved the linearized Dirac equation
for $\phi$. Adding a solution of $(D_{\gbar}-\lambda)\chi=0$
preserves its interior equation and adds $\mathcal F_r\chi$
to the variation of the height. The following observation lets
us prescribe the part of this boundary variation with mean zero,
uniformly up to the hemisphere.

\begin{lemma}[Prescribing the scalar boundary value]\label{lem:normalizer}
For each smooth real function $f$ of mean zero on $\Sigma$ there
is a spinor matrix $\chi_f$, depending real linearly on $f$, such
that
\[
       (D_{\gbar}-\lambda)\chi_f=0\quad\text{in }D_r,\qquad
       \mathcal F_r(\chi_f|_\Sigma)=f .
\]
One can choose the solution operators to depend smoothly on $r$
and to satisfy
\begin{equation}\label{norm:uniform-bounds}
\begin{aligned}
 \|\chi_f\|_{H^1(D_r)}
       &\leq C\|f\|_{H^{1/2}(\Sigma)},\\
 \|\chi_f\|_{W^{1,p}(D_r)}
       &\leq C\|f\|_{W^{1-1/p,p}(\Sigma)} .
\end{aligned}
\end{equation}
The construction applies to mean-zero data in either of these
boundary spaces. The constants are uniform on $[r_0,R]$.
\end{lemma}

\begin{proof}
Let $u$ be a real function on the round cap. The Killing equation
gives
\[
 (D_{\gbar}-n/2)(u\Phi)=\ccl(du)\Phi .
\]
To see how to cancel this term, choose a round orthonormal frame
which is normal at the point under consideration. Write
$c_i=\ccl(e_i)$. Differentiating $\ccl(du)\Phi$ gives
\[
 D_{\gbar}(\ccl(du)\Phi)
 =\sum_{i,j}(\nbar_i\nbar_j u)c_ic_j\Phi
             -\frac12\sum_i c_i\ccl(du)c_i\Phi .
\]
The first sum is $-(\Delta u)\Phi$ by symmetry of the Hessian.
For the second, the relation $c_ic_jc_i=c_j-2\delta_{ij}c_i$
gives $\sum_i c_ic_jc_i=(n-2)c_j$. Subtracting
$(n/2)\ccl(du)\Phi$ therefore gives
\[
 (D_{\gbar}-n/2)(\ccl(du)\Phi)
        =-(\Delta u)\Phi-k\ccl(du)\Phi .
\]
Adding $k$ times the first identity, we obtain
\begin{equation}\label{eq:harmonic-spinor}
 (D_{\gbar}-n/2)\bigl((kuI+\ccl(du))\Phi\bigr)
                                  =-(\Delta u)\Phi .
\end{equation}
Thus a harmonic function gives a solution of the homogeneous
Dirac equation. Let us compute its contribution to the height.
Since $\Xi=(bI-\ccl(db))\Phi$ and $\Phi$ is unitary, we have
\[
\begin{aligned}
 \mathcal F_r\bigl((kuI+\ccl(du))\Phi\bigr)
 &=\frac{2}{m}\Re\tr\bigl((bI+\ccl(db))(kuI+\ccl(du))\bigr)\\
 &=2\bigl(kbu-\langle db,du\rangle\bigr).
\end{aligned}
\]
Indeed, the terms with a single Clifford vector have zero trace,
and the product of the two Clifford vectors gives
\[
 m^{-1}\Re\tr(\ccl(db)\ccl(du))=-\langle db,du\rangle .
\]
On $\Sigma$ we have $b=c$ and $\nbar b=-aN$, where $N$ points
outward. It follows that the required boundary value is obtained
by solving
\begin{equation}\label{eq:height-robin}
 \Delta u=0\quad\text{in }D_r,\qquad
 a\,\partial_Nu+kc\,u=\tfrac12 f\quad\text{on }\Sigma,
 \qquad \int_\Sigma u\,d\sigma=0 .
\end{equation}
Indeed, we then take $\chi_f=(kuI+\ccl(du))\Phi$.
For $r<R$, integrating the boundary equation and using
$\int_\Sigma\partial_Nu=\int_{D_r}\Delta u=0$ already gives the
last condition. At $r=R$ the Robin condition becomes a Neumann
condition. The assumption $\int_\Sigma f=0$ is precisely its
compatibility condition, and the last equation fixes the additive
constant.

We verify that this choice gives estimates uniform in $r$.
Write $\overline u_\Sigma=|\Sigma|^{-1}\int_\Sigma u\,d\sigma$.
It is convenient to add $\overline u_\Sigma$ to the left side of
the boundary equation. Integrating this modified equation gives
$(1+kc)\overline u_\Sigma=0$, so for our data it is equivalent
to \eqref{eq:height-robin} at every radius. The weak equation is
\[
 a\int_{D_r}\langle du,dv\rangle\,dv_{\gbar}
 +kc\int_\Sigma uv\,d\sigma
 +|\Sigma|\overline u_\Sigma\,\overline v_\Sigma
 =\frac12\int_\Sigma fv\,d\sigma,\qquad v\in H^1(D_r).
\]
The left side with $v=u$ controls $\|u\|_{H^1}^2$ uniformly.
Indeed $a\geq\sin r_0>0$, $kc\geq0$, and
\[
 \|u\|_{L^2(D_r)}^2
 \leq C\left(\|du\|_{L^2(D_r)}^2+|\Sigma|\,|\overline u_\Sigma|^2\right).
\]
To see the last inequality, subtract the interior average of $u$
and use Poincar\'e's inequality. The trace estimate then bounds
the difference of the two averages by $C\|du\|_2$. Both constants
are uniform on the fixed ball since $r_0\leq r\leq R$.

Coercivity gives a unique weak solution. The extra boundary term
is a constant, so ordinary Robin regularity, including Neumann
regularity when $c=0$, applies after moving it to the right.
More explicitly, the map
\[
 u\longmapsto
 \bigl(-\Delta u,\ a\,\partial_Nu+kc\,u+\overline u_\Sigma\bigr)
\]
is an isomorphism from $W^{2,t}$ to
$L^t\oplus W^{1-1/t,t}(\Sigma)$ for $t=2,p$. Indeed, for smooth
data the preceding weak solution is smooth. The scalar boundary
estimate~\cite{ADN} bounds its $W^{2,t}$ norm by the data in
these spaces and its $L^t$ norm. The boundary average moved to
the right is controlled by the weak estimate since $t\geq2$.
For general interior data the weak equation has the additional
interior integral on the right multiplied by $a$. Compactness of
$W^{2,t}\hookrightarrow L^t$ and uniqueness remove the last
$L^t$ norm of the solution. Approximation by smooth data gives
surjectivity.

On the fixed ball the coefficients, the normal and the boundary
average vary smoothly with $r$. Since the modified problem is
invertible also at $R$, its inverse varies smoothly in operator
norm and is uniformly bounded on $[r_0,R]$. Taking zero interior
data gives
\[
 \|u\|_{W^{2,t}}\leq C\|f\|_{W^{1-1/t,t}(\Sigma)},\qquad t=2,p.
\]
The formula for $\chi_f$ uses just one derivative of $u$, which
proves \eqref{norm:uniform-bounds} and the asserted dependence
on $r$.
\end{proof}

Before applying the lemma, let us specify how we differentiate
the spinors. Near the boundary we use the identification which
fixes the tangential vectors on $\Sigma$ and matches the two unit
normals. We extend it into a reference collar of fixed width less
than $r_0/2$. On each leaf take the positive symmetric isometry
between the two induced metrics and send the round unit normal
of the leaf to its $g$-unit normal. On $\Sigma$ this gives the
required identification since $h^T=0$. Relative to the positive
symmetric isometry on the full tangent space, the resulting
isometry is a rotation close to the identity. Multiplying its
logarithm by a fixed radial cutoff and exponentiating, we obtain
the positive symmetric identification away from the collar.
We take the spin lift through the identity. This construction
uses the value of $g$ at each interior point of the collar. Thus
a single differentiation of the identification involves at most
one derivative of $g$. On the boundary $C$, $P_\pm$, $\Gamma$
and $\mathcal A$ are fixed in this representation.

For the projected Dirac problem we use the two estimates
\begin{equation}\label{eq:mit-estimates}
 \|v\|_{W^{1,t}}\leq C\left(\|(D_{\gbar}-\lambda)v\|_{L^t}
             +\|P_+v\|_{W^{1-1/t,t}(\Sigma)}\right),\qquad t=2,p .
\end{equation}
Let us verify the boundary estimate. Subtract a bounded $W^{1,t}$
extension of the prescribed trace $P_+v$. In a local orthonormal
spin frame adapted to the boundary, $C$ is a fixed matrix there.
The remaining trace satisfies $P_+v=0$, or equivalently $-iCv=v$.
Freeze the principal part at a boundary point and take orthonormal
coordinates there, with $x_n$ increasing inward. For the resulting
operator $D_*=C\partial_n+D_T$, extend a spinor supported in this
chart across the boundary by
\[
 \widetilde v(x',-x_n)=-iC v(x',x_n),\qquad x_n>0.
\]
The traces agree. Since $C$ commutes with the normal coefficient
and anticommutes with the tangential ones, differentiation gives
\[
 D_*\widetilde v(x',-x_n)=iC(D_*v)(x',x_n).
\]
There is no measure supported on the boundary in this derivative.
On $\mathbb R^n$, $D_*^2=-\Delta$, so the operators
$\partial_jD_*(-\Delta)^{-1}$ are sums of products of Riesz
transforms with constant matrix coefficients. Their $L^t$ bounds
give $\|\partial v\|_{L^t}\leq C\|D_*v\|_{L^t}$ in the half-space.

On a sufficiently small chart the oscillation of the principal
matrices times $C$ is less than $1/2$, so its contribution to
$\|\partial v\|_{L^t}$ can be absorbed. The lower order terms and
derivatives of cutoffs cost $C\|v\|_{L^t}$. The same argument
without reflection applies in the interior. Summing in fixed
charts and restoring the trace extension gives
\eqref{eq:mit-estimates} with this additional $L^t$ norm.
If the latter could not be removed, we could take a sequence
of unit $W^{1,t}$ norm whose data tend to zero. A subsequence
converges weakly in $W^{1,t}$ and strongly in $L^t$. Its limit
belongs to $H^1$ and solves the homogeneous problem. It vanishes
by the argument following \eqref{eq:original-MIT}, also at $R$.
The estimate with the extra term now gives a contradiction.

Smooth solvability and approximation give the inverse for
$L^t$ interior data and boundary data in the range of $P_+$ in
$W^{1-1/t,t}(\Sigma)$. In the radial identification we match
orthonormal tangential frames and unit normals. The projection
is then fixed and the interior operator varies smoothly in $r$.
The inverse depends smoothly on $r$ by the inverse map on bounded
isomorphisms. This gives uniform bounds on $[r_0,R]$.

We now choose the first spinor variation. Write $D'_{\gbar}[h]$
for the derivative in the collar identification. Define
$\phi_r^{\rm MIT}(h)$ as the unique solution of the linearized
equation with the incoming part kept fixed, namely
\[
 (D_{\gbar}-\lambda)\phi_r^{\rm MIT}(h)
       =-D'_{\gbar}[h]\Phi,\qquad
 P_+\phi_r^{\rm MIT}(h)|_\Sigma=0 .
\]
If we first compute a spinor derivative $\phi$ in the positive
symmetric frame, its boundary representative here is
$\phi|_\Sigma-B_h\Phi$ by \eqref{eq:boundaryrotation}. This
change does not affect the scalar derivative. Indeed, $B_h$ is
skew-Hermitian and commutes with $\Gamma$, so
\[
 2\operatorname{Re}\tr(Q_0\Phi^*\Gamma B_h\Phi)
   =\operatorname{Re}\tr
       \bigl(Q_0\Phi^*(\Gamma B_h+B_h^*\Gamma)\Phi\bigr)=0.
\]
The same argument applies to the infinitesimal spin rotation
inside the collar.

Now put
\[
\begin{aligned}
 \beta_r^{\rm MIT}(h)&=\mathcal F_r\phi_r^{\rm MIT}(h),\\
 f_r(h)&=-\mathcal P_0\bigl(\beta_r^{\rm MIT}(h)|_\Sigma\bigr),\\
 \phi_r(h)&=\phi_r^{\rm MIT}(h)+\chi_{f_r(h)} .
\end{aligned}
\]
The interior equation is unchanged, and the boundary value of
the scalar derivative is exactly
\[
 (\mathcal F_r\phi_r(h))|_\Sigma
    =\beta_r^{\rm MIT}(h)|_\Sigma+f_r(h)
    =\frac1{|\Sigma|}\int_\Sigma\beta_r^{\rm MIT}(h)\,d\sigma .
\]
The source $D'_{\gbar}[h]\Phi$ is a linear combination of $h$
and $\nbar h$ with smooth uniformly bounded coefficients. The
inverse estimate, the trace theorem and
\eqref{norm:uniform-bounds} give in succession
\[
\begin{aligned}
 \|\phi_r^{\rm MIT}(h)\|_{H^1}
   &\leq C\|D'_{\gbar}[h]\Phi\|_2\leq C\|h\|_{H^1},\\
 \|\chi_{f_r(h)}\|_{H^1}
   &\leq C\|f_r(h)\|_{H^{1/2}(\Sigma)}
    \leq C\|\phi_r^{\rm MIT}(h)\|_{H^1}.
\end{aligned}
\]
Likewise the $L^p$ norm of the source is bounded by
$C\|h\|_{W^{1,p}}$. For $t=p$ we obtain
\[
\begin{aligned}
 \|\phi_r^{\rm MIT}(h)\|_{W^{1,p}} &\leq C\|h\|_{W^{1,p}},\\
 \|\chi_{f_r(h)}\|_{W^{1,p}}
 &\leq C\|f_r(h)\|_{W^{1-1/p,p}(\Sigma)}
       \leq C\|\phi_r^{\rm MIT}(h)\|_{W^{1,p}} .
\end{aligned}
\]
The linearized source, the MIT inverse, the trace and the
correction operator depend smoothly on $r$ under the chosen
identifications. Their composition $h\mapsto\phi_r(h)$ therefore
depends smoothly on $r$ in the operator norm from $H^1$ to $H^1$.

For $z\in Z_r$ it remains to show that the constant left on
$\Sigma$ is zero. We first show that the rotation average of
$z$ about the pole vanishes. The equations defining $Z_r$ are
invariant under these rotations. The average is of the form
$u(s)\,ds^2+v(s)\sin^2s\,\sigma$, and its trace $t=u+kv$ is
radial. Apply \eqref{hc:weakconstraint} to the averaged tensor.
Its mixed boundary component and divergence vanish, so
\[
          \int_{D_r}(\langle dt,d\varphi\rangle-kt\varphi)
                             \,dv_{\gbar}=0
                    \qquad(\varphi\in H^1(D_r)).
\]
Thus $t$ solves the homogeneous Neumann equation
$(\Delta+k)t=0$ and is smooth by elliptic regularity.
In particular
\[
       (\sin^ks\,t')'=-k\sin^ks\,t,\qquad t'(r)=0 .
\]
If $t(0)=0$, integration of this equation gives
$|t'(s)|\leq Cs\sup_{[0,s]}|t|$ near zero, and a second
integration forces $t=0$ there. Uniqueness then gives $t=0$
throughout the cap. Otherwise normalize $t(0)=1$. If $t$ had
a first zero at $s_0\leq R$, it would be a Dirichlet eigenfunction
on $D_{s_0}$ with eigenvalue $k$. By domain monotonicity the
first eigenvalue there is at least $n$, the first eigenvalue of
the hemisphere with positive eigenfunction $\cos s$. Since
$k=n-1$, this is impossible. Positivity of $t$ now gives
\[
             t'(r)=-\frac{k}{\sin^k r}
                    \int_0^r t(s)\sin^ks\,ds<0,
\]
again a contradiction. Hence $t=0$. The radial divergence of
the averaged tensor is $u'+k\cot s\,(u-v)$. Substituting
$v=-u/k$ gives $(\sin^n s\,u)'=0$. Any nonzero solution
would have $|u|^2\sin^k s$ proportional to $\sin^{-n-1}s$
near the pole, contradicting the $L^2$ bound. This proves the
vanishing of the average also for $H^1$ variations.

To pass to the spinors, lift the rotations to $\operatorname{Spin}(n)$.
Each lifted rotation carries $\Phi$ to $\Phi B$ with $B$ a
constant unitary matrix, since both frames are parallel for
$\nabla^K$. The endomorphism $(b+\ccl(db))\Gamma$ is invariant
under the rotations. Writing it as $\Phi Q_0\Phi^*$ gives
$BQ_0B^*=Q_0$. Thus, after multiplying the rotated frame on
the right by $B^*$, the reference frame is fixed and the scalar
height transforms by ordinary rotation of its argument. The
collar identification, the linearized equation and the projection
$P_+$ all respect this action. Uniqueness of the MIT solution
therefore gives
\[
      \beta_r^{\rm MIT}(\mathcal R^*z)
           =\mathcal R^*\beta_r^{\rm MIT}(z)
\]
for every rotation $\mathcal R$ about the pole. Averaging and
using linearity, the left side is zero. On $\Sigma$ the right
side averages to the boundary mean, by transitivity of the
rotations. We conclude that
\begin{equation}\label{norm:linear-boundary-zero}
 \phi_r(z)=\phi_r^{\rm MIT}(z)+\chi_{f_r(z)},\qquad
 \left.\frac2m\operatorname{Re}\tr
          (Q_0\Phi^*\Gamma\phi_r(z))\right|_\Sigma=0
                          \quad (z\in Z_r).
\end{equation}

For the rest of the local argument $\widehat P_r$ and
$\mathcal B_r$ denote the quadratic form and its polarization
in \eqref{eq:chosen-quadratic} for this choice of spinors.
On $Z_r$ we have $\widehat P_r(z)=P_r(z)$.

Let us relate this choice to the identification used in
Theorem~\ref{thm:spinorquadratic}. Write $\dot{\mathcal R}_r[h]$ for the derivative
at $t=0$ of the spin rotation from the collar frame to the symmetric
frame for $\gbar+th$. Its boundary value is $B_h$ in
\eqref{eq:boundaryrotation}. Differentiating the change of frame
gives
\[
       \phi_r^{\rm sym}(h)=\phi_r(h)+\dot{\mathcal R}_r[h]\Phi .
\]
At each point $\dot{\mathcal R}_r[h]$ depends only on the value of $h$ there
and on the fixed smooth cutoff in the collar. Thus the map
$h\mapsto \dot{\mathcal R}_r[h]\Phi$ is bounded from $H^1$ to $H^1$ and depends smoothly on $r$.
We have proved the same properties for $h\mapsto\phi_r(h)$.
In either frame, integration in the radius on the fixed ball gives
\[
 \|\phi_r(h)-\phi_R(h)\|_{H^1}
 \leq\int_r^R\|\partial_s\phi_s(h)\|_{H^1}\,ds
 \leq C(R-r)\|h\|_{H^1}.
\]
The spinor expression is invariant under this change of frame.
We continue to use the collar identification. Thus the restriction
of $\phi_r(h)$ to the boundary already includes the infinitesimal
rotation in \eqref{eq:boundaryrotation}.

\subsubsection{The error in the spinor identity}

We have solved the linearized Dirac equation at the round metric.
Let us see why this suffices. In the collar identification put
\begin{equation}\label{eq:trial}
 g=\gbar+h,\qquad \Psi_*=\Phi+\phi_r(h),\qquad
 Z_*=(D_g-n/2)\Psi_* .
\end{equation}
For a smooth function $\varphi$ write
\begin{equation}\label{eq:joint-measure}
 T_g(\varphi)=\int_{D_r}(R[g]-nk)\varphi\,dv_g
               +2\int_\Sigma(H_g-H_0)\varphi\,d\sigma .
\end{equation}
The identity for an arbitrary spinor in
Proposition~\ref{prop:dynamicidentity} reads
\begin{equation}\label{eq:trial-balance}
 -\tfrac14 T_g(b_{\Psi_*})
 =\mathscr P_r(g,\Psi_*)+\int_{D_r}q(Z_*,Z_*)\,dv_g .
\end{equation}
The last integral has no definite sign. The important point is
that it contains two factors of $Z_*$ and the linear part of
$Z_*$ is zero.

\begin{lemma}[The spinor remainder]\label{lem:tame}
Suppose $h$ is smooth and $h^T=0$. For
$\varepsilon=\|h\|_{W^{1,p}}\leq\varepsilon_0$, the spinor
in \eqref{eq:trial} satisfies
\begin{equation}\label{norm:height-positive}
 \|b_{\Psi_*}-b\|_\infty\leq C\varepsilon,\qquad
 \|Z_*\|_{L^2(g)}\leq C\varepsilon\|h\|_{H^1}.
\end{equation}
Moreover,
\begin{equation}\label{norm:energy-remainder}
 \left|-\tfrac14 T_g(b_{\Psi_*})-\widehat P_r(h)\right|
                \leq C\varepsilon\|h\|_{H^1}^2 .
\end{equation}
The constants $C,\varepsilon_0$ are uniform for $r_0\leq r\leq R$.
\end{lemma}

\begin{proof}
Write $\phi=\phi_r(h)$. The estimates for the two summands of
$\phi$ give
\[
 \|\phi\|_{H^1}\leq C\|h\|_{H^1},\qquad
 \|\phi\|_{W^{1,p}}\leq C\varepsilon .
\]
Since $p>n$, we have $\|\phi\|_\infty+\|h\|_\infty\leq C\varepsilon$.
Expanding the two factors of the height gives
\[
 b_{\Psi_*}-b=\mathcal F_r\phi+q(\phi,\phi).
\]
The two terms on the right are bounded by $C\varepsilon$ and
$C\varepsilon^2$, respectively. In particular
$b_{\Psi_*}\geq c/2$ if $C\varepsilon\leq c/2$, since $b=\cos s\geq c$.

We next estimate the Killing derivative $W=\nabla_g^K\Psi_*$.
Denote its linear part by $w$. As $\nabla_{\gbar}^K\Phi=0$,
\[
\begin{aligned}
 w&=(\nabla^K)'_{\gbar}[h]\Phi+\nabla_{\gbar}^K\phi,\\
 W-w&=\bigl(\nabla_g^K-\nabla_{\gbar}^K
                    -(\nabla^K)'_{\gbar}[h]\bigr)\Phi
          +(\nabla_g^K-\nabla_{\gbar}^K)\phi .
\end{aligned}
\]
We use orthonormal frames related by the chosen identification,
so the Clifford matrices $c_i$ in the contraction are fixed. The
linearized Dirac equation says precisely that $\sum_i c_iw_i=0$.
Consequently
\[
             Z_*=\sum_i c_i(W_i-w_i),\qquad
             |Z_*|\leq\sqrt n\,|W-w| .
\]

For clarity, in a fixed chart each component of the Killing
connection has the form
\[
 A^j(x,g)\partial_j+B(x,g)+B^j(x,g)\partial_jg ,
\]
where the last coefficient acts linearly on the entries of
$\partial_j g$. The coefficient functions are smooth in the metric
entries. This follows by differentiating the orthonormal frame
once, including the rotation in the collar. Their first two
metric derivatives are bounded uniformly on a fixed neighborhood
of the round metrics. Taylor's formula therefore gives
\[
\begin{aligned}
 |w|&\leq C\bigl(|h|+|\nbar h|+|\phi|+|\nbar\phi|\bigr),\\
 |W-w|&\leq C\bigl(|h|^2+|h||\nbar h|
             +|h||\nbar\phi|+(|h|+|\nbar h|)|\phi|\bigr).
\end{aligned}
\]
For example, the coefficient of $\partial_jh$ remaining after
subtraction of the linear term is $B^j(x,g)-B^j(x,\gbar)$, of
size $O(|h|)$. Taking the undifferentiated factors in $L^\infty$
and the others in $L^2$ yields
\[
 \|w\|_2+\|W\|_2\leq C\|h\|_{H^1},\qquad
 \|W-w\|_2\leq C\varepsilon\|h\|_{H^1}.
\]
This proves the estimate for $Z_*$. Since $|q(U,V)|\leq
m^{-1}|U||V|$, the last integral in \eqref{eq:trial-balance}
has absolute value at most $C\varepsilon^2\|h\|_{H^1}^2$.

In our boundary identification $\eta=\phi|_\Sigma=\dot\eta$
exactly. Both the operator $S$ and the measure on $\Sigma$ are
fixed. Thus the boundary term of $\mathscr P_r(g,\Psi_*)$ is
already its quadratic term. In the interior the volume ratio is
$1+O(\varepsilon)$. Subtracting the pairing of $w$ with itself
from that of $W$ with itself therefore gives
\[
\begin{aligned}
 |\mathscr P_r(g,\Psi_*)-\widehat P_r(h)|
 &\leq C\varepsilon\|W\|_2^2+
       C(\|W\|_2+\|w\|_2)\|W-w\|_2\\
 &\leq C\varepsilon\|h\|_{H^1}^2 .
\end{aligned}
\]
Together with \eqref{eq:trial-balance} this proves
\eqref{norm:energy-remainder}.
\end{proof}

\subsection{The mixed quadratic terms}
\label{sec:nonlinear}

Let us first compare the quadratic form with the one obtained by
keeping the height fixed. Recall from Section~\ref{sec:positivity}
that $I(g)=T_g(b)$, where $b=\cos s$. For any smooth $h$ with
$h^T=0$ put $\beta_h=\mathcal F_r\phi_r(h)$. Along $g_\rho=
\gbar+\rho h$ the height of $\Phi+\rho\phi_r(h)$ is
$b+\rho\beta_h+O(\rho^2)$. Since $T_{\gbar}=0$ and
$T'_{\gbar}[h]=\Lambda_rh$ by \eqref{hc:jointformula}, we have
\[
\begin{aligned}
 T_{g_\rho}(b_{\Phi+\rho\phi_r(h)})
  &=I(g_\rho)+\rho^2(\Lambda_rh)(\beta_h)+O(\rho^3).
\end{aligned}
\]
The Dirac error is $O(\rho^2)$, so its square contributes
nothing at order two. Comparing the coefficients of $\rho^2$
in \eqref{eq:trial-balance} now gives
\begin{equation}\label{eq:moving-height}
 \widehat P_r(h)=-\tfrac18 D^2 I_{\gbar}[h,h]
                         -\tfrac14(\Lambda_rh)(\beta_h).
\end{equation}
On the constraint space the second term vanishes. When we
subtract a correction $t$ from $h$ to obtain $z=h-t\in Z_r$,
we have to estimate
\[
 \widehat P_r(h)=P_r(z)+2\mathcal B_r(z,t)+\widehat P_r(t).
\]
For smooth $z$ and $t$, polarization of
\eqref{eq:moving-height} and $\Lambda_rz=0$ give
\begin{equation}\label{eq:moving-mixed}
 8\mathcal B_r(z,t)=-D^2 I_{\gbar}[z,t]-(\Lambda_rt)(\beta_z).
\end{equation}
Thus only the spinor variation belonging to $z$ occurs on the
right. This observation will allow us to choose the spinor in
the other direction very simply.

\begin{lemma}[Cancellation of the mixed terms]\label{lem:mixedcancellation}
Let $z\in Z_r$ and let $\beta_z=\mathcal F_r\phi_r(z)$ be the first
variation of the spinor height. For $u\in H^1_0(D_r)$ we have
\begin{equation}\label{eq:conformalzero}
                         \mathcal B_r(z,u\gbar)=0.
\end{equation}
At $R=\pi/2$, let $V\in H^2(TD_R)$ have trace $fN$ on $\Sigma$.
Then
\begin{equation}\label{eq:normalmixed}
 \mathcal B_R(z,\mathcal L_V\gbar)
 =-\frac14\big\langle M(\mathcal L_V\gbar),\beta_z|_\Sigma\big\rangle
 =0 .
\end{equation}
Here $M(\mathcal L_V\gbar)=-(\Delta_\Sigma+k)f$ belongs to
$H^{-1/2}(\Sigma)$, and the pairing is with $H^{1/2}(\Sigma)$.
\end{lemma}

\begin{proof}
We first take smooth variations. We claim that in computing
$\mathcal B_r(z,t)$ we can replace $\phi_r(t)$ by any smooth
spinor matrix $\psi$. Indeed, repeat the calculation leading to
\eqref{eq:moving-height} with an arbitrary first spinor variation.
The left side then becomes
\[
 P_r(h,\phi)+\int_{D_r}q(\dot Z,\dot Z)\,dv_{\gbar},
\]
and $\beta_h$ on the right becomes $\mathcal F_r\phi$. Polarize
this identity in $(z,\phi_r(z))$ and $(t,\psi)$. The mixed term
from the integral containing $\dot Z$ vanishes because
$\dot Z_z=0$. The only term on the right involving $\psi$ is a
multiple of $(\Lambda_rz)(\mathcal F_r\psi)$, which is also zero.
This proves the claim.

For $t=u\gbar$, take $\psi=u\Phi/4$. To see why, put
$c_i=\ccl(e_i)$ and $u_i=e_i(u)$. In \eqref{eq:connection-first}
the connection term is
\[
 \Omega_i(u\gbar)=\tfrac18\{\ccl(du)c_i-c_i\ccl(du)\}
              =-\tfrac14 c_i\ccl(du)-\tfrac14u_i I.
\]
On applying this expression to $\Phi$, the last term cancels
$\nabla_i^K(u\Phi/4)=u_i\Phi/4$. Since $u|_\Sigma=0$ and $B_{u\gbar}=0$,
the first variations in this direction are
\[
 w_{t,i}=\tfrac14 c_i\bigl(uI-\ccl(du)\bigr)\Phi,\qquad
 \dot\eta_t=0.
\]
Here we have used the symmetric identification in the interior,
as in \eqref{eq:connection-first}. Since $c_i^*\Gamma=\Gamma c_i$,
the interior integrand of the polarized form is
\[
 \sum_i q(w_{z,i},w_{t,i})
   =\tfrac14 q\!\left(\sum_i c_iw_{z,i},
                            (uI-\ccl(du))\Phi\right)=0
\]
by \eqref{eq:linear-spinor-system}. The boundary integrand is zero
as well. This proves \eqref{eq:conformalzero}.

One can see precisely which term the varying height has removed.
For a metric inducing the prescribed boundary metric, the
conformal variations of $R$ and $2H$ in the direction $ug$ are
$-k\Delta_g u-uR[g]$ and $k\partial_{N_g}u$ on the respective
domains, since $u|_\Sigma=0$. The volume variation is $nu\,dv_g/2$.
Integrating the Laplacian twice and using $b|_\Sigma=c$ cancels
the normal derivative of $u$ and gives
\[
 DI_g[ug]=-k\int_{D_r}u(\Delta_g+n)b\,dv_g
 +\left(\tfrac n2-1\right)\int_{D_r}ub(R[g]-nk)\,dv_g .
\]
Differentiate in the direction $z$. Since $Lz=0$,
$(\Delta_{\gbar}+n)b=0$ and $DI_{\gbar}[uz]=0$ by the static
equation for $b$, we find
\[
 D^2I_{\gbar}[z,u\gbar]
     =-k\int_{D_r}u\,\left.\frac{d}{d\rho}\right|_0
               \Delta_{\gbar+\rho z}b\,dv_{\gbar}.
\]
By \eqref{eq:moving-mixed} and the cancellation just proved,
this is exactly $-(\Lambda_r(u\gbar))(\beta_z)$.

For the normal displacement let $r=R$ and $t=\mathcal L_V\gbar$,
where $V=fN$ on the equator. Then $t^T=0$ since the equator is
totally geodesic. We show first that $D^2I_{\gbar}[z,t]=0$.
Here $c=0$, so the interior integral defining $I$ makes sense
even for metrics whose boundary values vary. Write
$g_\rho=\gbar+\rho z$. Since $Lz=0$, the function
$R[g_\rho]-nk$ and its first spatial derivatives are
$O(\rho^2)$. The variation of scalar curvature in the
direction $\mathcal L_Vg_\rho$ is $V(R[g_\rho])$, and
the volume variation is $(\divg_{g_\rho}V)\,dv_{g_\rho}$.
It follows that
\[
 DI_{g_\rho}[\mathcal L_Vg_\rho]=O(\rho^2),\qquad
 D^2I_{\gbar}[z,t]=-DI_{\gbar}[\mathcal L_V z].
\]

For any symmetric tensor $w$, integrate $bLw$ twice. The interior
term is zero since $\nbar^2 b=-b\gbar$ and $\Delta b=-nb$.
On the boundary $b=0$ and $\partial_N b=-1$. Thus
\[
 DI_{\gbar}[w]=\int_\Sigma(\partial_N b)
          \bigl(\tr w-w(N,N)\bigr)\,d\sigma
           =-\int_\Sigma\tr_\Sigma w\,d\sigma .
\]
Let $X$ be the tangential vector dual to $z(N,\cdot)^T$.
Since $2Mz=\tr_\Sigma(\nbar_N z)-2\divg_\Sigma X=0$ and
$\nbar_{e_\alpha}V=e_\alpha(f)N$ on the equator, we obtain
\[
 \tr_\Sigma(\mathcal L_Vz)
  =f\tr_\Sigma(\nbar_Nz)+2X(f)=2\divg_\Sigma(fX).
\]
Its integral is zero, as claimed. Finally $Lt=V(R[\gbar])=0$,
and the normal variation of the mean curvature gives
$Mt=-(\Delta_\Sigma+k)f$. Formula \eqref{eq:moving-mixed}
therefore reduces to
\[
 \mathcal B_R(z,t)=-\tfrac14\int_\Sigma(Mt)\beta_z\,d\sigma=0
\]
by \eqref{norm:linear-boundary-zero}. Thus the choice of
boundary values preserves the cancellation for a normal
displacement while allowing the conformal term to vanish.

For the stated Sobolev regularity, the linear estimates for the
spinors and the trace theorem give
\[
 \|w_t\|_{L^2}+\|\dot\eta_t\|_{H^{1/2}(\Sigma)}
                      \leq C\|t\|_{H^1}.
\]
Since $S:H^{1/2}\to H^{-1/2}$ is bounded, the polarized expression
is continuous in both $H^1$ arguments. Use
Lemma~\ref{lem:weak-density} to approximate $z$ by smooth
constrained tensors, and approximate $u$ in $H^1_0$
by smooth functions of zero trace. For $V$, write
$V=(V-B_Rf)+B_Rf$ using the extension in
Section~\ref{sec:hemisphere-correction}. Approximate the first term
in $H^2$ by smooth fields of zero trace and replace $f$ in the
second term by smooth $f_j\to f$ in $H^{3/2}(\Sigma)$. The resulting
fields converge in $H^2$ and have purely normal boundary values.
Their Lie derivatives converge in $H^1$, while
$(\Delta_\Sigma+k)f_j\to(\Delta_\Sigma+k)f$ in $H^{-1/2}$.
This proves both identities by passage to the limit and
completes the proof of Theorem~\ref{thm:spinorquadratic}.
\end{proof}

\subsubsection{The quadratic estimate for a general variation}

We identify the caps near $R$ with the same ball as in the
construction of the correction. Write $E(h)=\|h\|_{H^1}$ for one
fixed norm on this ball and $Y=(H^1)^*$ for the dual of the scalar
test space. The reference metrics give uniformly equivalent norms.
Recall that $V_r$ consists of the divergence-free tensors with
$h^T=0$ and that $Z_r=\ker(\Lambda_r|_{V_r})$.

At the hemisphere $K_RF$ is the sum of $u\gbar$ and
$\mathcal L_V\gbar$, followed by subtraction of a Lie derivative
whose vector field vanishes on $\Sigma$. Here $u|_\Sigma=0$ and
$V|_\Sigma=fN$. Subtracting that vector field from $V$ leaves
its normal trace unchanged. Thus both cancellations in
Lemma~\ref{lem:mixedcancellation} apply, and we obtain
\begin{equation}\label{eq:endpointorthogonal}
                 \mathcal B_R(z,K_RF)=0,\qquad z\in Z_R,\quad F\in Y .
\end{equation}
The extension of $K_R$ to all of $Y$ first projects the data onto
$Y_R$, so the same description applies to its entire range.

\begin{lemma}[The general quadratic estimate]\label{lem:uniformpenalty}
There are $\gamma,C>0$, independent of $r$ near $R$, such that
\begin{equation}\label{eq:uniformpenalty}
 \widehat P_r(h)+C\|\Lambda_rh\|_Y^2
                    \geq\gamma\cos r\,E(h)^2,\qquad h\in V_r .
\end{equation}
\end{lemma}

\begin{proof}
We first take $r<R$ and compare the constrained spaces at
$r$ and $R$. Write $c=\cos r$. Since $c=\sin(R-r)$, we have
$R-r\leq(\pi/2)c$. The weak formula \eqref{hc:weakconstraint}
and the smooth dependence of the divergence projection give
\[
 \|(\Lambda_R-\Lambda_r)t\|_Y
   +E\bigl((\Pi_R^{\rm div}-\Pi_r^{\rm div})t\bigr)
                       \leq CcE(t),\qquad t^T=0 .
\]
Indeed, in the weak formula the changing coefficients multiply
at most one derivative of either argument. Their differences,
including those of the boundary coefficients, are $O(R-r)$ in
smooth norms. The same trace estimate as in
\eqref{hc:weakconstraint} then bounds the boundary difference.
For the correction, \eqref{hc:rightinversebound} and
\eqref{hc:smoothinverse} give
\[
 E(K_rF)\leq C\|F\|_Y,\qquad
 E(K_rF-K_RF)\leq Cc\|F\|_Y .
\]

Fix $z\in Z_r$. We have $\Pi_r^{\rm div}z=z$ and $\Lambda_rz=0$,
but the corresponding equations at $R$ may have errors. Set
\[
                  z_R=\Pi_R^{\rm div}z-K_R\Lambda_Rz .
\]
Both terms belong to $V_R$. Moreover,
$\Lambda_R\Pi_R^{\rm div}z=\Lambda_Rz$ and
$\Lambda_Rz\in Y_R$, so $\Lambda_Rz_R=0$. Hence $z_R\in Z_R$,
and the preceding estimates give
\[
\begin{aligned}
 E(z-z_R)
 &\leq E\bigl((\Pi_r^{\rm div}-\Pi_R^{\rm div})z\bigr)
                   +C\|(\Lambda_R-\Lambda_r)z\|_Y\\
 &\leq CcE(z),\qquad E(z_R)\leq CE(z).
\end{aligned}
\]
To compare the pairings, write $w_r(t)$ and $\dot\eta_r(t)$
for the first variations on the cap of radius $r$, and $S_r$
for its boundary operator $S$. The formula for the connection
variation, the boundary identification and the bounds for
$\phi_r$ in Section~\ref{sec:normalization} give
\[
\begin{aligned}
 \|w_r(t)\|_2+\|\dot\eta_r(t)\|_{H^{1/2}}
                         &\leq CE(t),\\
 \|w_r(t)-w_R(t)\|_2+
 \|\dot\eta_r(t)-\dot\eta_R(t)\|_{H^{1/2}}
                         &\leq CcE(t).
\end{aligned}
\]
Indeed, the connection variation is first order in $t$ and
$\phi_r(t)$, and the boundary rotation is algebraic in the trace
of $t$. The order-one boundary operator satisfies
$\|S_r-S_R\|_{H^{1/2}\to H^{-1/2}}\leq Cc$ by smooth dependence
of its coefficients. In each of the two pairings defining $\mathcal B_r$,
subtract first the variation in the first slot, then that in the
second slot, and finally the coefficients and density. For example,
the contribution from changing $S_r$ is bounded by
\[
 C\|\dot\eta_R(z)\|_{H^{1/2}}
   \|S_r-S_R\|_{H^{1/2}\to H^{-1/2}}
   \|\dot\eta_R(t)\|_{H^{1/2}}\leq CcE(z)E(t).
\]
The interior terms obey the same bound by Cauchy--Schwarz. Thus
\[
 |\mathcal B_r(z,t)|\leq CE(z)E(t),\qquad
 |(\mathcal B_r-\mathcal B_R)(z,t)|\leq CcE(z)E(t).
\]
These bounds hold for arbitrary arguments with zero tangential
boundary value. Subtracting \eqref{eq:endpointorthogonal} with
$z_R$ in place of $z$ gives
\[
\begin{aligned}
 \mathcal B_r(z,K_rF)
  ={}&(\mathcal B_r-\mathcal B_R)(z,K_rF)
        \\
    &+\mathcal B_R(z-z_R,K_rF)+\mathcal B_R(z_R,K_rF-K_RF).
\end{aligned}
\]
Each term contains one difference of size $O(c)$. We conclude that
\begin{equation}\label{eq:mixednearby}
               |\mathcal B_r(z,K_rF)|\leq CcE(z)\|F\|_Y .
\end{equation}

Now take $h\in V_r$ and put $F=\Lambda_rh$, $v=K_rF$, and $z=h-v$.
Since $F$ annihilates the static functions, $\Lambda_rv=F$ and
$z\in Z_r$. The norm $\mathcal H_r$ is uniformly equivalent to
$E$ in this range of radii. By \eqref{eq:main-quadratic} and
\eqref{eq:mixednearby},
\[
\begin{aligned}
 \widehat P_r(h)&=P_r(z)+2\mathcal B_r(z,v)+\widehat P_r(v)\\
       &\geq\gamma_0 c E(z)^2-2CcE(z)\|F\|_Y-C\|F\|_Y^2 .
\end{aligned}
\]
We keep $c$ outside Young's inequality, which gives
\[
 2CcE(z)\|F\|_Y
 \leq \frac{\gamma_0 c}{2}E(z)^2
                    +\frac{2C^2c}{\gamma_0}\|F\|_Y^2.
\]
In particular the coefficient of the error stays bounded as $c$
tends to zero. Finally $E(h)^2\leq2E(z)^2+2C^2\|F\|_Y^2$.
Substitution gives
$\widehat P_r(h)\geq(\gamma_0/4)cE(h)^2-C\|F\|_Y^2$.

For $h\in V_R$, put $h_r=\Pi_r^{\rm div}h$. The projection
estimate gives $E(h_r-h)\leq CcE(h)$, since
$\Pi_R^{\rm div}h=h$. Hence $\Lambda_rh_r\to\Lambda_Rh$ in $Y$
and $\widehat P_r(h_r)\to \widehat P_R(h)$ by the two continuity estimates above.
Letting $r$ tend to $R$ in the inequality for $h_r$ proves
\eqref{eq:uniformpenalty} also at $R$, where its right side
is zero.
\end{proof}

\subsection{Estimating the two curvature differences}
\label{sec:joint-curvature}

Suppose $g=\gbar+h$, $h^T=0$, and write
$\varepsilon=\|h\|_{W^{1,p}(\gbar)}$. We assume $\varepsilon$ is
small. Recall from \eqref{eq:joint-measure} that $T_g$ is
the sum of the two curvature integrals. Its linear part at $\gbar$
is $\Lambda_r h$ by \eqref{hc:jointformula}. We shall need to estimate this linear
part in $Y=(H^1)^*$. The point of keeping the two integrals
together is that the normal derivatives of $h$ disappear from
the boundary integral after one integration by parts.

\begin{lemma}\label{lem:weak-curvature}
For $n<p<\infty$ let $p'=p/(p-1)$. Uniformly for $r_0\leq r\leq R$,
\begin{equation}\label{eq:measure-norms}
\begin{aligned}
 \|T_g-\Lambda_r h\|_Y&\leq C\varepsilon E(h),\\
 \|T_g\|_{(W^{1,p'})^*}&\leq C\varepsilon .
\end{aligned}
\end{equation}
If $g$ is admissible, then
\begin{equation}\label{eq:measure-positive}
 \|\Lambda_r h\|_Y^2\leq
 C\varepsilon^2 E(h)^2+C\varepsilon T_g(1).
\end{equation}
Here $E(h)=\|h\|_{H^1}$, and we impose no divergence condition.
\end{lemma}

\begin{proof}
Write $\rho=dv_g/dv_{\gbar}$, $\tau=\tr_{\gbar} h$ and
$A=\nabla^g-\nbar$ for the difference of the two metric connections
on tangent vectors. We have
\[
 A^\ell_{ij}=\tfrac12g^{\ell m}
   (\nbar_i h_{jm}+\nbar_j h_{im}-\nbar_m h_{ij})
\]
and
\[
 \Ric(g)_{ij}-\Ric(\gbar)_{ij}
 =\nbar_\ell A^\ell_{ij}-\nbar_j A^\ell_{i\ell}
     +A^\ell_{\ell m}A^m_{ij}-A^\ell_{jm}A^m_{i\ell}.
\]
Contract with $\rho g^{ij}$ and put the two differentiated terms
in divergence form, as in the definition of distributional scalar
curvature in~\cite[Section~2]{LeeLeFloch}. Thus
\[
 \rho(R[g]-nk)=\divg_{\gbar}\mathcal V+F,\qquad
 \mathcal V^\ell=\rho(g^{ij}A^\ell_{ij}-g^{i\ell}A^j_{ij}),
\]
where
\begin{align*}
 F={}&\rho\big(g^{ij}\Ric(\gbar)_{ij}-nk\big)
       +\rho g^{ij}(A^\ell_{\ell m}A^m_{ij}-A^\ell_{jm}A^m_{i\ell})\\
     &-\nbar_\ell(\rho g^{ij})A^\ell_{ij}
           +\nbar_j(\rho g^{ij})A^\ell_{i\ell}.
\end{align*}
By Morrey's inequality $\|h\|_\infty\leq C\varepsilon$. We may
therefore expand $g^{-1}$ and $\rho$ about their round values.
Since $\Ric(\gbar)=k\gbar$, the linear part of $F$ is $-k\tau$.
The last three terms in $F$ are quadratic in $\nbar h$ with
bounded coefficients. Lowering the index of $\mathcal V$ with
$\gbar$, we obtain
\begin{align}
 |\mathcal V^\flat-(\divg_{\gbar}h-d\tau)|
        &\leq C|h||\nbar h|,\notag\\
 |F+k\tau|&\leq C\big(|h|^2+|\nbar h|^2\big).
 \label{eq:volume-remainders}
\end{align}
Integrating by parts gives
\begin{equation}\label{eq:flux-integration}
\begin{aligned}
 T_g(\varphi)={}&\int_{D_r}\big(F\varphi-d\varphi(\mathcal V)\big)
                         \,dv_{\gbar}\\
 &+\int_\Sigma\big(\mathcal V^s+2(H_g-H_0)\big)\varphi\,d\sigma ,
\end{aligned}
\end{equation}
where $s$ increases in the outward direction.

Let us compute the last integrand. In a collar of $\Sigma$ use
coordinates $(s,y^1,\ldots,y^k)$ and write
\[
 \gbar=ds^2+\bar\gamma_s,\qquad
 g=L^2ds^2+\gamma_{ab}(dy^a+X^a ds)(dy^b+X^b ds).
\]
Here $\gamma$ is the metric induced on the leaves,
$X^a=\gamma^{ab}g_{sb}$ and $L=(g_{ss}-|X|_\gamma^2)^{1/2}$.
The outward unit normal to a leaf is $N_g=(\partial_s-X)/L$.
In particular
\[
 \rho=L\frac{\sqrt{\det\gamma}}{\sqrt{\det\bar\gamma_s}},
 \qquad \nabla^g s=L^{-1}N_g .
\]
On $\Sigma$ we have $\gamma=\bar\gamma_r$, $\rho=L$ and
$X^\flat=h(N,\cdot)^T$, with $N=\partial_s$. All identities
in the next calculation are evaluated there.

The Hessian of $s$ for $\gbar$ is zero in the radial direction
and equals $\mathrm{II}_0=\tfrac12\partial_s\bar\gamma_s$ in the
tangential directions. Since
$g^{ab}=\gamma^{ab}+L^{-2}X^aX^b$, the two Hessians give
\[
 g^{ij} A^s_{ij}=H_0+L^{-2}\mathrm{II}_0(X,X)-\Delta_g s,
 \qquad
 \Delta_g s=L^{-1}H_g-L^{-2}N_g(L).
\]
For the other contraction, $A^j_{ij}=\partial_i\log\rho$ and
$\rho g^{is}\partial_i=N_g$. Taking the trace of
$\partial_s\gamma=2L\,\mathrm{II}_g+\mathcal L_X\gamma$ gives
\[
 \partial_s\log\sqrt{\det\gamma}=L H_g+\divg_\Sigma X .
\]
The ratio $\rho/L$ is identically one along $\Sigma$, so its
tangential derivatives vanish. Its normal derivative is given by
\[
 N_g\log\rho=N_g\log L+H_g+L^{-1}(\divg_\Sigma X-H_0).
\]
Substituting both contractions, we find
\begin{align*}
 \mathcal V^s
 &=-H_g+N_g\log L+LH_0+L^{-1}\mathrm{II}_0(X,X)-N_g\log\rho\\
 &=-2H_g+(L+L^{-1})H_0
                 +L^{-1}\big(\mathrm{II}_0(X,X)-\divg_\Sigma X\big).
\end{align*}
Consequently
\begin{equation}\label{eq:joint-flux}
 \begin{aligned}
 \mathcal V^s+2(H_g-H_0)
    &=-L^{-1}\divg_\Sigma X\\
    &\quad+L^{-1}\big((L-1)^2H_0+\mathrm{II}_0(X,X)\big).
 \end{aligned}
\end{equation}
In particular the only derivative left is tangential. The linear
term $-\divg_\Sigma X$ gives the boundary pairing in
\eqref{hc:weakconstraint} upon integration by parts on $\Sigma$.

We now estimate the two integrals in \eqref{eq:flux-integration}.
The embeddings
\[
 H^1\hookrightarrow L^{2p/(p-2)},\qquad
 W^{1,p'}\hookrightarrow L^{p/(p-2)}
\]
hold uniformly since $p>n$. For instance the term quadratic in
$\nbar h$ in \eqref{eq:volume-remainders} satisfies
\begin{align*}
 \int_{D_r}|\nbar h|^2|\varphi|\,dv_{\gbar}
 &\leq \|\nbar h\|_2\|\nbar h\|_p\|\varphi\|_{2p/(p-2)}
 \leq C E(h)\varepsilon\|\varphi\|_{H^1},\\
 \int_{D_r}|\nbar h|^2|\varphi|\,dv_{\gbar}
 &\leq \|\nbar h\|_p^2\|\varphi\|_{p/(p-2)}
 \leq C\varepsilon^2\|\varphi\|_{W^{1,p'}} .
\end{align*}
The same estimates hold with $h$ in place of $\nbar h$. The error
in $\mathcal V$ has $L^2$ norm at most
$C\|h\|_\infty\|\nbar h\|_2\leq C\varepsilon E(h)$, whereas
$\|\mathcal V\|_p+\|\tau\|_p\leq C\varepsilon$. These are the
required interior bounds.

On $\Sigma$, $|L-1|+|X|\leq C|h|$. The second line of
\eqref{eq:joint-flux} therefore contributes at most
\[
 C\|h\|_\infty\|h\|_{L^2(\Sigma)}\|\varphi\|_{L^2(\Sigma)}
     \leq C\varepsilon E(h)\|\varphi\|_{H^1}.
\]
For the other estimate use
$C\|h\|_\infty^2\|\varphi\|_{L^1(\Sigma)}
\leq C\varepsilon^2\|\varphi\|_{W^{1,p'}}$.

To handle $\divg_\Sigma X$ without estimating a trace of
$\nbar h$, extend the boundary value of $X$ into the collar by
raising the tangential index of $h(N,\cdot)^T$ with $\bar\gamma_s$.
Multiply by a fixed cutoff equal to one near $\Sigma$. Denote
this tangential extension by $\widetilde X$ and put
\[
 Q^{ij}=N^i\widetilde X^j-\widetilde X^iN^j,\qquad
 Z^i=\nbar_jQ^{ij},
\]
extending by zero outside the collar. Then
$\nbar_i Z^i=\tfrac12[\nbar_i,\nbar_j]Q^{ij}=0$, since both
curvature contractions pair the symmetric Ricci tensor with the
skew tensor $Q$. Also $\nbar N$ is symmetric and $\nbar_N N=0$.
It follows that on $\Sigma$,
\[
 N_i Z^i=\nbar_j(N_iQ^{ij})-(\nbar_jN_i)Q^{ij}
        =\divg_{\gbar}\widetilde X=\divg_\Sigma X .
\]
Thus for a smooth function $\psi$,
\[
 \int_\Sigma\psi\,\divg_\Sigma X\,d\sigma
     =\int_{D_r}d\psi(Z)\,dv_{\gbar},\qquad
 \|Z\|_t\leq C\|h\|_{W^{1,t}},\quad t=2,p .
\]
Extend $L^{-1}-1$ by the same cutoff and denote it by $m_0$.
Since $L$ depends algebraically on the metric,
$\|m_0\|_{W^{1,p}}+\|m_0\|_\infty\leq C\varepsilon$.
In particular
\[
 \|\varphi\,dm_0\|_2\leq\|\varphi\|_{2p/(p-2)}\|dm_0\|_p,\qquad
 \|\varphi\,dm_0\|_{p'}\leq\|\varphi\|_{p/(p-2)}\|dm_0\|_p .
\]
Taking $\psi=m_0\varphi$ for the error and
$\psi=(1+m_0)\varphi$ for the full term gives respectively
\begin{align*}
 \|Z\|_2\|d(m_0\varphi)\|_2&\leq C E(h)\varepsilon\|\varphi\|_{H^1},\\
 \|Z\|_p\|d((1+m_0)\varphi)\|_{p'}&\leq C\varepsilon\|\varphi\|_{W^{1,p'}} .
\end{align*}
This proves \eqref{eq:measure-norms} by density.

Finally suppose that $g$ is admissible. For real, smooth
$\varphi$, H\"older's inequality gives
\[
 \|\varphi^2\|_{W^{1,p'}}
 \leq\|\varphi\|_{2p/(p-2)}\big(\|\varphi\|_2+2\|d\varphi\|_2\big)
 \leq C\|\varphi\|_{H^1}^2 .
\]
Both summands in \eqref{eq:joint-measure} define nonnegative
measures. Applying Cauchy--Schwarz with respect to their sum
and then \eqref{eq:measure-norms}, we obtain
\[
 |T_g(\varphi)|^2\leq T_g(1)T_g(\varphi^2)
             \leq C\varepsilon T_g(1)\|\varphi\|_{H^1}^2 .
\]
Taking the supremum over smooth tests of unit $H^1$ norm gives
$\|T_g\|_Y^2\leq C\varepsilon T_g(1)$. Together with the first
estimate in \eqref{eq:measure-norms} this proves
\eqref{eq:measure-positive}.
\end{proof}

\subsection{Local rigidity with linear dependence on the cosine}
\label{sec:local-cosine}

\begin{proposition}[Local rigidity near the hemisphere]\label{prop:nearhemisphere}
There are $r_1<\pi/2$ and $\delta>0$, depending only on $n,p$,
such that, for
$r_1\leq r<\pi/2$, an admissible metric $g=\gbar+h$ satisfying
\[
        \divg_{\gbar}h=0,\qquad
        \|h\|_{W^{1,p}(\gbar)}<\delta\cos r
\]
is equal to $\gbar$.
\end{proposition}

\begin{proof}
For this estimate take $r_0=\pi/4$ in the preceding lemmas.
Write $\varepsilon=\|h\|_{W^{1,p}(\gbar)}$ and $c=\cos r$.
For the spinor $\Psi_*=\Phi+\phi_r(h)$ of \eqref{eq:trial}, put
\[
                     J=\tfrac14 T_g(b_{\Psi_*}).
\]
Choose $\delta$ sufficiently small that $\varepsilon\leq\delta c$
implies the estimates of Lemmas~\ref{lem:tame} and~\ref{lem:weak-curvature}.
In particular $b_{\Psi_*}\geq c/2$. The two curvature differences
are nonnegative, so $J\geq cT_g(1)/8\geq0$. By
\eqref{norm:energy-remainder} we may write
\begin{equation}\label{eq:nonlinearenergy}
             -J=\widehat P_r(h)+\mathcal R_r(h),\qquad
             |\mathcal R_r(h)|\leq C\varepsilon E(h)^2 .
\end{equation}
We can now use \eqref{eq:measure-positive} to estimate the error
in the curvature equations. Namely,
\begin{equation}\label{eq:constraintnonlinear}
 \|\Lambda_rh\|_Y^2\leq
               C\varepsilon^2 E(h)^2+C\frac{\varepsilon}{c}J .
\end{equation}

Since $h\in V_r$, \eqref{eq:uniformpenalty} applies. Substituting
\eqref{eq:nonlinearenergy} and \eqref{eq:constraintnonlinear},
we find
\[
 \gamma cE(h)^2
 \leq -J+C(\varepsilon+\varepsilon^2)E(h)^2
                              +C\frac{\varepsilon}{c}J .
\]
Take $\delta$ smaller if necessary so that
$C\delta\leq1/2$ and $C(\delta+\delta^2)\leq\gamma/2$.
Since $\varepsilon\leq\delta c$ and $c\leq1$, we obtain
\[
                         \frac12J+\frac{\gamma c}{2}E(h)^2\leq0 .
\]
Both terms are nonnegative and $c>0$, so $E(h)=0$, as claimed.
\end{proof}

We record also the uniform conclusion on a compact interval of
proper radii $[r_0,r_1]\subset(0,\pi/2)$. Put $c_1=\cos r_1>0$.
We may keep the same choice of spinors as above. The estimates
of Lemma~\ref{lem:tame} and the bounds for the two first variations
are uniform on this interval. Since $c\geq c_1$, we can estimate
the mixed term directly.
For the correction $v=K_r\Lambda_rh$ of
Lemma~\ref{hc:globalcorrection} and $z=h-v$, the constrained
bound gives $P_r(z)\geq\gamma_0c_1 E(z)^2$. Boundedness of the
polarized form gives
\[
 2|\mathcal B_r(z,v)|\leq 2CE(z)\|\Lambda_rh\|_Y
 \leq\frac{\gamma_0c_1}{2}E(z)^2+
                     \frac{2C^2}{\gamma_0c_1}\|\Lambda_rh\|_Y^2 .
\]
Together with $|\widehat P_r(v)|\leq C\|\Lambda_rh\|_Y^2$ and
$E(h)^2\leq2E(z)^2+2E(v)^2$, this proves
$\widehat P_r(h)+C\|\Lambda_rh\|_Y^2\geq\gamma_1 E(h)^2$ with
$\gamma_1>0$ uniform on the interval. The height is at least
$c_1/2$ for sufficiently small $\varepsilon$. Repeating the
preceding estimates with $c_1$ in the bound for $J$ gives
\[
 (1-C\varepsilon/c_1)J+
             \bigl(\gamma_1-C(\varepsilon+\varepsilon^2)\bigr)E(h)^2
 \leq0 .
\]
Taking $\varepsilon$ below a fixed threshold depending only on
$n,p,r_0,r_1$ forces $h=0$ in divergence gauge.

\subsection{The order of the neighborhood near the hemisphere}
\label{sec:sharpness-upper}

Let $R=\pi/2$. To see why the factor $\cos r$ occurs, recall
that the mean curvature of the round cap is $k\cos r/\sin r$.
Rescaling the hemisphere by the factor $\sin^2r$ gives its
boundary the required metric. Thus before rescaling we need to
increase the mean curvature of the equator by at least $k\cos r$.

\begin{proposition}\label{prop:su-upper-bound}
Let $n\geq3$ and $0<\alpha<1$. There are $d_0,C>0$, depending
only on $n,\alpha$, such that for $R-d_0<r<R$ there is a smooth
metric $g_r$ on $D_r$ satisfying
\[
 R[g_r]>n(n-1),\qquad g_r=\gbar\ \text{along }\partial D_r,
 \qquad H_{g_r}>k\cot r .
\]
Here the metrics agree on the full tangent space at each boundary
point. Moreover,
\[
 \|g_r-\gbar\|_{C^{2,\alpha}(D_r,\gbar)}\leq C\cos r,
 \qquad A_r(g_r)\leq C\cos r .
\]
\end{proposition}

\begin{proof}
We use the family of Brendle, Marques and Neves
\cite[Propositions~12--14 and Corollary~15]{BMN} on $D_R$.
In our notation it is
\[
 G_t=\gbar+t\mathcal L_X\gbar+\frac{t^2}{2k}u\gbar ,
\]
where the smooth vector field $X$ and the smooth function $u$
are fixed and satisfy
$\mathcal L_X\gbar=0$ and $u=0$ along the equator. Thus
$G_t=\gbar$ there and $\|G_t-\gbar\|_{C^{2,\alpha}}\leq Ct$
for small $t>0$. By~\cite[Proposition~13]{BMN}, the first
variation of the scalar curvature vanishes, and the second is
a positive constant, say $\mu$. Taylor expansion on the compact
hemisphere gives, uniformly in the point,
\[
 R[G_t]=n(n-1)+\tfrac12\mu t^2+O(t^3)>n(n-1)
\]
for all sufficiently small $t>0$.

The mean curvature already increases to first order.
Write $f=\langle X,N\rangle_{\gbar}$ for the outward normal
speed of the equator under the flow of $X$.
By~\cite[Proposition~14]{BMN},
\[
 \left.\frac{d}{dt}\right|_{t=0}H_{G_t}
           =-\Delta_\sigma f-kf>0 .
\]
Let $\lambda>0$ be its minimum on the equator. Since $G_t$
depends smoothly on $t$ and the equator is compact, the second
$t$-derivative of $H_{G_t}$ is uniformly bounded for small $t$.
As $H_{G_0}=0$, we obtain $H_{G_t}\geq\lambda t-Ct^2
\geq\lambda t/2$ after decreasing the range of $t$.

Write $a=\sin r$ and $c=\cos r$. We choose a radial diffeomorphism
$F_r:D_r\to D_R$ which carries the boundary to the equator and
stretches the radial direction there by $1/a$. Indeed, take a
fixed smooth cutoff $\chi$ equal to zero for $s\leq R/3$ and to
one for $s\geq 2R/3$, and set
\[
 F_r(s,\omega)=(\rho_r(s),\omega),\qquad
 \rho_r(s)=s+\chi(s)\bigl(R-r+(a^{-1}-1)(s-r)\bigr).
\]
Since $a^{-1}-1=O((R-r)^2)$, we have
$\rho_r'=1+O(R-r)>0$ for $r$ close to $R$. The map is the
identity near the center, and $\rho_r(r)=R$, $\rho_r'(r)=1/a$.
Now set
\[
              t=\frac{2(k+1)c}{\lambda},\qquad g_r=a^2F_r^*G_t .
\]
Taking $R-r$ small ensures that $t$ is in the range just chosen.
At $s=r$ the metric is $a^2(a^{-2}ds^2+\sigma)=\gbar$. Scalar
and mean curvature scale by $a^{-2}$ and $a^{-1}$, respectively.
Hence
\[
 R[g_r]=a^{-2}R[G_t]\circ F_r>n(n-1),\qquad
 H_{g_r}\geq\frac{\lambda t}{2a}=(k+1)\cot r>k\cot r .
\]

Finally $\|\rho_r-s\|_{C^{3,\alpha}([0,r])}\leq C(R-r)$ by
the cutoff formula. Away from the center,
$F_r^*\gbar=(\rho_r')^2ds^2+\sin^2(\rho_r)\sigma$, and near
the center $F_r^*\gbar=\gbar$. Thus
$\|F_r^*\gbar-\gbar\|_{C^{2,\alpha}}\leq C(R-r)$. The uniform
$C^{3,\alpha}$ bound for $F_r$ also gives
$\|F_r^*(G_t-\gbar)\|_{C^{2,\alpha}}\leq Ct$ by the chain rule.
Since $1-a^2=c^2$ and $c\leq R-r\leq\pi c/2$, we obtain
\begin{equation}\label{su:final-C2alpha}
 \|g_r-\gbar\|_{C^{2,\alpha}(D_r,\gbar)}
 \leq C(t+R-r+c^2)\leq C'(R-r)\leq C''\cos r .
\end{equation}
In particular $g_r\geq\gbar/2$ for $r$ close to $R$, so
$g_r^{-1}-\gbar^{-1}=-g_r^{-1}(g_r-\gbar)\gbar^{-1}$
has $C^0$ norm at most $C\cos r$. The weights in
\eqref{eq:weighted-norm} are at most one. Taking the identity
in \eqref{eq:data-size} gives the required estimate for $A_r(g_r)$.
\end{proof}

\begin{proof}[Proof of Theorem~\ref{thm:first-order}]
Fix $r_0>0$. By Proposition~\ref{prop:nearhemisphere} and the
compact interval estimate immediately following it, there is
$\delta_1>0$ such that an admissible metric in divergence gauge
with $W^{1,p}$ distance less than $\delta_1\cos r$ from $\gbar$
is round for $r_0\leq r<\pi/2$. Let $\delta_{\rm g}$ and $C_{\rm g}$
be the threshold and constant in \eqref{eq:sobolev-gauge}.
Take $\delta<\min\{\delta_{\rm g},\delta_1/C_{\rm g}\}$.
If $A_{r,p}(g)<\delta\cos r$, we can choose a smooth
boundary-fixing diffeomorphism $F$ with
$\|F^*g-\gbar\|_{W^{1,p}}<\delta\cos r$. Applying
\eqref{eq:sobolev-gauge} to $F^*g$ gives a second such map $G$
for which $h=G^*F^*g-\gbar$ satisfies
\[
 \divg_{\gbar} h=0,\qquad
 \|h\|_{W^{1,p}}\leq C_{\rm g}\|F^*g-\gbar\|_{W^{1,p}}
                   <\delta_1\cos r .
\]
Hence $h=0$ and $(F\circ G)^*g=\gbar$.

Taking $r_0=\pi/4$ gives the lower bound in \eqref{eq:order-Wp}.
For the reverse inequality choose $\alpha=1/2$ in
Proposition~\ref{prop:su-upper-bound}. The volume is bounded by
that of the hemisphere, so the metrics constructed there satisfy
\[
 A_{r,p}(g_r)\leq\|g_r-\gbar\|_{W^{1,p}}
       \leq C_{n,p}\|g_r-\gbar\|_{C^{2,1/2}}\leq C'_{n,p}\cos r .
\]
They are nonround since $R[g_r]>n(n-1)$. This proves both
assertions.
\end{proof}

\section{Small caps and recovery of the metric from the spinors}
\label{sec:reconstruction}

We prove Proposition~\ref{prop:reconstruction}. Throughout the
construction we assume that $g^T=\gbar^T$, that $g$ satisfies
\eqref{eq:metric-budget}, and that $\Psi$ solves
\eqref{eq:original-MIT}. We only use the bound $\cE\leq1$
until we construct the coordinates, where we require the
smallness in the proposition. We may take $C\geq1$ and
$\epsilon_1\leq1$ there. We keep the notation
$a=\sin r$, $c=\cos r$, $\beta=\alpha/2$ and
$\theta=\alpha/(n+3+2\alpha)$.

Let us first see how small $\cE$ is for an admissible metric.
The curvature terms in $\cD$ are then nonnegative. By
Proposition~\ref{prop:exact-identity},
\[
\begin{aligned}
 a^{2-n}\|\nabla^K_g\Psi\|_{L^2(g)}^2
 &\leq ma^{2-n}\cD
 \leq \frac{mk|\mathbb S^k|}{2(1+c)}a^2,\\
 a^{-k}\|\Psi-\Phi\|_{L^2(\Sigma)}^2
 &=ma^{-k}e\leq 2m|\mathbb S^k|a^2 .
\end{aligned}
\]
We used $1-c=a^2/(1+c)$ in the first estimate. Thus
\begin{equation}\label{eq:admissible-recovery}
                       \cE\leq C_n a .
\end{equation}
In the proof of Proposition~\ref{prop:reconstruction} we use
neither curvature inequality. We keep $\cE$ in the estimates so
that the dependence on the two spinor norms is explicit.

The constants in this section depend only on $n,\alpha$. In
estimates of the form $CK^P$, the exponent is finite and may
increase when we combine several bounds. We use the components
of spinors and matrices in the indicated frames, with the
derivative weights of \eqref{eq:weighted-norm}.

\subsection{Dependence of the Dirac estimate on the metric}

We use the Euclidean ball $B_a$ as our coordinate domain because
its boundary already has the metric prescribed on $\partial D_r$.
Identify $T_o\mathbb S^n$ with $\mathbb R^n$ and send $x\in B_a$ to
$\exp_o((r/a)x)$. A point with $|x|=a$ then lies at round distance
$r$ from $o$. On this boundary the round metric is
$\sin^2 r\,\sigma=a^2\sigma$, exactly the metric induced by the
Euclidean metric $\delta$ on $\partial B_a$.

Let us see how close the two metrics are inside the ball. Write
$x=a\rho\omega$, where $0\leq\rho\leq1$ and $\omega$ is a unit
vector. The round distance from $o$ is $r\rho$. Thus lengths in
the radial direction are multiplied by $r/a$, while lengths tangent
to the sphere $|x|=a\rho$ are multiplied by
\[
 \frac{\sin(r\rho)}{a\rho}
 =\frac{r}{a}\left(1-\frac{r^2\rho^2}{6}
                      +O(r^4\rho^4)\right).
\]
Since $r/a=r/\sin r=1+O(r^2)$, both factors differ from one by
$O(r^2)$ throughout the ball.

To estimate the derivatives, put $y=x/a$. The difference of
the squared radial and tangential factors is
\[
 \left(\frac{r}{\sin r}\right)^2
 \left\{1-\left(\frac{\sin(r|y|)}{r|y|}\right)^2\right\}
 =\left(\frac{r}{\sin r}\right)^2
              r^2|y|^2\,\varphi(r^2|y|^2),
\]
where $\varphi(t)=(1-(\sin\sqrt t/\sqrt t)^2)/t$ extends smoothly
to $t=0$ with $\varphi(0)=1/3$. Multiplying this difference by the
radial projection $y_i y_j/|y|^2$ cancels the factor $|y|^2$.
In particular, the Cartesian components are
\[
 \gbar_{ij}(ay)=
 \left(\frac r{\sin r}\right)^2
 \bigl\{\delta_{ij}+r^2\varphi(r^2|y|^2)
                       (y_i y_j-|y|^2\delta_{ij})\bigr\}.
\]
Since $r/\sin r=1+O(r^2)$ and $\varphi$ is smooth on
$[0,\pi^2/4]$, the $C^{2,\alpha}(B_1)$ norm of
$\gbar_{ij}(ay)-\delta_{ij}$ is at most $Cr^2$. Returning to
$x$, each derivative costs $a^{-1}$ and the H\"older seminorm
costs a further $a^{-\alpha}$. These factors cancel the weights
in \eqref{eq:weighted-norm}. Since $2r/\pi\leq a\leq r$, we get
\begin{equation}\label{eq:round-flat-close}
 \|\gbar-\delta\|_{2,\alpha;r}\leq Ca^2.
\end{equation}

The rescaled round metric and its inverse are uniformly smooth
on the closed unit ball. Thus the weighted component norms
and the round tensor norms are equivalent with constants
independent of $r$.

\begin{proposition}[Dependence on the metric]
\label{prop:polynomial-spinor-estimate}
Suppose $g^T=\gbar^T$ and \eqref{eq:metric-budget} holds.
Let $\Psi$ solve \eqref{eq:original-MIT} with $\cE\leq1$.
In the orthonormal frame
$g^{-1/2}\partial_i$, its components satisfy
\[
                         \|\Psi\|_{2,\alpha;r}\leq CK^P,
\]
where $C$ and $P<\infty$ depend only on $n$ and $\alpha$.
\end{proposition}

\begin{proof}
We first estimate the derivatives of $\Psi$ in terms of its $L^2$
norm. We then bound that norm using the Killing derivative and
the prescribed boundary data. We must keep track of the dependence on $K$, since
we allow $K$ to increase as $r$ decreases.

Write $x=ay$ and let $F_a(y)=ay$. On $B_1$ consider the metric
$G=a^{-2}F_a^*g$, whose matrix is simply
\[
                         G_{ij}(y)=g_{ij}(ay).
\]
The factor $a^{-2}$ removes the two factors of $a$ coming from
the pullback of $dx^i\,dx^j$. For a component function $v$, we have
\[
 \partial_y^j(v(ay))=a^j(\partial_x^jv)(ay),\qquad
 [\partial_y^2(v(ay))]_{\alpha;B_1}
       =a^{2+\alpha}[\partial_x^2v]_{\alpha;B_a}.
\]
Thus an ordinary $C^{2,\alpha}$ estimate on $B_1$ gives exactly
the derivative weights in the statement. By \eqref{eq:metric-budget}
and the comparison of $\gbar$ with the Euclidean metric,
\[
 (CK)^{-1}I\leq G\leq CKI,\qquad
 \|G\|_{C^{2,\alpha}(B_1)}\leq CK.
\]
We continue to denote the rescaled spinor matrix by $\Psi$. Under
this constant rescaling the Dirac equation becomes
\[
                         D_G\Psi=\frac{an}{2}\Psi.
\]
Indeed, a $G$-orthonormal frame is $a$ times an
$F_a^*g$-orthonormal frame, so $D_G$ is $a$ times the pulled-back
Dirac operator in the corresponding spin frames. The induced
metric of $G$ on $\partial B_1$ is the unit round metric.

Let $E_b=E_b^j\partial_{y_j}$ be the columns of $G^{-1/2}$.
We first check the $C^{2,\alpha}$ bound for this matrix. For
$F(T)=T^{-1/2}$ and $T$ positive definite, the spectral theorem
gives
\[
 F(T)=\frac1\pi\int_0^\infty t^{-1/2}(T+tI)^{-1}\,dt.
\]
The derivative of the resolvent in a matrix direction $V$ is
\[
 D\bigl((T+tI)^{-1}\bigr)[V]
       =-(T+tI)^{-1}V(T+tI)^{-1}.
\]
After $j$ differentiations, each term contains $j+1$ resolvents
and $j$ matrix directions. Hence, for $0\leq j\leq3$,
\[
 \|D^jF(T)\|
 \leq C_j\int_0^\infty
       \frac{t^{-1/2}}{(\lambda_{\min}(T)+t)^{j+1}}\,dt
 \leq C_j\lambda_{\min}(T)^{-j-1/2}.
\]
The last inequality follows by setting $t=\lambda_{\min}(T)s$.
In particular, all these derivatives are bounded by fixed powers
of $K$ on the range of $G$. To see why this also controls the
H\"older seminorm of the second derivatives, write
\[
 \partial_i\partial_j F(G)
 =D^2F(G)[\partial_iG,\partial_jG]
       +DF(G)[\partial_i\partial_jG].
\]
Take the difference of this expression at two points. Differences
of the factors involving $G$ and its derivatives are controlled
by $\|G\|_{C^{2,\alpha}}$. For the remaining factor, for example,
\[
 \|D^2F(G(y))-D^2F(G(z))\|
 \leq CK^{7/2}|G(y)-G(z)|,
\]
because every matrix on the segment joining $G(y)$ and $G(z)$
has smallest eigenvalue at least $(CK)^{-1}$. The product estimate
now gives $\|G^{-1/2}\|_{C^{2,\alpha}}\leq CK^p$ for some finite
$p=p(n,\alpha)$. It also gives the same type of bound for
$G^{-1}=(G^{-1/2})^2$ and for $G^{1/2}=G\,G^{-1/2}$.

We record how many derivatives of the metric enter the equation.
Write $c_b$ for the constant Clifford matrices in the frame
$\{E_b\}$. The principal matrix multiplying $\partial_{y_j}$ is
$\sum_b E_b^j c_b$, so it has a $C^{2,\alpha}$ bound by a power
of $K$. The connection term is
\[
 \frac14\sum_{b,c,d}
 G(\nabla^G_{E_b}E_c,E_d)c_bc_cc_d.
\]
In coordinates its scalar coefficients are
\[
 G(\nabla^G_{E_b}E_c,E_d)
 =G_{i\ell}E_d^\ell E_b^j
     \bigl(\partial_j E_c^i+\Gamma^i_{jk}(G)E_c^k\bigr).
\]
Here $\Gamma^i_{jk}(G)$ is a sum of products of $G^{-1}$ and one
derivative of $G$. Thus the connection term has a $C^{1,\alpha}$
bound by a power of $K$. This is the one derivative lost in passing
from the metric to the lower-order coefficient of the Dirac operator.

We next put the boundary condition in a fixed frame. Choose a
finite collection of contractible boundary charts for $B_1$.
In each chart choose a round orthonormal tangential frame, oriented
so that adjoining the inward normal gives a positive frame.
These tangent vectors are also $G$-orthonormal, since the induced
boundary metric is prescribed. If $\xi$ is the inward Euclidean
unit conormal, the inward $G$-unit normal is
\[
                   \nu_G=\frac{G^{-1}\xi}
                     {\sqrt{\xi^TG^{-1}\xi}}.
\]
The denominator is at least $(CK)^{-1/2}$. Differentiating this
formula up to order two therefore gives
$\|\nu_G\|_{C^{2,\alpha}}\leq CK^p$. Adjoining $\nu_G$ to the
tangential frame gives an adapted orthonormal frame. The matrix
of the change of frame from $\{E_b\}$ lies in $\mathrm{SO}(n)$
and its coefficients have the same bound.

Choose a spin lift $\mathcal R$ of the change to adapted components
on each chart. To check its derivatives, let $O$ denote the
corresponding orthogonal matrix and $\pi$ the spin covering. Then
\[
 \mathcal R^{-1}\partial_j\mathcal R
       =(d\pi)^{-1}(O^{-1}\partial_j O),
\]
where $d\pi$ is the fixed isomorphism of Lie algebras. This
bounds the first derivative of $\mathcal R$. One further
differentiation, followed by the H\"older product estimate, gives
$\|\mathcal R\|_{C^{2,\alpha}}+
\|\mathcal R^{-1}\|_{C^{2,\alpha}}\leq CK^p$. We extend the lift
into the chart by keeping it constant along the reference collar
lines.

Flatten the boundary in these fixed charts, taking $y_n>0$ on the
interior side. For $u=\mathcal R\Psi$ the equation and boundary
condition now read
\[
 A^j(y)\partial_j u+Bu=0,\qquad P_+^0u=q
                      \quad\text{on }y_n=0.
\]
Here $P_+^0$ is constant because the last frame vector is the inward
normal. The matrix $B$ includes the derivative of $\mathcal R$
from writing $\partial_j\Psi=\partial_j(\mathcal R^{-1}u)$, as
well as the term $-an/2$. The boundary datum $q$ is the incoming
part of the round Killing frame in the corresponding round adapted
frame. Indeed, the prescribed boundary identification fixes the
tangential frame and matches the two unit normals. The rescaled
round metric has uniformly smooth coefficients on $B_1$, and
the rescaled Killing equation is
$\nabla_X\Phi=-(a/2)\ccl(X)\Phi$. Differentiating this equation
bounds the derivatives of $\Phi$ in the fixed charts. Thus
\[
 \sum_j\|A^j\|_{C^{2,\alpha}}+\|B\|_{C^{1,\alpha}}
                 +\|q\|_{C^{2,\alpha}}\leq CK^{p_0}
 \tag{*}
\]
for some $p_0=p_0(n,\alpha)$. The norm of $q$ is taken on the
flat boundary of the chart. The interior charts require no
change of spin frame.

Let us see how $K$ enters the boundary estimate. Freeze the
principal matrices at a boundary point. Write the inverse metric
there, in the flattened coordinates, as
\[
 H=\begin{pmatrix}Q&b\\ b^T&d\end{pmatrix},
 \qquad S_0=Q-\frac{bb^T}{d}.
\]
The coordinate charts are fixed, so the eigenvalues of $H$ lie
between $(CK)^{-1}$ and $CK$. Completing the square gives
\[
 (v,t)^TH(v,t)
 =v^TS_0v+d\left(t+\frac{b^Tv}{d}\right)^2.
\]
Minimizing over $t$ gives $v^TS_0v\geq(CK)^{-1}|v|^2$, while
taking $t=0$ gives $v^TS_0v\leq CK|v|^2$. Thus $S_0$ is positive
definite. The linear change $z=Ty$, with
\[
 T=\begin{pmatrix}
       S_0^{-1/2} & -S_0^{-1/2}b/d\\
       0          & d^{-1/2}
    \end{pmatrix},
\]
preserves the half-space and satisfies $THT^T=I$. In particular
$T^TT=H^{-1}$, and hence
\[
              \max\{1,\|T\|,\|T^{-1}\|\}\leq C\sqrt K.
\]
This bounds the distortion of the chart in both directions.

In the $z$ coordinates the frozen Clifford matrices satisfy the
Euclidean Clifford relations. The last matrix is the original
normal principal matrix divided by $\sqrt d$, hence is precisely
Clifford multiplication $C_\nu$ by the inward unit normal.
The projection $P_+^0=(I+iC_\nu)/2$ is therefore still the
prescribed projection. Write the frozen operator as
$D_0=C_\nu\partial_{z_n}+D_T$, where $D_T$ contains the
tangential derivatives. Suppose $D_0u=f$, and set
$u_\pm=P_\pm^0u$, with $P_-^0=I-P_+^0$. The Clifford relations
give $D_0^2=-\Delta$, so $-\Delta u=D_0f$. On the flat boundary
we have $u_+=q$. Each tangential Clifford matrix anticommutes
with $C_\nu$, so $P_-^0D_Tu=D_Tu_+=D_Tq$ there. Projecting the
first-order equation onto the minus component gives
\[
 P_-^0 f=C_\nu\partial_{z_n}u_-+D_Tq.
\]
Multiplying by $-C_\nu$ and using $C_\nu^2=-I$, we find that
the components of $u_\pm$ satisfy
\[
 -\Delta u_\pm=P_\pm^0D_0f,\qquad
 u_+=q,\qquad
 \partial_{z_n}u_-=-C_\nu P_-^0f+C_\nu D_Tq .
\]

For clarity, on a patch $U$ of radius $s$ write
\[
 \|v\|_{j,\alpha;s;U}
 =\sum_{i=0}^j s^i\|\partial^iv\|_{L^\infty(U)}
       +s^{j+\alpha}[\partial^jv]_{\alpha;U}.
\]
On a flat face the derivatives in this norm are tangential.
Apply the local Dirichlet estimate to $u_+$ and the local Neumann
estimate to $u_-$ on a half-ball of radius $s$, estimating on the
concentric half-ball of radius $s/2$ \cite{ADN}. After scaling
to radius one, the interior source carries a factor $s^2$, and
the Neumann datum carries a factor $s$. In the present case,
\[
 \begin{aligned}
 s^2\|D_0f\|_{0,\alpha;s}
    &\leq C s\|f\|_{1,\alpha;s},\\
 s\|-C_\nu P_-^0f+C_\nu D_Tq\|_{1,\alpha;s}
    &\leq C\bigl(s\|f\|_{1,\alpha;s}+\|q\|_{2,\alpha;s}\bigr).
 \end{aligned}
\]
Thus the Euclidean estimate for $u$ has right-hand side
$C(\|u\|_\infty+s\|f\|_{1,\alpha;s}+\|q\|_{2,\alpha;s})$.
The constant here depends only on $n,\alpha$.

We spell out why this remains a polynomial estimate when we return
to the $y$ coordinates. Let $U_\ell$ be a half-ball of radius
$\ell$ in the flattened $y$ chart, and put
$M=\max\{1,\|T\|,\|T^{-1}\|\}$. Points of $TU_{\ell/2}$ are
at distance at least $\ell/(2M)$ from the curved part of
$\partial(TU_\ell)$. We may consequently apply the Euclidean
estimates on balls of radius comparable to $s=\ell/(64M)$.
For a point at distance at most $4s$ from the boundary plane,
take a half-ball of radius $12s$ centered at its projection
onto that plane. For a point farther inside take an interior
ball of radius $3s$ about it. Each larger patch stays away
from the curved boundary, and any second point at distance less
than $s$ from the first belongs to the concentric patch of half
the radius. Since $12s\|T^{-1}\|\leq\ell$, the transformed
norms at these scales are bounded by the scale-$\ell$ norms of
the data in the original coordinates. In the reverse direction a derivative
of $u(Ty)$ costs at most $\|T\|$, and the H\"older seminorm of
the second derivative costs at most $\|T\|^{2+\alpha}$.
For pairs of transformed points farther than $s$ apart, the
H\"older quotient is bounded by $2s^{-\alpha}\|\partial_z^2u\|_\infty$.
Thus the total loss is bounded by
\[
 C\left(1+\frac{\ell\|T\|}{s}\right)^{2+\alpha}
 \leq C M^{4+2\alpha}\leq CK^{2+\alpha}.
\]
We have therefore justified the frozen estimate
\[
 \|u\|_{2,\alpha;\ell;U_{\ell/2}}
 \leq CK^p\left(
       \|u\|_{L^\infty(U_\ell)}
       +\ell\|f\|_{1,\alpha;\ell;U_\ell}
       +\|q\|_{2,\alpha;\ell;\partial_0U_\ell}\right),
\]
where $\partial_0U_\ell$ denotes the flat face. On interior balls
the same proof uses the interior estimate for $-\Delta$ and the
last term is absent.

Returning to the variable coefficients, let $y_0$ be the center
of the patch. The equation for $u$ gives
\[
 f=A^j(y_0)\partial_j u
   =\bigl(A^j(y_0)-A^j(y)\bigr)\partial_j u-Bu.
\]
We estimate this difference before choosing $\ell$. By $(*)$ and
the mean-value theorem, for $\ell\leq1$,
\[
 \begin{aligned}
 \|A^j-A^j(y_0)\|_{1,\alpha;\ell;U_\ell}
 &\leq C\ell\|\partial A^j\|_\infty
       +\ell^{1+\alpha}[\partial A^j]_\alpha
 \leq CK^{p_0}\ell,\\
 \ell\|B\|_{1,\alpha;\ell;U_\ell}
 &\leq CK^{p_0}\ell.
 \end{aligned}
\]
The product estimate for these weighted norms has a constant
independent of $\ell$, as one sees by dilating $U_\ell$ to radius
one. In particular,
$\ell\|\partial u\|_{1,\alpha;\ell}\leq C\|u\|_{2,\alpha;\ell}$
and $\|u\|_{1,\alpha;\ell}\leq C\|u\|_{2,\alpha;\ell}$.
It follows that
\[
 \ell\|f\|_{1,\alpha;\ell;U_\ell}
 \leq CK^{p_0}\ell\,\|u\|_{2,\alpha;\ell;U_\ell}.
\]
The factor $\ell$ on the right is what allows us to absorb the
error even when $K$ is large.

Let $X_\ell=\|\Psi\|_{2,\alpha;\ell;B_1}$ in the original
component frame. Take the supremum of the local frozen estimates,
returning in each chart from $u$ to $\Psi$. The bounds for
$\mathcal R$ and $\mathcal R^{-1}$ cost only powers of $K$, and
$|u|=|\Psi|$ pointwise. To check the global H\"older seminorm,
take overlapping boundary half-balls in the boundary strip and
interior balls in the remainder, all with radii comparable to
$\ell$. They can be chosen so that two points at distance less
than $c\ell$ belong to a common smaller patch, with $c$ fixed by
the coordinate charts. For pairs farther apart we use
\[
 \ell^{2+\alpha}
 \frac{|\partial^2\Psi(y)-\partial^2\Psi(z)|}{|y-z|^\alpha}
 \leq 2c^{-\alpha}\ell^2\|\partial^2\Psi\|_\infty .
\]
Thus taking a supremum over patches controls the global norm
without a factor depending on the number of patches. We obtain
fixed exponents $p_1,p_2$ for which
\[
 X_\ell\leq CK^{p_1}(1+\|\Psi\|_\infty)
                    +CK^{p_2}\ell X_\ell.
\]
Choose $\ell=c_*K^{-p_2}$, where $c_*$ is small enough that
the patches lie in the chosen charts and $Cc_*\leq1/2$. The last
term is then at most $X_\ell/2$. Since
$X_1\leq\ell^{-(2+\alpha)}X_\ell$, this proves
\[
                       X_1\leq CK^{p_3}(1+\|\Psi\|_\infty)
\]
for a finite $p_3$ depending only on $n,\alpha$.

To replace the supremum by an $L^2$ norm, fix $y\in\overline B_1$
and $0<\rho\leq1$. The set $E=B_\rho(y)\cap B_1$ contains the
ball of radius $\rho/2$ centered at $(1-\rho/2)y$, so
$|E|\geq c_n\rho^n$. For $z\in E$, the segment from $y$ to $z$
lies in $\overline B_1$, and hence
\[
 |\Psi(y)|\leq|\Psi(z)|+\rho\|\partial_y\Psi\|_\infty.
\]
Averaging over $z$ and applying Cauchy--Schwarz gives
\[
 \|\Psi\|_\infty
 \leq \rho X_1+C_n\rho^{-n/2}\|\Psi\|_{L^2(B_1,dy)}.
\]
Take $\rho=(2CK^{p_3})^{-1}$, increasing $C$ if necessary so
that $\rho\leq1$. Substitution in the preceding estimate for $X_1$
absorbs $X_1/2$ on the left. The factor $\rho^{-n/2}$ is again
a fixed power of $K$. Finally,
\[
 F_a^*dv_g=a^n\sqrt{\det G}\,dy,\qquad
 \sqrt{\det G}\geq (CK)^{-n/2},
\]
so
\[
 \|\Psi\|_{L^2(B_1,dy)}
 \leq CK^{n/4}a^{-n/2}\|\Psi\|_{L^2(D_r,g)}.
\]
Returning to the original variables proves
\begin{equation}\label{eq:poly-schauder}
 \|\Psi\|_{2,\alpha;r}
 \leq CK^p\left(1+a^{-n/2}\|\Psi\|_{L^2(D_r,g)}\right).
\end{equation}

To estimate the last term we return to $B_a$ with its original
coordinate $x$. Let $\nu_{\mathrm E}$ denote the outward Euclidean
unit normal. For a real function $v$, integrating
$\operatorname{div}(v^2x)$ and using $x\cdot\nu_{\mathrm E}=a$
on $\partial B_a$ gives
\[
 n\int_{B_a}v^2\,dx
 =a\int_{\partial B_a}v^2\,d\sigma
   -2\int_{B_a}v\,x\cdot\nabla v\,dx.
\]
Using $|x|\leq a$ and
$2a|v||\nabla v|\leq nv^2/2+2a^2|\nabla v|^2/n$, we obtain
\[
 \int_{B_a}v^2\,dx
 \leq \frac{2a}{n}\int_{\partial B_a}v^2\,d\sigma
       +\frac{4a^2}{n^2}\int_{B_a}|dv|_\delta^2\,dx.
\]
Apply this to $v=|\Psi_A|$, the length of one spinor column.
Since the Killing connection preserves the Hermitian product,
\[
 X(|\Psi_A|^2)=2\Re\langle\nabla_X^K\Psi_A,\Psi_A\rangle,
 \qquad |d|\Psi_A||_g\leq|\nabla^K\Psi_A|_g
 \quad\text{almost everywhere}.
\]
The inequality at zeros may equivalently be obtained by applying
the calculation to $(|\Psi_A|^2+\varepsilon^2)^{1/2}$ and letting
$\varepsilon$ decrease to zero.

The metric comparisons needed here are
\[
 (CK)^{-n/2}\,dx\leq dv_g\leq(CK)^{n/2}\,dx,\qquad
 |dv|_\delta^2\leq CK|dv|_g^2 .
\]
The boundary measure is exactly the Euclidean surface measure,
since the induced boundary metrics agree. Using these comparisons
in the preceding inequality and summing over the columns gives
\[
 \|\Psi\|_{L^2(D_r,g)}^2
 \leq C\left(
 K^{n+1}a^2\|\nabla^K\Psi\|_{L^2(D_r,g)}^2
 +K^{n/2}a\|\Psi\|_{L^2(\Sigma)}^2\right).
\]

By \eqref{eq:recovery-size} we have
\[
 a^2\|\nabla^K_g\Psi\|_{L^2(D_r,g)}^2\leq a^n\cE^2\leq a^n.
\]
For the boundary term, Green's
formula at the real eigenvalue $n/2$ gives equal squared norms
for the plus and minus components of each column. The prescribed
plus component is that of $\Phi_A$, whose squared plus norm is
$\omega_r/2$. Therefore
$\|\Psi_A\|_{L^2(\Sigma)}^2=\omega_r$ and
$\|\Psi\|_{L^2(\Sigma)}^2=m\omega_r$. Substitution yields
\[
 a^{-n}\|\Psi\|_{L^2(D_r,g)}^2
 \leq C_n\bigl(K^{n+1}\cE^2+K^{n/2}\bigr)
 \leq C_nK^{n+1},
\]
because $a\leq1$ and $K\geq2$. Inserting this bound into
\eqref{eq:poly-schauder} gives
$\|\Psi\|_{2,\alpha;r}\leq CK^P$ for a finite exponent $P$
depending only on $n,\alpha$, as claimed.
\end{proof}

\subsection{Estimates for the spinors and the shape operator}

We combine the two integral bounds in \eqref{eq:recovery-size}
with the derivative bounds just proved to obtain pointwise
estimates for the Killing derivative and the boundary difference. On the boundary we can then recover the
entire shape operator from the spinorial Gauss formula.

Put $W=\nabla^K\Psi$ and $\eta=\Psi|_\Sigma-\Phi$. Let
$N=-\nu$ be the outward unit normal and
$\mathsf S(X)=\nabla_XN$ the shape operator.

\begin{lemma}\label{lem:reconstruction-boundary-estimate}
Under the hypotheses of Proposition~\ref{prop:polynomial-spinor-estimate},
there are constants $C$ and $P<\infty$, depending only on $n,\alpha$,
such that the comparison spinors satisfy
\begin{equation}\label{eq:pointwise-W-eta}
 a\|W\|_{1,\beta;r}+\|\eta\|_{2,\beta;r;\Sigma}
 \leq CK^P \cE^\theta.
\end{equation}
The outward shape operator satisfies
\begin{equation}\label{eq:shape-close}
 a\|\mathsf S-(c/a)\Id\|_{1,\beta;r;\Sigma}
 +a\|\mathsf S-a^{-1}\Id\|_{1,\beta;r;\Sigma}
 \leq CK^P \cE^\theta.
\end{equation}
Here $\beta=\alpha/2$ and $\theta$ is the exponent in
\eqref{eq:theta}.
\end{lemma}

\begin{proof}
We first put the two spinor norms on the unit ball.
Write $F_a(y)=ay$ and $G=a^{-2}F_a^*g$ on $B_1$. Under the
spinor identification for this rescaling, let
$\widetilde W=F_a^*W$ and $\widetilde\eta=F_a^*\eta$. There is
one difference between these two pullbacks. The field $W$ is a
spinor-valued one-form, so if $E$ is a $G$-unit vector, then
$\widetilde W_E=W_{dF_a(E)}$, where $dF_a(E)$ has $g$-length
$a$. Thus $|\widetilde W|_G=a|W|_g\circ F_a$. The pointwise
length of the spinor $\eta$ is unchanged. Since the interior
and boundary measures scale by $a^n$ and $a^k$, respectively,
we obtain
\begin{align*}
 \|\widetilde W\|_{L^2(B_1,G)}
 &=a^{1-n/2}\|W\|_{L^2(D_r,g)}\leq\cE,\\
 \|\widetilde\eta\|_{L^2(\mathbb S^k)}
 &=a^{-k/2}\|\eta\|_{L^2(\Sigma)}\leq\cE.
\end{align*}
For the interpolation below we use the components of
$\widetilde W$ in the $G$-orthonormal frame. Their squared
lengths sum to $|\widetilde W|_G^2$. Moreover,
$dv_G=\sqrt{\det G}\,dy$ and $\sqrt{\det G}\geq (CK)^{-n/2}$.
Consequently
\[
 \|\widetilde W\|_{L^2(B_1,dy)}\leq CK^{n/4}\cE.
\]
On the boundary the rescaled induced metric is the unit round
metric, so no change of measure is needed for $\widetilde\eta$.

The higher norms follow from
Proposition~\ref{prop:polynomial-spinor-estimate}. Indeed, the
rescaled Killing derivative is
\[
 \widetilde W_E
 =\nabla^G_E(\Psi\circ F_a)
   +\frac a2\ccl_G(E)(\Psi\circ F_a),
\]
where $\ccl_G$ denotes Clifford multiplication for $G$. The
proposition bounds the spinor components in $C^{2,\alpha}$, and
its proof bounds the spin connection coefficients in
$C^{1,\alpha}$ by a power of $K$. Differentiating the last
display once therefore gives a $C^{1,\alpha}$ bound for
$\widetilde W$. On the boundary, $\widetilde\eta$ is the
difference between the restriction of the solution and the round
frame, expressed in the same boundary spin frame. The change to
this frame has the $C^{2,\alpha}$ bound established in the same
proposition. We have thus proved that, for some finite
$p=p(n,\alpha)$,
\[
 \|\widetilde W\|_{C^{1,\alpha}(B_1)}
 +\|\widetilde\eta\|_{C^{2,\alpha}(\mathbb S^k)}
 \leq CK^p.
\]

We give the interpolation calculation since it determines
$\theta$. Let $u$ be one component on the unit ball in dimension
$d$, let $j=1$ or $2$, and write
\[
 L=\|u\|_{L^2},\qquad H=\|u\|_{C^{j,\alpha}}.
\]
Fix $y$ in the closed ball and $0<\ell\leq1$. For $|z|\leq1$
such that $y+\ell z$ belongs to the ball, Taylor's formula along
the segment from $y$ to $y+\ell z$ gives
\[
 \left|u(y+\ell z)
   -\sum_{|\mu|\leq j}
       \frac{\ell^{|\mu|}}{\mu!}\,\partial^\mu u(y)z^\mu
 \right|
 \leq C\ell^{j+\alpha}H,
\]
where $\mu$ is a multi-index. We need this estimate also when
$y$ lies on the boundary. Observe that the allowed $z$ always
contain the ball of radius $1/2$ centered at $-y/2$. Indeed,
if $z=-y/2+w$ and $|w|<1/2$, then $|z|\leq1$ and
\[
 |y+\ell z|=|(1-\ell/2)y+\ell w|\leq1.
\]
On this smaller ball the $L^2$ norm of $u(y+\ell z)$ is at
most $\ell^{-d/2}L$. The coefficients of a polynomial of degree
at most $j$ are bounded by a fixed multiple of its $L^2$ norm
there. To see the uniformity in $y$, translate the smaller ball
to the origin and use equivalence of norms on the space of
polynomials of degree at most $j$. Translation back changes the
coefficients by a bounded factor since $|y|/2\leq1/2$. Applying
this observation to the Taylor polynomial gives, for
$0\leq i\leq j$,
\[
 \|\partial^i u\|_\infty
 \leq C\bigl(\ell^{-i-d/2}L+\ell^{j+\alpha-i}H\bigr).
\]

It remains to estimate the $\beta$-H\"older seminorm of
$\partial^j u$. For two points at distance at most $\ell$, the
H\"older quotient is bounded by
$\ell^{\alpha-\beta}[\partial^j u]_\alpha$. For two points
farther apart, it is bounded by
$2\ell^{-\beta}\|\partial^j u\|_\infty$. Using the preceding
estimate with $i=j$, and including the lower derivatives, gives
\[
 \|u\|_{C^{j,\beta}}
 \leq C\bigl(\ell^{-j-\beta-d/2}L
             +\ell^{\alpha-\beta}H\bigr).
\]
The same estimate holds on the unit sphere for
$0<\ell\leq\ell_0$, where $\ell_0>0$ is fixed. Indeed, we may
take finitely many coordinate balls and estimate on smaller
balls that still cover the sphere. The chart densities are
uniformly comparable to Euclidean measure, and every pair of
sufficiently close points belongs to one of the coordinate balls.

For $L,H>0$, choose
\[
 \ell=\min\bigl\{\ell_0,(L/H)^{1/(j+\alpha+d/2)}\bigr\},
 \qquad 0<\ell_0\leq1.
\]
When the second quantity is smaller, the two terms in the last
estimate are equal. Otherwise
$H\leq\ell_0^{-(j+\alpha+d/2)}L$, and the right-hand side is
bounded by $CL$. Thus in either case
\[
 \|u\|_{C^{j,\beta}}
 \leq C L^tH^{1-t}+CL,
 \qquad
 t=\frac{\alpha-\beta}{j+\alpha+d/2}.
\]
The case $L=0$ is immediate. For $\widetilde W$ we take $j=1$
and $d=n$. For $\widetilde\eta$ we take $j=2$ and $d=n-1$.
Since $\beta=\alpha/2$, the two powers are
\[
 t_W=\frac{\alpha}{n+2+2\alpha},
 \qquad
 t_\eta=\frac{\alpha}{n+3+2\alpha}=\theta.
\]
In both cases $L\leq CK^p\cE$ and $H\leq CK^p$, after increasing
$p$ if necessary. Hence $L^tH^{1-t}+L\leq CK^p\cE^t$ since
$0<\cE\leq1$. Using $t_W>\theta$ gives
\[
 \|\widetilde W\|_{C^{1,\beta}(B_1)}
 +\|\widetilde\eta\|_{C^{2,\beta}(\mathbb S^k)}
 \leq CK^p \cE^\theta.
\]
Returning to $B_a$ gives the derivative weights in
\eqref{eq:pointwise-W-eta}. The additional factor $a$ in front
of $\|W\|_{1,\beta;r}$ comes from the one-form index, as computed
above.

We now estimate the shape operator. The boundary Gauss formula
contains the product $\ccl(\mathsf S X)\eta$. Before using that
formula to estimate the difference $\mathsf S-(c/a)\Id$, we
obtain a bound for $a\mathsf S$ directly from the metric.

On $B_1$ put $f(y)=(|y|^2-1)/2$, and let $\mathsf S_G$ denote
the outward shape operator for $G$. The function $f$ vanishes on
the unit sphere and increases outwards, so the outward unit
normal is $\nabla^G f/|df|_G$. For tangent vectors $T,U$ on
$\mathbb S^k$, differentiation gives
\[
 G(\mathsf S_G T,U)
 =\frac{\nabla_G^2 f(T,U)}{|df|_G}
 =\frac{T^iU^j\bigl(\delta_{ij}-\Gamma^b_{ij}(G)y_b\bigr)}
        {(G^{ij}y_i y_j)^{1/2}} .
\]
The term in which the derivative falls on $|df|_G^{-1}$
vanishes because $df(U)=0$. In a fixed smooth tangential frame,
the numerator has $C^{1,\alpha}$ norm at most $CK^p$ by the
Christoffel formula and the $C^{2,\alpha}$ metric bound. For the
denominator, put $h=G^{ij}y_i y_j$ on $|y|=1$. The metric
bounds give $h\geq(CK)^{-1}$ and
$\|h\|_{C^{1,\alpha}}\leq CK^p$. Along the sphere,
\[
 d(h^{-1/2})=-\tfrac12 h^{-3/2}\,dh,
 \qquad
 [h^{-3/2}]_\alpha
 \leq \tfrac32(\inf h)^{-5/2}[h]_\alpha.
\]
The second inequality follows from the mean-value theorem.
The H\"older product estimate in the first identity now gives
$\|h^{-1/2}\|_{C^{1,\alpha}}\leq CK^p$, after increasing $p$.
Since the induced metric is the fixed round metric, we may raise
the tangential index and conclude that
\[
 \|\mathsf S_G\|_{C^{1,\alpha}(\mathbb S^k)}\leq CK^p.
\]
To return to $\Sigma$, observe that
$dF_a(\mathsf S_G T)=a\mathsf S(dF_a T)$. Indeed, the connection
is unchanged under constant rescaling, while $dF_a$ carries the
$G$-unit normal to $aN$. Thus the last estimate gives the
required preliminary bound for $a\mathsf S$.

With the outward convention $\mathsf S X=\nabla_XN$, the
spinorial Gauss formula reads
\[
 \nabla_X^g\Psi
 =\nabla_X^\Sigma\Psi
  +\tfrac12\ccl(N)\ccl(\mathsf S X)\Psi,
 \qquad X\in T\Sigma .
\]
To check the sign, take an adapted orthonormal frame with
tangential vectors $e_\lambda$. The two mixed connection
coefficients are
\[
 \langle\nabla_XN,e_\lambda\rangle
 =\langle\mathsf S X,e_\lambda\rangle,\qquad
 \langle\nabla_Xe_\lambda,N\rangle
 =-\langle\mathsf S X,e_\lambda\rangle.
\]
The corresponding Clifford products also differ by a minus sign.
The two contributions therefore add and give
$\tfrac12\ccl(N)\ccl(\mathsf S X)$. For the round cap, the shape
operator is $(c/a)\Id$ and the Killing derivative of $\Phi$
vanishes. The intrinsic boundary connections agree under the
prescribed identification because the induced metrics agree.
Substituting $\Psi=\Phi+\eta$ on $\Sigma$ and subtracting the
round equation gives
\begin{equation}\label{eq:full-shape}
 \begin{aligned}
 W_X={}&\nabla_X^\Sigma\eta
       +\tfrac12\ccl(N)\ccl(\mathsf S X)\eta
       +\tfrac12\ccl(X)\eta\\
     &+\tfrac12\ccl(N)
       \ccl\bigl((\mathsf S-(c/a)\Id)X\bigr)\Phi .
 \end{aligned}
\end{equation}

Choose a fixed local round orthonormal frame on $\mathbb S^k$.
For any one of its vectors $T$, put $X=a^{-1}dF_a(T)$, so that
$X$ is unit on $\Sigma$. In the corresponding adapted spin frame,
$\ccl(N)$ and $\ccl(X)$ are constant matrices. Multiply
\eqref{eq:full-shape} by $a$ and pull back to the unit sphere.
The four terms we already control satisfy
\begin{align*}
 \|aW_X\|_{C^{1,\beta}}
 &\leq CK^p\|\widetilde W\|_{C^{1,\beta}(B_1)},\\
 \|a\nabla_X^\Sigma\eta\|_{C^{1,\beta}}
 &\leq C\|\widetilde\eta\|_{C^{2,\beta}},\\
 \|\ccl(N)\ccl(a\mathsf S X)\eta\|_{C^{1,\beta}}
 &\leq C\|\mathsf S_G\|_{C^{1,\beta}}
         \|\widetilde\eta\|_{C^{1,\beta}},\\
 \|a\ccl(X)\eta\|_{C^{1,\beta}}
 &\leq Ca\|\widetilde\eta\|_{C^{1,\beta}} .
\end{align*}
In the first line we restrict $\widetilde W$ to the boundary,
evaluate it on $T$, and change to the adapted frame. In the
second line $a\nabla_X^\Sigma$ becomes covariant differentiation
along $T$ for the unit round metric, whose connection
coefficients are fixed. In the third line the product estimate
also accounts for the derivative falling on $\mathsf S_G$. The
preliminary bound for $\mathsf S_G$ and
\eqref{eq:pointwise-W-eta} therefore bound all four expressions
by $CK^P \cE^\theta$.

It remains to recover the components of the shape operator.
Since $\ccl(N)^2=-I$ and $\Phi\Phi^*=I$, equation
\eqref{eq:full-shape} gives
\[
 \begin{aligned}
 \ccl\bigl((a\mathsf S-c\Id)X\bigr)
 =-2\ccl(N)\Bigl(&aW_X-a\nabla_X^\Sigma\eta\\
 &-\tfrac12\ccl(N)\ccl(a\mathsf S X)\eta
       -\tfrac a2\ccl(X)\eta\Bigr)\Phi^* .
 \end{aligned}
\]
The rescaled round frame $\Phi$ is uniformly bounded in
$C^{1,\beta}$ by its Killing equation. Hence the Clifford matrix
on the left has $C^{1,\beta}$ norm at most $CK^P \cE^\theta$.
For each vector $Y$ of the same adapted tangential frame, the
Clifford relation and cyclicity of the trace give
\[
 g\bigl((a\mathsf S-c\Id)X,Y\bigr)
 =-\frac1m\Re\tr\!\left(
       \ccl\bigl((a\mathsf S-c\Id)X\bigr)\ccl(Y)\right).
\]
Since $\ccl(Y)$ is constant in this frame, the estimate passes
directly to the component on the left, its first derivatives,
and their $\beta$-H\"older seminorms. Taking all frame vectors
$X,Y$ and returning to the weighted boundary norm yields
\[
 a\|\mathsf S-(c/a)\Id\|_{1,\beta;r;\Sigma}
 \leq CK^P \cE^\theta .
\]

Finally,
\[
 a\mathsf S-\Id=(a\mathsf S-c\Id)+(c-1)\Id,
 \qquad
 1-c=\frac{a^2}{1+c}\leq a^2\leq \cE^\theta .
\]
The identity endomorphism is parallel for the boundary metric,
so the second summand contributes at most $C(1-c)$ to the
weighted norm. The triangle inequality, with an increase of
$C$, proves \eqref{eq:shape-close}.
\end{proof}

\subsection{Coordinates fixing the boundary}

We now construct the coordinates. The estimate for $W$ in
Lemma~\ref{lem:reconstruction-boundary-estimate} will give us
$n$ one-forms which are nearly parallel. After replacing these
forms by differentials, we still have to arrange that the resulting
map fixes the boundary pointwise. This is where we use the estimate
for the shape operator.

\begin{proof}[Proof of Proposition~\ref{prop:reconstruction}]
As before, write $F_a(y)=ay$ and work on the unit ball with
\[
                 G=a^{-2}F_a^*g,\qquad
                 \overline G=a^{-2}F_a^*\gbar .
\]
Thus $G_{ij}(y)=g_{ij}(ay)$. The induced metric on
$\partial B_1=\mathbb S^k$, where $k=n-1$, is the unit round
metric, which we denote by $\sigma$. In the proof,
$\|\cdot\|_{j,\beta}$ denotes the ordinary $C^{j,\beta}$ norm
on $B_1$ or on $\mathbb S^k$, according to the domain of the
quantity being estimated.

Use the spinor identification under rescaling, and continue to
write $\Psi,\Phi,\eta$ for the pulled-back spinors and $W$ for
the pulled-back spinor-valued one-form. The Killing derivative
on the unit ball is
\[
              W_X=\nabla_X^G\Psi+\frac a2\ccl_G(X)\Psi ,
\]
where $\ccl_G$ denotes Clifford multiplication for $G$. Since
the pullback of a one-form contributes one factor of $a$,
Proposition~\ref{prop:polynomial-spinor-estimate} and
Lemma~\ref{lem:reconstruction-boundary-estimate} give
\[
 \|\Psi\|_{2,\beta}\leq CK^p,\qquad
 \|W\|_{1,\beta}+\|\eta\|_{2,\beta;\mathbb S^k}
                                      \leq CK^p \cE^\theta .
\]
We use the symmetric orthonormal frame in the interior and the
boundary identification when comparing $\Psi$ with $\Phi$. The
changes between these frames have the polynomial bounds established
in Proposition~\ref{prop:polynomial-spinor-estimate}.

We first turn the columns of $\Psi$ into a unitary frame. Let
$G_\Psi=\Psi^*\Psi$ be their Gram matrix. Since the Killing
connection preserves the Hermitian product, for every vector $X$,
\[
 dG_\Psi(X)=W_X^*\Psi+\Psi^*W_X .
\]
On the boundary $\Psi=\Phi+\eta$ and $\Phi^*\Phi=I$, so
\[
 (G_\Psi-I)|_{\mathbb S^k}
       =\Phi^*\eta+\eta^*\Phi+\eta^*\eta.
\]
It follows from the product estimate that
\begin{align*}
 \|dG_\Psi\|_{1,\beta}
 &\leq C\|W\|_{1,\beta}\|\Psi\|_{1,\beta}
 \leq CK^p \cE^\theta ,\\
 \|G_\Psi-I\|_{C^0(\mathbb S^k)}
 &\leq 2\|\eta\|_\infty+\|\eta\|_\infty^2
 \leq CK^p \cE^\theta .
\end{align*}
Every point of $B_1$ can be joined to the boundary by a straight
segment of Euclidean length at most one. Integration of $dG_\Psi$
along this segment bounds the interior supremum by the same
quantity. Since $dG_\Psi$ already controls the first and second
derivatives, we have
\[
                         \|G_\Psi-I\|_{2,\beta}
                                  \leq CK^p \cE^\theta .
\]
Choose the smallness constant in the proposition so that, at this
step, the right-hand side is sufficiently small. In particular,
the eigenvalues of $G_\Psi$ lie in $[1/2,3/2]$. The power series
of $(1+z)^{-1/2}$ at zero, applied to $G_\Psi-I$, gives
\[
                    \|G_\Psi^{-1/2}-I\|_{2,\beta}
                                  \leq C\|G_\Psi-I\|_{2,\beta}.
\]
Indeed, on the fixed unit ball the $C^{2,\beta}$ product estimate
bounds the norm of the $j$th matrix power by
$C^{j-1}\|G_\Psi-I\|_{2,\beta}^j$. The series therefore converges
in this norm once $C\|G_\Psi-I\|_{2,\beta}$ is sufficiently small.

Set
\[
 U=\Psi G_\Psi^{-1/2},\qquad
 \mathcal K_X=U^*
       \left(\nabla_X^G U+\frac a2\ccl_G(X)U\right).
\]
Then $U^*U=I$. The matrix is square, so also $UU^*=I$. Applying
the product rule to the definition of $U$ gives
\[
 \mathcal K_X
  =U^*\bigl(W_XG_\Psi^{-1/2}
                 +\Psi\,d(G_\Psi^{-1/2})(X)\bigr).
\]
In the first term $W$ is small, and in the second term the
derivative of $G_\Psi^{-1/2}$ is small. All the other factors
have polynomial bounds. Consequently
\[
                 \|U\|_{2,\beta}\leq CK^p,\qquad
                 \|\mathcal K\|_{1,\beta}\leq CK^p \cE^\theta .
\]

We next construct real one-forms from $U$. For a tangent vector
$X$, let $\mathcal C(X)=U^*\ccl_G(X)U$. Choose a $G$-orthonormal
basis $e_1,\ldots,e_n$ at the center and set
$\Gamma_j=\mathcal C(e_j)|_0$. These are fixed matrices acting
on the column space of $U$. Define
\begin{equation}\label{eq:coframe-trace}
 \vartheta^j(X)
       =-\frac1m\Re\tr\bigl(\Gamma_j\mathcal C(X)\bigr),
                    \qquad 1\leq j\leq n .
\end{equation}
To see what these forms measure, use the real inner product
$(A,B)_m=-m^{-1}\Re\tr(AB)$ on skew-Hermitian matrices. The
Clifford relation gives
\[
 \bigl(\mathcal C(X),\mathcal C(Y)\bigr)_m=G(X,Y),
 \qquad
 (\Gamma_i,\Gamma_j)_m=\delta_{ij}.
\]
Thus $\vartheta^j(X)$ is the component of $\mathcal C(X)$ in the
direction $\Gamma_j$. Orthogonal projection gives
\[
              \sum_{j=1}^n|\vartheta^j(X)|^2\leq |X|_G^2 .
\]
At the center equality holds for every $X$, since there
$\mathcal C(X)=\sum_j G(X,e_j)\Gamma_j$.

To estimate how this relation changes away from the center, we
differentiate $\mathcal C$. From the definition of $\mathcal K$,
\[
                 U^*\nabla_X^G U
                        =\mathcal K_X-\frac a2\mathcal C(X).
\]
The matrix on the right is skew-Hermitian because $U$ is unitary.
Differentiate $U^*\ccl_G(Y)U$, use compatibility of the spin
connection with Clifford multiplication, and subtract
$\mathcal C(\nabla_X^G Y)$. The derivative falling on $U^*$
then contributes the negative of left multiplication by
$U^*\nabla_X^G U$, while the derivative falling on $U$
contributes right multiplication by the same matrix. Hence
\begin{equation}\label{eq:clifford-commutator}
 (\nabla_X^G\mathcal C)(Y)
       =\bigl[\mathcal C(Y),
                    \mathcal K_X-\tfrac a2\mathcal C(X)\bigr],
\end{equation}
where $[A,B]=AB-BA$. In the symmetric orthonormal frame the
coefficients of $\ccl_G(\partial_i)$ are entries of $G^{1/2}$
multiplying fixed Clifford matrices. Since $G^{1/2}=GG^{-1/2}$,
the coefficient estimates in
Proposition~\ref{prop:polynomial-spinor-estimate} give
$\|\mathcal C(\partial_i)\|_{2,\beta}\leq CK^p$. Taking the
trace against $\Gamma_j$ in \eqref{eq:clifford-commutator}
therefore gives
\[
 \|\vartheta\|_{2,\beta}\leq CK^p,\qquad
 \|\nabla^G\vartheta\|_{1,\beta}
 \leq CK^p\bigl(\|\mathcal K\|_{1,\beta}+a\bigr)
 \leq CK^p \cE^\theta .
\]
Here and below a norm of $\vartheta$ includes all $n$ forms.
We used $a\leq\cE\leq\cE^\theta$, since $\cE\leq1$ and $0<\theta<1$.

Consider the tensor
\[
                     T=G-\sum_j\vartheta^j\otimes\vartheta^j .
\]
We have just seen that $T(0)=0$. Since $\nabla^G G=0$,
differentiating the sum gives
\[
 \|\nabla^G T\|_{1,\beta}
       \leq C\|\vartheta\|_{1,\beta}
                 \|\nabla^G\vartheta\|_{1,\beta}
       \leq CK^p \cE^\theta .
\]
For the supremum of $T$, join $0$ to $y$ by the segment $t\mapsto
ty$. Its $G$-length is at most $C\sqrt K$, by the upper metric
bound. Parallel transport two $G$-unit vectors along this segment.
The derivative of $T$ evaluated on the transported vectors is
then just $\nabla^G T$ evaluated on those vectors and the
velocity of the segment. Integration, followed by the comparison
of $G$ and Euclidean lengths, yields
$\|T\|_\infty\leq CK^p \cE^\theta$. To pass to coordinate
derivatives, write
\[
 \partial_iT_{jl}
   =(\nabla_i^G T)_{jl}
      +\Gamma^b_{ij}(G)T_{bl}+\Gamma^b_{il}(G)T_{jb}.
\]
The Christoffel symbols have $C^{1,\beta}$ norm at most $CK^p$.
This formula first bounds $\|\partial T\|_\infty$, and hence
$[T]_\beta$, by $CK^p \cE^\theta$. Applying the $C^{0,\beta}$
product estimate to the same formula bounds
$\|\partial T\|_{0,\beta}$. We may now apply the $C^{1,\beta}$
product estimate, since $T$ itself is bounded in $C^{1,\beta}$.
We obtain
\[
       \left\|G-\sum_j\vartheta^j\otimes\vartheta^j
           \right\|_{2,\beta}\leq CK^p \cE^\theta .
\]

We would like to use the $\vartheta^j$ as differentials of
coordinate functions. Their exterior derivatives are small,
since the Levi-Civita connection is torsion free and hence
\[
 d\vartheta^j(X,Y)
   =(\nabla_X^G\vartheta^j)(Y)-(\nabla_Y^G\vartheta^j)(X),
 \qquad
 \|d\vartheta\|_{1,\beta}\leq CK^p \cE^\theta .
\]
To find the coordinate functions, solve the Euclidean Neumann
problems
\[
\begin{aligned}
 \Delta f^j&=\operatorname{div}\vartheta^j
                                         &&\text{in }B_1,\\
 \partial_{\nu_{\mathrm E}} f^j&=\vartheta^j(\nu_{\mathrm E})
                                         &&\text{on }\mathbb S^k,
 \qquad \int_{B_1}f^j\,dy=0 .
\end{aligned}
\]
Here $\nu_{\mathrm E}$ is the outward Euclidean unit normal to
$\mathbb S^k$. The compatibility condition follows from the
divergence theorem,
\[
 \int_{B_1}\operatorname{div}\vartheta^j\,dy
       =\int_{\mathbb S^k}\vartheta^j(\nu_{\mathrm E})\,dv_\sigma .
\]
With the additive constant fixed by the zero mean condition, the
scalar Neumann estimate gives
\[
 \|f\|_{3,\beta}
 \leq C\bigl(\|\operatorname{div}\vartheta\|_{1,\beta}
              +\|\vartheta(\nu_{\mathrm E})\|_{2,\beta;\mathbb S^k}\bigr)
 \leq CK^p,\qquad f=(f^1,\ldots,f^n).
\]

Let $\xi^j=\vartheta^j-df^j$. We claim that
\[
                         \|\xi\|_{2,\beta}
                               \leq C\|d\vartheta\|_{1,\beta}.
\]
To verify the estimate, fix $j$ and write $\delta_{\mathrm E}$
for the Euclidean codifferential. The equations defining $f^j$
give
\[
 \delta_{\mathrm E}\xi^j=0,\qquad
 \xi^j(\nu_{\mathrm E})=0,\qquad d\xi^j=d\vartheta^j .
\]
In Euclidean coordinates the Hodge Laplacian acts on each
component as $-\Delta$. It follows that
$-\Delta\xi^j=\delta_{\mathrm E}d\vartheta^j$. To identify the
remaining boundary condition, take $X$ tangent to $\mathbb S^k$.
There $\nabla_X^{\mathrm E}\nu_{\mathrm E}=X$ and $X(\xi^j(\nu_{\mathrm E}))=0$, so
\[
 (\nabla_X^{\mathrm E}\xi^j)(\nu_{\mathrm E})=-\xi^j(X).
\]
Consequently
\[
 (\nabla_{\nu_{\mathrm E}}^{\mathrm E}\xi^j)(X)+\xi^j(X)
       =d\xi^j(\nu_{\mathrm E},X)=d\vartheta^j(\nu_{\mathrm E},X).
\]
Choose a local orthonormal frame on the boundary and extend it
by Euclidean parallel transport along radial lines. In this frame
the normal component satisfies a Dirichlet condition and each
tangential component satisfies a Robin condition.
The principal interior operator is the scalar Laplacian on every
component. The boundary Schauder estimate on the fixed ball
therefore gives
\[
 \|\xi^j\|_{2,\beta}
 \leq C\left(
    \|\delta_{\mathrm E}d\vartheta^j\|_{0,\beta}
   +\|d\vartheta^j(\nu_{\mathrm E},\cdot)\|_{1,\beta;\mathbb S^k}
   +\|\xi^j\|_\infty\right).
\]
We explain why the last term can be removed. Otherwise there
would be a sequence of such remainders with $C^{2,\beta}$ norm
one and with $\|d\vartheta^j\|_{1,\beta}$ tending to zero. A
subsequence converges in $C^2$ to a one-form which is closed,
has zero divergence, and has zero normal component. Since the
ball is simply connected, this limit is $dh$ for a function
satisfying $\Delta h=0$ and $\partial_{\nu_{\mathrm E}} h=0$. Integration by
parts gives $\int_{B_1}|dh|^2=0$. The limit therefore vanishes.
The supremum term in the last display tends to zero as well,
contradicting the normalization. This proves the claim and gives
\[
                        \|\vartheta-df\|_{2,\beta}
                                      \leq CK^p \cE^\theta .
\]

We can now estimate both the metric and the Hessian of $f$.
Since $df^j=\vartheta^j-\xi^j$,
\[
 G-f^*\delta
  =T+\sum_j\bigl(
       \vartheta^j\otimes\xi^j+\xi^j\otimes\vartheta^j
                             -\xi^j\otimes\xi^j\bigr).
\]
Also,
$\Hess_G f^j=\nabla^G\vartheta^j-\nabla^G\xi^j$.
In coordinates $\nabla^G\xi^j$ consists of $\partial\xi^j$
and products of $\xi^j$ with the Christoffel symbols. Thus
\[
 \|\nabla^G\xi\|_{1,\beta}
      \leq C\bigl(1+\|\Gamma(G)\|_{1,\beta}\bigr)
                              \|\xi\|_{2,\beta}
      \leq CK^p \cE^\theta ,
\]
where $\Gamma(G)$ denotes the collection of Christoffel symbols.
Substitution gives the two estimates
\begin{equation}\label{eq:F-metric}
       \|G-f^*\delta\|_{2,\beta}
          +\|\Hess_G f\|_{1,\beta}\leq CK^p \cE^\theta .
\end{equation}

We next determine the boundary values of $f$. Write
$b=f|_{\mathbb S^k}$, let $N$ be the outward $G$-unit normal,
and put $\mathcal N=df(N)$. Denote by $\mathsf S_G$ and $H_G$
the outward shape operator and its trace for $G$. Under the
rescaling, $\mathsf S_G$ corresponds to $a\mathsf S$. Hence
\eqref{eq:shape-close} gives
\[
 \|\mathsf S_G-\Id\|_{1,\beta;\mathbb S^k}
       +\|H_G-k\|_{1,\beta;\mathbb S^k}
                              \leq CK^p \cE^\theta .
\]
The normal itself has polynomial $C^{2,\beta}$ norm. Indeed, at
$\omega\in\mathbb S^k$ its coordinate vector is
\[
                   N=\frac{G^{-1}\omega}
                              {(\omega^TG^{-1}\omega)^{1/2}},
\]
and the squared denominator is bounded below by $(CK)^{-1}$.
Together with the estimate for $f$, this gives
$\|\mathcal N\|_{2,\beta;\mathbb S^k}\leq CK^p$.

For tangent vectors $X,Y$ let
$\mathrm{II}_G(X,Y)=G(\mathsf S_G X,Y)$. With our outward
normal convention,
$\nabla_X^G Y=\nabla_X^\sigma Y-\mathrm{II}_G(X,Y)N$.
Applying this identity to each component of $f$ yields
\[
 \Hess_G f(X,Y)
       =\Hess_\sigma b(X,Y)+\mathrm{II}_G(X,Y)\mathcal N .
\]
Differentiating $\mathcal N=df(N)$ in a tangential direction
and using $\nabla_X^G N=\mathsf S_G X$ also gives
\[
 d(\mathcal N-b)(X)
       =\Hess_G f(X,N)+df\bigl((\mathsf S_G-\Id)X\bigr).
\]
The two terms on the right have $C^{1,\beta}$ norm at most
$CK^p \cE^\theta$ by \eqref{eq:F-metric} and the estimate for
$\mathsf S_G-\Id$. Let $b_0\in\mathbb R^n$ be the average of
$\mathcal N-b$ on $\mathbb S^k$ and write
\[
                         \mathcal N=b+b_0+e_0 .
\]
The derivative of $e_0$ has just been estimated. Its average
is zero, so integration along spherical geodesics of length at
most $\pi$ gives
$\|e_0\|_\infty\leq\pi\|de_0\|_\infty$. It follows that
\[
                         \|e_0\|_{2,\beta;\mathbb S^k}
                                      \leq CK^p \cE^\theta .
\]

Taking the $\sigma$-trace of the tangential Hessian identity
gives $\Delta_\sigma b=\tr_\sigma\Hess_G f-H_G\mathcal N$,
where $\Delta_\sigma=\operatorname{div}_\sigma\nabla^\sigma$.
Since $b+b_0=\mathcal N-e_0$, we obtain
\[
 (\Delta_\sigma+k)(b+b_0)
   =\tr_\sigma\Hess_G f-(H_G-k)\mathcal N-ke_0 .
\]
Each term on the right has $C^{1,\beta}$ norm at most
$CK^p \cE^\theta$. The kernel of $\Delta_\sigma+k$ consists of
the first spherical harmonics, namely the restrictions of the
linear functions on $\mathbb R^n$. Projecting each component
of $b+b_0$ onto this kernel, we may write
\[
                       b+b_0=B\omega+e_1 ,
\]
where $B$ is a constant real $n\times n$ matrix and $e_1$ is
orthogonal to the first harmonics. On this orthogonal complement,
the fixed-sphere Schauder estimate gives
\[
 \|e_1\|_{3,\beta;\mathbb S^k}
  \leq C\|(\Delta_\sigma+k)e_1\|_{1,\beta;\mathbb S^k}
  \leq CK^p \cE^\theta .
\]
Indeed, the usual estimate has an additional $\|e_1\|_\infty$
term. If it could not be removed, compactness would give a
nonzero element of the kernel orthogonal to every first harmonic.

We now use the prescribed boundary metric to identify $B$ up to
a small error. If $v$ is a unit tangent vector at $\omega$, then
$G(v,v)=1$. By \eqref{eq:F-metric},
\[
                  \bigl||db(v)|^2-1\bigr|\leq CK^p \cE^\theta .
\]
Differentiating $b+b_0=B\omega+e_1$ gives
$Bv=db(v)-de_1(v)$. Therefore
\[
 \begin{aligned}
 \bigl||Bv|^2-1\bigr|
 &\leq \bigl||db(v)|^2-1\bigr|
       +2|db(v)|\,|de_1(v)|+|de_1(v)|^2\\
 &\leq CK^p \cE^\theta .
 \end{aligned}
\]
Every unit vector in $\mathbb R^n$ is tangent to the sphere at
a point perpendicular to it. The last inequality thus holds for
every unit $v$, and
$\|B^TB-I\|\leq CK^p \cE^\theta$. Under the stated smallness
assumption the eigenvalues of $B^TB$ lie in $[1/2,3/2]$.
Let $O=B(B^TB)^{-1/2}$ be the orthogonal factor of $B$. Since
$|\sqrt\lambda-1|=|\lambda-1|/(\sqrt\lambda+1)$, we have
\[
                \|B-O\|=\|(B^TB)^{1/2}-I\|
                                  \leq CK^p \cE^\theta .
\]

Set $f_1=O^T(f+b_0)$. Translation and orthogonal multiplication
preserve the Euclidean metric, so $f_1^*\delta=f^*\delta$.
On the boundary,
\[
 f_1(\omega)-\omega
       =(O^TB-I)\omega+O^Te_1(\omega).
\]
Both terms have $C^{3,\beta}(\mathbb S^k)$ norm at most
$CK^p \cE^\theta$. To correct this boundary difference, choose a
fixed smooth function $\chi$ which vanishes on $[0,1/2]$ and
equals one near $1$, and put
\[
 h(y)=\chi(|y|)
      \left(f_1\!\left(\frac y{|y|}\right)-\frac y{|y|}\right),
 \qquad
 \Xi=f_1-h ,
\]
with $h=0$ on $|y|\leq1/2$. All derivatives through order four
of $y\mapsto y/|y|$ are bounded on $1/2\leq|y|\leq1$.
The chain rule and the H\"older product estimate consequently give
\[
 \|h\|_{3,\beta;B_1}
   \leq C\|f_1-\Id\|_{3,\beta;\mathbb S^k}
   \leq CK^p \cE^\theta .
\]
In particular $\Xi(\omega)=\omega$. Expanding
$D\Xi=Df_1-Dh$ gives
\[
 \|\Xi^*\delta-f_1^*\delta\|_{2,\beta}
 \leq C\bigl(2\|Df_1\|_{2,\beta}\|Dh\|_{2,\beta}
                         +\|Dh\|_{2,\beta}^2\bigr)
 \leq CK^p \cE^\theta .
\]
Combining this with \eqref{eq:F-metric}, we obtain
\[
                 \|G-\Xi^*\delta\|_{2,\beta}\leq CK^p \cE^\theta,
 \qquad          \|\Xi\|_{3,\beta}\leq CK^p .
\]

It remains to pass from a map which approximates the metric to
the boundary-fixing diffeomorphism in the statement. The lower
metric bound gives $G(v,v)\geq c_nK^{-1}|v|^2$. We require the
last metric error to be at most $c_n/(2K)$ in $C^0$. Then
\[
               |D\Xi(v)|^2
       \geq G(v,v)-\tfrac{c_n}{2K}|v|^2
       \geq \tfrac{c_n}{2K}|v|^2 .
\]
Thus $D\Xi$ is invertible throughout the closed ball. To see
global invertibility, fix $z\notin\mathbb S^k$. The boundary
values of $\Xi$ agree with the identity, so the straight-line
homotopy between these two maps avoids $z$ on the boundary.
Consequently $\deg(\Xi,B_1,z)$ is one for $|z|<1$ and zero for
$|z|>1$. All preimages of $z$ lie in a compact subset of the
open ball, and they are isolated by local invertibility. There
are therefore finitely many. Moreover, the sign of $\det D\Xi$
is constant on the connected ball. For $|z|<1$ the degree
formula now gives exactly one preimage and positive Jacobian
sign. For $|z|>1$ it gives no preimage. An interior point cannot
map to $\mathbb S^k$, since its open local image would then
contain an exterior point. Together with $\Xi|_{\mathbb S^k}
=\Id$, this proves that $\Xi$ maps the closed ball bijectively
onto itself. The inverse function theorem, also in boundary
charts, gives a $C^{3,\beta}$ inverse $Y=\Xi^{-1}$.

We record the dependence of the inverse estimate on $K$, since
it enters the final pullback. The lower bound on $D\Xi$ gives
\[
               DY=(D\Xi\circ Y)^{-1},\qquad
               \|DY\|_\infty\leq CK^{1/2}.
\]
In particular $Y$ is Lipschitz on the convex ball. The matrix
identity $A^{-1}-B^{-1}=A^{-1}(B-A)B^{-1}$ gives
\[
 [DY]_\beta
 \leq \|DY\|_\infty^2[D\Xi]_\beta
                         \operatorname{Lip}(Y)^\beta
 \leq CK^p .
\]
Differentiating $\Xi\circ Y=\Id$ a second time gives
\[
 D^2Y[u,v]
   =-DY\,(D^2\Xi\circ Y)[DYu,DYv].
\]
A third differentiation gives
\[
 \begin{aligned}
 D^3Y[u,v,w]=-DY\Bigl\{&
 (D^3\Xi\circ Y)[DYu,DYv,DYw]\\
 &+(D^2\Xi\circ Y)[D^2Y[u,v],DYw]\\
 &+(D^2\Xi\circ Y)[D^2Y[u,w],DYv]\\
 &+(D^2\Xi\circ Y)[D^2Y[v,w],DYu]\Bigr\}.
 \end{aligned}
\]
For each composed factor we use
$[A\circ Y]_\beta\leq[A]_\beta\operatorname{Lip}(Y)^\beta$.
Applying the $C^{0,\beta}$ product estimate first to the
second-derivative formula and then to the third-derivative
formula yields $\|Y\|_{3,\beta}\leq CK^p$.

Finally, since $\Xi\circ Y=\Id$, we have the exact identity
\[
 (Y^*G-\delta)_{ij}
  =(G-\Xi^*\delta)_{lm}(Y)\,\partial_iY^l\,\partial_jY^m .
\]
The $C^{2,\beta}$ product and composition estimates, together
with the bounds for $Y$, therefore give
\[
                       \|Y^*G-\delta\|_{2,\beta}
                                    \leq CK^p \cE^\theta .
\]
By \eqref{eq:round-flat-close},
$\|\overline G-\delta\|_{2,\beta}\leq Ca^2$. Since
$a^2\leq \cE^\theta$, the triangle inequality gives
$\|Y^*G-\overline G\|_{2,\beta}\leq CK^p \cE^\theta$.

Define $F=F_a\circ Y\circ F_a^{-1}$ on $B_a$ and regard it as
a map of $D_r$ in our cap coordinates. It fixes the boundary
pointwise. Since $g$ is smooth, elliptic boundary regularity for
\eqref{eq:original-MIT} gives smoothness of $\Psi$ up to $\Sigma$.
The matrix $G_\Psi$ stays positive definite, so $U$ and the
one-forms $\vartheta^j$ are smooth. The scalar Neumann problems
then give smooth $f^j$ up to the sphere. The boundary correction
is smooth and vanishes near the center, so $\Xi$ and its inverse
are smooth on the closed ball. This proves smoothness of $F$
and $F^{-1}$. Only the bounds through $C^{3,\beta}$ are needed
for the metric estimate. By the definition of $F$,
\[
             a^{-2}F_a^*(F^*g-\gbar)=Y^*G-\overline G.
\]
An ordinary derivative of order $j$ on the unit ball corresponds
to $a^j$ times the coordinate derivative of order $j$ on $B_a$,
and the second-derivative H\"older seminorm carries the factor
$a^{2+\beta}$. Thus the last estimate is precisely the weighted
estimate in \eqref{eq:reconstruction-conclusion}, up to the
fixed comparison constants for the round norms.

Only finitely many powers of $K$ have occurred. Choose $N_*$
to dominate the power in the final estimate, the powers needed
for the two matrix square roots, and $p+1$ at the step where
$CK^p \cE^\theta$ is compared with $c_n/(2K)$. With this choice,
a single condition $CK^{N_*}\cE^\theta\leq\epsilon_1$ implies
all the smallness conditions used in the proof.
\end{proof}

\subsection{The ordinary second derivative on a small cap}
\label{sec:ordinary-second-derivative}

We shall need to pass from a bound on the ordinary second derivatives
of the metric to a bound in the weighted norm. To see the difficulty,
consider the symmetric tensor $x_i b_j+x_j b_i$ in Euclidean
coordinates, where $b$ is a constant covector. Its tangential
restriction to every sphere about the origin vanishes, and all its
second derivatives vanish. Thus the boundary condition alone leaves
a part of the first derivative at the center undetermined. We show
that precisely this part gives a negative contribution to the scalar
curvature at the center.

\begin{lemma}\label{lem:ordinary-second-derivative}
Let $n\geq3$, $0<r\leq\pi/6$, and let $g=\gbar+h$ be a positive
$C^2$ metric on $D_r$. Suppose $h^T=0$ on $\Sigma$ and
$R[g](o)\geq n(n-1)$ at the center $o$. Put
\[
             M=\|\nbar^2h\|_{C^0},\qquad \delta=r^2M.
\]
There are constants $\delta_0,C>0$, depending only on $n$, such
that $\delta\leq\delta_0$ implies
\begin{equation}\label{eq:ordinary-low-derivatives}
 \|h\|_{C^0}+r\|\nbar h\|_{C^0}
                 \leq C\bigl(r\sqrt M+r^2M\bigr)
                  =C(\sqrt\delta+\delta).
\end{equation}
\end{lemma}

\begin{proof}
Choose perpendicular round unit vectors $v,\omega\in T_oD_r$.
Along $\gamma(s)=\exp_o(s\omega)$, $-r\leq s\leq r$, let $V$
be the round parallel translate of $v$. At both endpoints the
radial direction is normal to $\Sigma$, so $V$ is tangential.
The function $h_{\gamma(s)}(V,V)$ therefore vanishes at $s=\pm r$.
Its second derivative is $(\nbar^2_{\dot\gamma,\dot\gamma}h)(V,V)$
and has absolute value at most $M$. Write $H=h(o)$ and set
$T(v,v,\omega)=(\nbar_\omega h)_o(v,v)$. Taylor's formula gives
\begin{equation}\label{eq:ordinary-radial-taylor}
 0=H(v,v)\pm rT(v,v,\omega)+R_\pm,
                 \qquad |R_\pm|\leq\frac12r^2M.
\end{equation}
Adding gives $|H(v,v)|\leq r^2M/2$ for every unit $v$, since we
may choose $\omega$ perpendicular to any such $v$. Subtracting
gives the bound for $T$ on the same pairs. In particular,
\begin{equation}\label{eq:ordinary-pole-values}
 |H|\leq C\delta,\qquad
 |T(v,v,\omega)|\leq\frac12rM
       \quad (|v|=|\omega|=1,\ v\perp\omega).
\end{equation}
For $\delta_0\leq1$ the eigenvalues of $g(o)$ relative to
$\gbar(o)$ lie in $[1/2,3/2]$.

Let $e_1,\ldots,e_n$ be a round orthonormal basis at $o$, and write
$T_{ijk}=(\nbar_{e_k}h)(e_i,e_j)$ and $b_i=T_{iii}/2$, with no
summation in the definition of $b_i$. We claim that
\begin{equation}\label{eq:ordinary-affine-jet}
 T_{ijk}=\delta_{ik}b_j+\delta_{jk}b_i+E_{ijk},
                                  \qquad |E|\leq CrM .
\end{equation}
Indeed, $T_{iik}=O(rM)$ for $i\ne k$ by taking $v=e_i$ and
$\omega=e_k$ in \eqref{eq:ordinary-pole-values}. If $i,j,k$
are distinct, taking $v=(e_i+e_j)/\sqrt2$ and $\omega=e_k$
gives $T_{iik}+2T_{ijk}+T_{jjk}=O(rM)$, hence the same bound
for $T_{ijk}$. For $i\ne j$, evaluate $T(v,v,\omega)$ at
\[
 (v,\omega)=
 \left(\frac{e_i-e_j}{\sqrt2},\frac{e_i+e_j}{\sqrt2}\right),
 \qquad
 \left(\frac{e_i+e_j}{\sqrt2},\frac{e_i-e_j}{\sqrt2}\right).
\]
Multiplying by $2\sqrt2$ and using the bounds for $T_{iij}$ and
$T_{jji}$ yields
\[
 \begin{aligned}
 T_{iii}+T_{jjj}-2T_{iji}-2T_{ijj}&=O(rM),\\
 T_{iii}-T_{jjj}+2T_{iji}-2T_{ijj}&=O(rM).
 \end{aligned}
\]
Thus $T_{iji}=b_j+O(rM)$ and $T_{ijj}=b_i+O(rM)$. Symmetry in
the first two indices and $T_{iii}=2b_i$ account for all the
components.

We compute the scalar curvature contributed by the first two
terms of \eqref{eq:ordinary-affine-jet}. Consider the auxiliary
metric $\gamma_{ij}(x)=\delta_{ij}+x_ib_j+x_jb_i$ in a neighborhood
of the origin in $\mathbb R^n$. Since
$\partial_i\gamma_{j\ell}=\delta_{ij}b_\ell+\delta_{i\ell}b_j$,
its Christoffel symbols satisfy
\[
 \gamma_{\ell m}\Gamma^m_{ij}
 =\frac12(\partial_i\gamma_{j\ell}
          +\partial_j\gamma_{i\ell}-\partial_\ell\gamma_{ij})
 =\delta_{ij}b_\ell .
\]
Writing $w^\ell=\gamma^{\ell m}b_m$, we have
$\Gamma^\ell_{ij}=w^\ell\delta_{ij}$. At zero,
$w^\ell=b_\ell$, and differentiation of the inverse metric gives
\[
 \partial_jw^\ell(0)
 =-\partial_j\gamma_{\ell m}(0)b_m
 =-\delta_{\ell j}|b|^2-b_\ell b_j .
\]
Consequently the four terms in the Ricci tensor at zero are
\[
\begin{aligned}
 \partial_\ell\Gamma^\ell_{ij}
      &=(\partial_\ell w^\ell)\delta_{ij}
                     =-(n+1)|b|^2\delta_{ij},&
 -\partial_j\Gamma^\ell_{i\ell}
      &=-\partial_j w^i=|b|^2\delta_{ij}+b_ib_j,\\
 \Gamma^\ell_{\ell m}\Gamma^m_{ij}
      &=|b|^2\delta_{ij},&
 -\Gamma^\ell_{jm}\Gamma^m_{i\ell}
      &=-b_ib_j .
\end{aligned}
\]
Adding and tracing gives
\begin{equation}\label{eq:ordinary-affine-curvature}
 \operatorname{Ric}_{\gamma,ij}(0)=-(n-1)|b|^2\delta_{ij},
                  \qquad R[\gamma](0)=-n(n-1)|b|^2.
\end{equation}

We now compare this calculation with the actual metric at $o$.
In round normal coordinates there,
\[
 \gbar_{ij}=\delta_{ij},\qquad \partial\gbar=0,\qquad
 |\partial^2\gbar|\leq C,\qquad
 g_{ij}=\delta_{ij}+H_{ij},\qquad \partial_k g_{ij}=T_{ijk}.
\]
Although the round Christoffel symbols vanish there, their first
derivatives enter the relation between $\partial^2h$ and
$\nbar^2h$. In fact, at $o$,
\[
 \partial_\ell\partial_k h_{ij}
 =(\nbar_\ell\nbar_k h)_{ij}
    +(\partial_\ell\overline\Gamma^m_{ki})h_{mj}
    +(\partial_\ell\overline\Gamma^m_{kj})h_{im}.
\]
Since the round curvature is fixed and $r<1$, this gives
\begin{equation}\label{eq:ordinary-coordinate-second}
               |\partial^2h(o)|\leq C(M+|H|)\leq CM.
\end{equation}

To keep track of the errors, recall that the terms in the scalar
curvature containing $\partial^2g$ are linear in these derivatives,
and all remaining terms are quadratic in $\partial g$. This follows
by substituting the Christoffel formula in the four Ricci terms
above and using $\partial g^{-1}=-g^{-1}(\partial g)g^{-1}$.
The coefficients are products of inverse metric entries. At $o$,
\[
 |g^{-1}|\leq C,\qquad
 |g^{-1}-I|=|(I+H)^{-1}H|\leq C|H|\leq C\delta .
\]
The terms containing $\partial^2\gbar$ therefore differ from
$n(n-1)$ by at most $C\delta$, and those containing
$\partial^2h$ are bounded by $CM$. In the quadratic terms,
replacing $g^{-1}(o)$ by $I$ costs at most $C\delta|T|^2$.
Replacing $T$ in turn by its first two terms in
\eqref{eq:ordinary-affine-jet} costs at most
$C(|b||E|+|E|^2)$. The remaining expression is exactly
\eqref{eq:ordinary-affine-curvature}, since $\partial^2\gamma=0$.
Using $|T|\leq C(|b|+rM)$ and $\delta\leq1$, we conclude that
\begin{equation}\label{eq:ordinary-pole-curvature}
 \left|R[g](o)-n(n-1)+n(n-1)|b|^2\right|
 \leq C\bigl(M+\delta+\delta|b|^2+rM|b|+r^2M^2\bigr).
\end{equation}

The scalar curvature hypothesis bounds the left side from below
by $n(n-1)|b|^2$. Choose $C\delta_0\leq n(n-1)/4$ and use
\[
 CrM|b|\leq\frac{n(n-1)}4|b|^2+Cr^2M^2 .
\]
Moving both multiples of $|b|^2$ to the left, we obtain
\[
 |b|^2\leq C(M+\delta+r^2M^2)\leq CM,
 \qquad |\nbar h(o)|\leq C(\sqrt M+rM),
\]
where $\delta\leq M$ and $r^2M^2=\delta M$. Parallel translation
along the geodesic from $o$ to any point of $D_r$ now gives
\[
 \|\nbar h\|_{C^0}\leq|\nbar h(o)|+rM,\qquad
 \|h\|_{C^0}\leq |H|+r\|\nbar h\|_{C^0}.
\]
Together with \eqref{eq:ordinary-pole-values}, these inequalities
prove \eqref{eq:ordinary-low-derivatives}.
\end{proof}

In particular, put $B=\|h\|_{C^{2,\alpha}(\gbar)}$ and suppose
$r^2B\leq\delta_0$. Since $a=\sin r\leq r<1$, the two remaining
terms of the weighted norm add up to at most
$(a^2+a^{2+\alpha})B\leq2r^2B$. The lemma therefore gives
\begin{equation}\label{eq:ordinary-to-weighted}
             \|h\|_{2,\alpha;r}\leq C(r\sqrt B+r^2B).
\end{equation}
When this bound is at most $1/2$, the smallest eigenvalue of
$g$ relative to $\gbar$ is at least $1/2$ everywhere. From
$g^{-1}-\gbar^{-1}=-g^{-1}h\gbar^{-1}$ it follows in a round
orthonormal frame that
$\|g^{-1}-\gbar^{-1}\|_{C^0}\leq2\|h\|_{C^0}$.

\subsection{Local rigidity on small caps}\label{sec:smallcap}

We used an exact solution of the Dirac equation to find
coordinates in which the deformation is small. Once we have
these coordinates we can choose a spinor explicitly. The
calculation below explains why this choice gives a positive
quadratic form without imposing the two linearized curvature
equations.

\begin{proposition}[Local rigidity on small caps]\label{prop:smalllocal}
There are $r_*>0$ and $\varepsilon_*>0$, depending only on
$n,\alpha$, with the following property. Suppose $0<r\leq r_*$,
$g=\gbar+h$, and
\[
 h^T=0,\qquad \operatorname{div}_{\gbar}h=0,
 \qquad \|h\|_{2,\alpha;r}\leq\varepsilon_* .
\]
If $R_g\geq n(n-1)$ and $H_g\geq k\cot r$, then $h=0$.
Consequently, for a sufficiently small weighted metric difference,
the same curvature and boundary assumptions give rigidity up to
a diffeomorphism fixing $\Sigma$ pointwise.
\end{proposition}

\begin{proof}
Let $\tau=\tr_{\gbar}h$. Use the positive symmetric identification
in the interior and compare the boundary traces by matching the
unit normals. We take
\begin{equation}\label{eq:small-test}
 \Psi_*=\left(1-\frac{\tau}{4}\right)\Phi,\qquad
 b_{\Psi_*}=\left(1-\frac{\tau}{4}\right)^2\cos s .
\end{equation}
The second equality follows immediately from the definition of
the height. To see the reason for the first, differentiate
$(D_{\gbar+th}-n/2)(1-t\tau/4)\Phi$ at $t=0$. Since
$\divg_{\gbar}h=0$, the variation of the Dirac operator computed
in Section~\ref{sec:linearized-spinors} gives
\[
\begin{aligned}
 \dot Z
 &=\tfrac14\bigl(-\tau I+\ccl(d\tau)\bigr)\Phi
                      -(D_{\gbar}-n/2)(\tau\Phi/4)\\
 &=-\tfrac14\tau\Phi .
\end{aligned}
\]
Thus the derivative of $\tau$ has disappeared. In particular
$q(\dot Z,\dot Z)=\tau^2\cos s/16\geq0$.

For this proof let $P_*(h)$ denote the full quadratic coefficient
in Proposition~\ref{prop:dynamicidentity} for this choice of
spinor. By \eqref{eq:quadraticdefinition},
\begin{equation}\label{eq:small-full}
 P_*(h)=P_r(h,-\tau\Phi/4)
               +\frac1{16}\int_{D_r}\tau^2\cos s\,dv_{\gbar}.
\end{equation}
We estimate this expression on the entire divergence-free space
with $h^T=0$. In particular we impose neither $Lh=0$ nor $Mh=0$.

For the comparison with the Euclidean ball it is convenient
to change the radial coordinate. In place of $x=(a/r)s\omega$
used for reconstruction we now take $x=\sin s\,\omega$.
The two coordinates agree on the boundary and the round metric
in the latter coordinates is $\delta_{ij}+x_ix_j/(1-|x|^2)$.
Set $y=x/a$ and divide the pulled-back metric by $a^2$. On the
unit ball $B$ the round metric becomes
\[
 (G_a)_{ij}=\delta_{ij}+\frac{a^2y_i y_j}{1-a^2|y|^2}.
\]
We continue to write $h$ for the rescaled difference. It has
components $h_{ij}(ay)$ and $\tau=\tr_{G_a}h$. The induced
boundary metric is the unit round metric. For $a\leq1/2$,
$\|G_a-\delta\|_{C^{j,\alpha}}\leq C_j a^2$ for each fixed $j$.
Thus $\|h\|_{C^{2,\alpha}(B)}$ is uniformly equivalent to
$\varepsilon=\|h\|_{2,\alpha;r}$. In these variables the shifted
Dirac operator and the Killing connection are
\[
 D_{G_a+h}-\frac{an}{2},\qquad
 \nabla^{G_a+h}+\frac a2\ccl_{G_a+h}.
\]

Write $\Phi_a$ for the rescaled round frame, chosen to be the
identity at the origin in the symmetric frame of $G_a$. In this
frame the ordinary spin connection coefficients are $O(a^2)$
and the Killing term is $O(a)$ in every fixed smooth norm.
Integrating the parallel equation from the origin and
differentiating it gives
$\|\Phi_a-\Phi_0\|_{C^2(B)}\leq Ca$, where $\Phi_0=I$.
In particular $Q_0=\Gamma$ in these frames.
The first spinor variation is $\phi_a=-\tau\Phi_a/4$ and the
rescaled Dirac variation is $-a\tau\Phi_a/4$. The latter
vanishes at $a=0$.

On the boundary let $\nu$ be the inward unit normal and
$C=\ccl(\nu)$. Denote by $B_a[h]$ the infinitesimal rotation
in \eqref{eq:boundaryrotation}, computed for $G_a$, so
\[
 B_a[h]=\tfrac14\sum_{\alpha=1}^k
          h_{\nu\alpha}\ccl(e_\alpha)C,\qquad
 \dot\eta_a[h]=\phi_a|_{\partial B}-B_a[h]\Phi_a .
\]
Here $e_\alpha$ is an orthonormal tangential frame. At $a=0$
the reference metric is Euclidean and the same formula defines
$B_0[h]$.

We first compute the limiting quadratic form $P_0$ for a
Euclidean divergence-free tensor $h$ with $h^T=0$ on the unit
ball. In this calculation $N$ is the outward
Euclidean normal, $X=h(N,\cdot)^T$ is regarded as a tangential
one-form, and $\tau$ is the Euclidean trace. Put
$c_i=\ccl(e_i)$ in a Cartesian orthonormal frame. Since
$B_0[h]=-\ccl(N)\ccl(X)/4$, the first variations of the Killing
derivative and boundary difference are
\[
 w_i=\left(\frac18(\partial_jh_{i\ell}-\partial_\ell h_{ij})
                         c_jc_\ell-\frac14\partial_i\tau\right)\Phi_0,
 \qquad
 \dot\eta=\frac14\bigl(-\tau I+\ccl(N)\ccl(X)\bigr)\Phi_0 .
\]
All these Clifford matrices have even degree or are scalars, so
they commute with $\Gamma$. Hence the pairing with $Q_0=\Gamma$
reduces here to the ordinary real Hilbert--Schmidt product divided
by $m$. The matrices $c_jc_\ell$, $j<\ell$, are orthonormal
for this product and have zero trace. Thus
\[
 \frac{16}{m}\sum_i\Re\tr(Q_0w_i^*\Gamma w_i)
 =\sum_i\sum_{j<\ell}(\partial_j h_{i\ell}
                         -\partial_\ell h_{ij})^2+|d\tau|^2 .
\]
Replacing the sum over $j<\ell$ by half the sum over all $j,\ell$
and expanding gives
\begin{equation}\label{eq:flat-bulk-calculation}
 \frac{16}{m}\sum_i\Re\tr(Q_0w_i^*\Gamma w_i)
   =|\nabla h|^2-\mathcal B+|d\tau|^2,
 \qquad \mathcal B=\partial_i h_{j\ell}\,\partial_j h_{i\ell}.
\end{equation}

We evaluate the integral of $\mathcal B$ before computing the
spinor boundary term. Set $U_i=h_{j\ell}\partial_jh_{i\ell}$.
The divergence equation gives
\[
 \partial_i U_i=\mathcal B+h_{j\ell}\partial_j(\partial_i h_{i\ell})
               =\mathcal B .
\]
On $\partial B$ the boundary condition gives $h_{NN}=\tau$ and
$h_{\alpha\beta}=0$. Choose a tangential frame geodesic for the
unit sphere at the point under consideration. The ambient
connection satisfies $\nabla_\alpha N=e_\alpha$ and
$\nabla_\alpha e_\beta=-\delta_{\alpha\beta}N$ there. Hence
\[
\begin{aligned}
 (\nabla_\alpha h)_{\beta N}
    &=(\nabla^\Sigma_\alpha X)_\beta+\delta_{\alpha\beta}\tau,\\
 (\nabla_\alpha h)_{\beta\gamma}
    &=\delta_{\alpha\beta}X_\gamma+\delta_{\alpha\gamma}X_\beta,\\
 (\nabla_\alpha h)_{NN}
    &=\partial_\alpha\tau-2X_\alpha .
\end{aligned}
\]
Tracing the first two formulas in $\alpha,\beta$ and using
$\operatorname{div}h=0$ gives
\[
 (\nabla_N h)_{NN}=-\operatorname{div}_\Sigma X-k\tau,
 \qquad
 (\nabla_N h)_{N\alpha}=-(k+1)X_\alpha .
\]
Here $h_{NN}=\tau$ can be differentiated tangentially. The
normal derivative of $h_{NN}$ was obtained from the divergence
equation because the trace equality holds only on the boundary.
Substituting in $U_N$ gives
\[
\begin{aligned}
 U_N
 &=\tau(\nabla_N h)_{NN}
        +X_\alpha(\nabla_N h)_{N\alpha}
        +X_\alpha(\nabla_\alpha h)_{NN}\\
 &=-\tau\operatorname{div}_\Sigma X+\langle X,d_\Sigma\tau\rangle
                           -k\tau^2-(k+3)|X|^2 .
\end{aligned}
\]
Integrating the divergence on the closed sphere by parts yields
\begin{equation}\label{eq:flat-bulk-boundary}
 \int_B\mathcal B=\int_{\partial B} U_N
 =\int_{\partial B}\bigl(2\langle X,d_\Sigma\tau\rangle
                    -k\tau^2-(k+3)|X|^2\bigr).
\end{equation}

At $a=0$ the spinor boundary operator is $S=\Gamma(\mathcal A-k/2)$
on the unit sphere. Write $\gamma_\alpha=\ccl(N)\ccl(e_\alpha)$
and $E=X_\alpha\gamma_\alpha$. The constant frame satisfies
$\nabla^\Sigma_\alpha\Phi_0=-\gamma_\alpha\Phi_0/2$, so
$\mathcal A\Phi_0=(k/2)\Phi_0$. The scalar part of $4\dot\eta$ contributes
\[
 (\mathcal A-k/2)(-\tau\Phi_0)
             =-\ccl(N)\ccl(d_\Sigma\tau)\Phi_0 .
\]
For the other part use
$\gamma_\alpha E+E\gamma_\alpha=-2X_\alpha I$, whence
$\sum_\alpha\gamma_\alpha E\gamma_\alpha=(k-2)E$. We obtain
\[
\begin{aligned}
 (\mathcal A-k/2)(E\Phi_0)
 &=\left(\gamma_\alpha\gamma_\beta
                   (\nabla^\Sigma_\alpha X)_\beta
        -\frac12\sum_\alpha\gamma_\alpha E\gamma_\alpha
        -\frac k2 E\right)\Phi_0\\
 &=\left(-\operatorname{div}_\Sigma X
     +\sum_{\alpha<\beta}(d_\Sigma X)_{\alpha\beta}
                                \gamma_\alpha\gamma_\beta
     -(k-1)E\right)\Phi_0 .
\end{aligned}
\]
For $\alpha\ne\beta$, $\gamma_\alpha\gamma_\beta
=\ccl(e_\alpha)\ccl(e_\beta)$ is a tangential Clifford two-form.
It is orthogonal both to $I$ and to the two-forms
$\ccl(N)\ccl(e_\gamma)$ occurring in $E$. Pairing with
$4\dot\eta=(-\tau I+E)\Phi_0$ therefore gives
\[
 \frac{16}{m}\Re\tr(Q_0\dot\eta^*S\dot\eta)
 =\tau\operatorname{div}_\Sigma X-\langle X,d_\Sigma\tau\rangle
                                          -(k-1)|X|^2 .
\]
An integration by parts now gives
\begin{equation}\label{eq:flat-spinor-boundary}
 \frac{1}{m}\int_{\partial B}\Re\tr(Q_0\dot\eta^*S\dot\eta)
 =\frac1{16}\int_{\partial B}
       \bigl(-2\langle X,d_\Sigma\tau\rangle-(k-1)|X|^2\bigr).
\end{equation}
In $16P_0$, the contribution of $-\mathcal B$ in
\eqref{eq:flat-bulk-calculation} is the negative of
\eqref{eq:flat-bulk-boundary}. Subtracting the spinor boundary
term cancels both mixed terms, and the coefficient of $|X|^2$
becomes $(k+3)+(k-1)=2n$. We have proved
\begin{equation}\label{eq:flat-positive-form}
 P_0(h)=\frac1{16}\int_B(|\nabla h|^2+|d\tau|^2)
       +\frac{k}{16}\int_{\partial B}\tau^2
       +\frac{n}{8}\int_{\partial B}|X|^2.
\end{equation}
In particular, the boundary integral controls
$\|h\|_{L^2(\partial B)}^2$, since $|h|^2=\tau^2+2|X|^2$ there.
Integrating $\operatorname{div}(|h|^2y)$ in $B$ and applying
Cauchy--Schwarz gives
\[
 n\|h\|_2^2\leq\|h\|_{L^2(\partial B)}^2
                         +2\|h\|_2\|\nabla h\|_2 .
\]
Absorbing $n\|h\|_2^2/2$ proves
$P_0(h)\geq c_n\|h\|_{H^1(B)}^2$ for a constant $c_n>0$.

We return to the rescaled round cap. We have to take account
of the fact that a tensor with $\operatorname{div}_{G_a}h=0$
may have a small Euclidean divergence. In the $y$ coordinates,
$G_a^{-1}-I$ and the Christoffel symbols of $G_a$ are $O(a^2)$.
Consequently
\[
 \|\operatorname{div}_\delta h\|_2
   =\|(\operatorname{div}_\delta-\operatorname{div}_{G_a})h\|_2
   \leq Ca^2\|h\|_{H^1}.
\]
Solve
\[
 \Delta V+\nabla\operatorname{div}V=\operatorname{div}_\delta h
              \quad\text{in }B,\qquad V|_{\partial B}=0,
 \qquad \widetilde h=h-\mathcal L_V\delta .
\]
The left side of the equation for $V$ is
$\operatorname{div}_\delta(\mathcal L_V\delta)$. Its Dirichlet
kernel is zero by integration against $V$, which gives
$-\int_B(|\nabla V|^2+|\operatorname{div}V|^2)$. The elliptic
estimate thus gives
\[
 \|h-\widetilde h\|_{H^1}\leq C\|V\|_{H^2}
     \leq C\|\operatorname{div}_\delta h\|_2
     \leq Ca^2\|h\|_{H^1}.
\]
In particular, $\operatorname{div}_\delta\widetilde h=0$ and
$\widetilde h^T=0$ since the tangential derivatives of $V$
vanish on the boundary. Thus \eqref{eq:flat-positive-form}
applies to $\widetilde h$.

To compare the two energies, denote by $w_a[h]$ and $\dot\eta_a[h]$
the linearized Killing derivative and boundary difference on the
unit ball. In a $G_a$-orthonormal frame the formulas are
\[
\begin{aligned}
 (w_a[h])_i
 &=\left(\nabla^{G_a}_i+\frac a2 c_i\right)\phi_a
      +\left(\Omega_i^{G_a}(h)+\frac a4h_{ij}c_j\right)\Phi_a,\\
 \dot\eta_a[h]&=\phi_a|_{\partial B}-B_a[h]\Phi_a .
\end{aligned}
\]
Here $\Omega^{G_a}$ is the expression in \eqref{eq:connection-first}
using $G_a$ and its covariant derivative. At $a=0$ use the same
formulas with $\widetilde h$ and
$\phi_0=-\tr_\delta(\widetilde h)\Phi_0/4$. Since
\[
 \|\tr_{G_a}h-\tr_\delta\widetilde h\|_{H^1}
 \leq C\bigl(a^2\|h\|_{H^1}+\|h-\widetilde h\|_{H^1}\bigr),
\]
the equality $\phi_a=-\tau\Phi_a/4$ and
$\|\Phi_a-\Phi_0\|_{C^2}\leq Ca$ give
$\|\phi_a-\phi_0\|_{H^1}\leq Ca\|h\|_{H^1}$. Similarly
\[
 \|\Omega^{G_a}(h)-\Omega^\delta(\widetilde h)\|_2
 \leq C\bigl(a^2\|h\|_{H^1}+\|h-\widetilde h\|_{H^1}\bigr).
\]

On the boundary we must distinguish the rotation matrices from
their action on the spinors. The coefficients in the linear maps
$B_a$ and $B_0$ differ by $O(a^2)$ in $C^1$ because
$G_a-\delta=O(a^2)$ in this norm. Thus the trace theorem gives
\[
 \|B_a[h]-B_0[\widetilde h]\|_{H^{1/2}}
 \leq C\bigl(a^2\|h\|_{H^1}+\|h-\widetilde h\|_{H^1}\bigr)
 \leq Ca^2\|h\|_{H^1}.
\]
When we apply the matrices to the frames, however, we have
\[
\begin{aligned}
 B_a[h]\Phi_a-B_0[\widetilde h]\Phi_0
  ={}&(B_a[h]-B_0[\widetilde h])\Phi_a\\
    &+B_0[\widetilde h](\Phi_a-\Phi_0).
\end{aligned}
\]
The second summand has $H^{1/2}$ norm at most $Ca\|h\|_{H^1}$
since $\|\Phi_a-\Phi_0\|_{C^1}\leq Ca$. Combining these bounds
with the interior formula gives
\[
\begin{aligned}
 \|w_a[h]\|_2+\|\dot\eta_a[h]\|_{H^{1/2}(\partial B)}
    &\leq C\|h\|_{H^1},\\
 \|w_a[h]-w_0[\widetilde h]\|_2
 +\|\dot\eta_a[h]-\dot\eta_0[\widetilde h]\|_{H^{1/2}(\partial B)}
    &\leq Ca\|h\|_{H^1}.
\end{aligned}
\]
The boundary operator on the unit sphere is
\[
 S_a=\Gamma\left(\mathcal A+\frac{ak}{2}C
                         -\frac{k}{2}\sqrt{1-a^2}\right).
\]
It maps $H^{1/2}$ to $H^{-1/2}$ with uniform norm, and
$\|S_a-S_0\|_{H^{1/2}\to H^{-1/2}}\leq Ca$. Here $S_0$ is
the flat operator $S$ above. The volume density differs from the
Euclidean one by $O(a^2)$. The extra integral in
\eqref{eq:small-full}, after division by $a^{n-2}$, is
\[
             \frac{a^2}{16}\int_B\tau^2\cos s\,dv_{G_a}
                              \leq Ca^2\|h\|_{L^2(B)}^2.
\]
Changing one factor at a time in the other two pairings gives
\[
 \left|a^{2-n}P_*(h)-P_0(\widetilde h)\right|
                           \leq Ca\|h\|_{H^1(B)}^2 .
\]
Indeed, a derivative in the interior contributes $a^{-1}$ and
the volume contributes $a^n$. The boundary operator contributes
$a^{-1}$ and the boundary area contributes $a^{n-1}$. Thus the
common factor in the two physical integrals is $a^{n-2}$.
Similarly,
\[
 \mathcal H_r(h)^2
  =a^{n-2}\int_B\bigl(|\nabla^{G_a}h|_{G_a}^2+|h|_{G_a}^2\bigr)
                                                    \,dv_{G_a},
\]
which is uniformly comparable to $a^{n-2}\|h\|_{H^1(B)}^2$.
Since $\|\widetilde h\|_{H^1}\geq(1-Ca^2)\|h\|_{H^1}$, the
lower bound for $a^{2-n}P_*(h)$ has coefficient at least
$c_n(1-Ca^2)^2-Ca$. Taking $r_*$ small gives, for a fixed
$\gamma>0$,
\begin{equation}\label{eq:small-positive-form}
                      P_*(h)\geq\gamma\mathcal H_r(h)^2 .
\end{equation}

We finish by estimating the terms of order higher than two.
On the unit ball write $W,Z,\eta$ for the Killing derivative,
the shifted Dirac operator applied to the spinor, and the boundary
difference for \eqref{eq:small-test}, respectively, with the
operators rescaled as above. The spinor is exactly $\Phi_a+\phi_a$
in the symmetric identification. The coefficients of the Killing
connection are smooth in the metric and linear in its first
derivatives, up to terms of order zero in those derivatives.
Taylor's formula as in Lemma~\ref{lem:tame} gives, in the moving
orthonormal frames,
\[
 |W-w_a[h]|\leq C\bigl(|h|^2+|h||\partial h|\bigr).
\]
Indeed $|\phi_a|\leq C|h|$ and
$|\partial\phi_a|\leq C(|h|+|\partial h|)$, uniformly in $a$.
Clifford contraction therefore yields
\[
 \|W-w_a[h]\|_2+
 \left\|Z+\tfrac{a\tau}{4}\Phi_a\right\|_2
       \leq C\varepsilon\|h\|_{H^1(B)} .
\]

Let $R_{a,h}$ be the spin rotation that takes the symmetric
components to the boundary identification. Its derivative at
$h=0$ is $-B_a[h]$. Consequently on the unit sphere
\[
 \eta-\dot\eta_a[h]=(R_{a,h}-I+B_a[h])\Phi_a
                              +(R_{a,h}-I)\phi_a .
\]
Every term of $R_{a,h}-I+B_a[h]$ is a product of two entries
of $h$ times a smooth coefficient depending on the metric.
We take one factor in $C^1$ and the other in $H^{1/2}$. Since
$\|R_{a,h}-I\|_{C^1}\leq C\varepsilon$, multiplication by
$C^1$ functions and the trace theorem give
\[
 \|\eta-\dot\eta_a[h]\|_{H^{1/2}(\partial B)}
         \leq C\varepsilon\|h\|_{H^1(B)} .
\]
The linear terms are bounded by $C\|h\|_{H^1(B)}$ in the
corresponding norms. In each interior pairing we use
Cauchy--Schwarz and the volume ratio $1+O(\varepsilon)$.
For the boundary pairing we use the uniform bound of $S_a$
from $H^{1/2}$ to $H^{-1/2}$. Subtracting the quadratic terms
one factor at a time and restoring the common factor $a^{n-2}$
gives, in the original variables,
\[
\begin{aligned}
 &\left|\mathscr P_r(g,\Psi_*)+
       \int_{D_r}q(Z_*,Z_*)\,dv_g-P_*(h)\right|\\
 &\hspace{14mm}\leq C\varepsilon a^{n-2}\|h\|_{H^1(B)}^2
                         \leq C\varepsilon\mathcal H_r(h)^2 ,
\end{aligned}
\]
where $Z_*=(D_g-n/2)\Psi_*$. The sum of the first two terms
inside the absolute value equals $-T_g(b_{\Psi_*})/4$ by
Proposition~\ref{prop:dynamicidentity}. It is nonpositive since
the two curvature differences and the height in
\eqref{eq:small-test} are nonnegative. Thus
\[
         0\geq(\gamma-C\varepsilon)\mathcal H_r(h)^2
\]
by \eqref{eq:small-positive-form}. Taking
$C\varepsilon_*\leq\gamma/2$ forces $h=0$. Finally for a metric
given in arbitrary coordinates apply \eqref{eq:divergence-gauge}
first, reducing the initial threshold by the uniform constant in
that estimate. The pullback fixes the boundary and preserves both
curvature inequalities, so the same argument proves rigidity.
\end{proof}

\section{Proof of the radius bounds}\label{sec:assembly}

We now determine how large a deformation we can allow at a given
radius. For admissible metrics we can substitute
\eqref{eq:admissible-recovery} in Proposition~\ref{prop:reconstruction}.
The resulting estimate contains two competing factors. The power of $\sin r$ is small, while the power of the
metric bound $K$ may be large. We choose the exponent in the
theorem so that the product stays within the neighborhood in
which we have proved local rigidity.

Recall that $a=\sin r$ and $c=\cos r$. With $N_*\geq1$ as in
Proposition~\ref{prop:reconstruction}, put
\begin{equation}\label{eq:final-exponents}
 \beta=\frac{\alpha}{2},\qquad
 \theta=\frac{\alpha}{n+3+2\alpha},\qquad
 \zeta=\frac{\theta}{N_*}.
\end{equation}
In particular, $N_*\zeta=\theta$. We first explain how a given
bound $K$ on the metric enters the small-cap argument.

Let $g$ be admissible and satisfy \eqref{eq:metric-budget}.
Take $r$ in the common small-radius range of
\eqref{eq:divergence-gauge} and
Proposition~\ref{prop:smalllocal}, both with exponent $\beta$.
Suppose
\begin{equation}\label{eq:budget-radius}
                    CK^{N_*}a^\theta<\epsilon ,
\end{equation}
where $C$ includes the factor $C_n^\theta$ coming from
\eqref{eq:admissible-recovery}. If $\epsilon\leq\epsilon_1$,
Proposition~\ref{prop:reconstruction} gives a boundary-fixing
diffeomorphism $F$ with
\[
          \|F^*g-\gbar\|_{2,\beta;r}
                \leq CK^{N_*}a^\theta<\epsilon .
\]
The exponent $\beta$ here is the one furnished by interpolation
in the reconstruction argument. Choose $\epsilon$ smaller than
the threshold for \eqref{eq:divergence-gauge} at this exponent.
That estimate gives a second boundary-fixing map $G$ such that
\[
 h=G^*F^*g-\gbar,\qquad
 \divg_{\gbar}h=0,\qquad h^T=0,\qquad
 \|h\|_{2,\beta;r}\leq C_{\rm g}\epsilon .
\]
Both maps are smooth by the regularity arguments in
Sections~\ref{sec:reconstruction} and~\ref{lem:gauge}, and both
fix $\Sigma$ pointwise. Hence $\gbar+h$ is again admissible.
Choose $C_{\rm g}\epsilon\leq\varepsilon_*$, where
$\varepsilon_*$
is the constant of Proposition~\ref{prop:smalllocal} for
exponent $\beta$. It follows that $h=0$ and
$(F\circ G)^*g=\gbar$. All three restrictions on $\epsilon$
depend only on $n,\alpha$.

In particular, a finite bound $K$ suffices whenever
\[
                    \sin r<b_*K^{-N_*/\theta}.
\]
Indeed, choose $b_*>0$ so that $\arcsin b_*$ lies in the
small-radius range just used and $Cb_*^\theta\leq\epsilon$.
Then $K\geq2$ gives $\sin r<b_*$, and raising the displayed
inequality to the power $\theta$ gives
$CK^{N_*}(\sin r)^\theta<Cb_*^\theta$.

\begin{proof}[Proof of Theorem~\ref{thm:global-main}]
By the strict inequality in \eqref{eq:main-allowance} we may
choose a smooth boundary-fixing diffeomorphism in the infimum
defining $A_r(g)$ whose pullback satisfies
\begin{equation}\label{eq:representative-size}
 A:=\|g-\gbar\|_{2,\alpha;r}
       +\|g^{-1}-\gbar^{-1}\|_{C^0}<A_0ca^{-\zeta}.
\end{equation}
Here we continue to denote the pulled-back metric by $g$. It is
admissible. At any point, let $\lambda$ be an eigenvalue of $g$
in a $\gbar$-orthonormal frame. The two terms defining $A$ give
$|\lambda-1|\leq A$ and $|\lambda^{-1}-1|\leq A$. Therefore
\[
                     (1+A)^{-1}\leq\lambda\leq1+A .
\]
Taking $K=2+A$, we have
\begin{equation}\label{eq:representative-budget}
 K^{-1}\gbar\leq g\leq K\gbar,\qquad
 \|g-\gbar\|_{2,\alpha;r}\leq K,\qquad K\geq2 .
\end{equation}
This is where the inverse metric in the definition of $A_r(g)$
enters the proof.

Since $N_*\geq1$, convexity gives
$(2+A)^{N_*}\leq2^{N_*-1}(2^{N_*}+A^{N_*})$. Using
\eqref{eq:representative-size} and $N_*\zeta=\theta$, we obtain
\begin{align}
 CK^{N_*}a^\theta
 &\leq C_1 a^\theta+C_1 A^{N_*}a^\theta\notag\\
 &< C_1 a^\theta+C_1 A_0^{N_*}c^{N_*}a^{\theta-N_*\zeta}\notag\\
 &= C_1 a^\theta+C_1 A_0^{N_*}c^{N_*}.
 \label{eq:radius-absorption}
\end{align}
First fix $a_0\in(0,1)$ so that $\arcsin a_0$ is in the
small-radius range above and $C_1a_0^\theta<\epsilon/2$. Next
choose $A_0$ so that $C_1A_0^{N_*}<\epsilon/2$. Since $c\leq1$,
the two terms in \eqref{eq:radius-absorption} are then each less
than $\epsilon/2$ whenever $a<a_0$. The small-cap argument
applies.

For $a\geq a_0$, the bound on the first derivative in
\eqref{eq:weighted-norm} and the volume bound give
\[
 \|g-\gbar\|_{W^{1,2n}}\leq C_n a_0^{-1}
                   \|g-\gbar\|_{2,\alpha;r}
              < C_n A_0 a_0^{-1-\zeta}c .
\]
Apply Theorem~\ref{thm:first-order} with $r_0=\arcsin a_0$ and
$p=2n$. Since $a_0$ is fixed, we can decrease $A_0$ so that
$C_n A_0 a_0^{-1-\zeta}<\delta$. This preserves the small-cap
estimate and proves rigidity also for $a\geq a_0$.

In either range of radii, composing the smooth maps just obtained
with the one chosen in \eqref{eq:representative-size} gives a
smooth diffeomorphism fixing $\Sigma$ pointwise which pulls the
original metric back to $\gbar$.

Finally, if $g$ is admissible and nonround, the rigidity
assertion implies
\[
                  A_r(g)\geq A_0 c a^{-\zeta}\geq A_0c .
\]
For every $r$ sufficiently close to $\pi/2$,
Proposition~\ref{prop:su-upper-bound} gives an admissible metric
$g_r$ with $A_r(g_r)\leq C_1 c$. Its scalar curvature is strictly
larger than $n(n-1)$, so it cannot be isometric to $\gbar$.
Taking the infimum proves the two-sided estimate in
Theorem~\ref{thm:global-main}.
\end{proof}

\begin{proof}[Proof of Corollary~\ref{cor:unweighted}]
Choose a smooth boundary-fixing diffeomorphism realizing the
strict inequality in \eqref{eq:unweighted-allowance}. Denote
the pullback again by $g$ and put
\[
 h=g-\gbar,\qquad B=\|h\|_{C^{2,\alpha}(\gbar)}
                         <B_0\frac{c}{a^2}.
\]
To apply the theorem we need to control $g^{-1}$ as well.
Whenever $\|h\|_{C^0}\leq1/2$, all eigenvalues of $g$ relative
to $\gbar$ are at least $1/2$. The identity
$g^{-1}-\gbar^{-1}=-g^{-1}h\gbar^{-1}$ then gives
\[
       \|g^{-1}-\gbar^{-1}\|_{C^0}\leq2\|h\|_{C^0},
       \qquad A_r(g)\leq3\|h\|_{2,\alpha;r}.
\]
We show how to obtain the required bound for $h$ when the
ordinary norm $B$ is allowed to grow at the pole.

For $0<r\leq\pi/6$, the inequality $\sin r\geq2r/\pi$ gives
\[
 r^2\|\nbar^2 h\|_{C^0}\leq r^2 B
       <B_0 c\left(\frac{r}{\sin r}\right)^2
       \leq\frac{\pi^2}{4}B_0 .
\]
Take $\pi^2 B_0/4$ below the threshold in
Lemma~\ref{lem:ordinary-second-derivative}. The hypotheses at
the pole and on the boundary follow from admissibility. By
\eqref{eq:ordinary-to-weighted},
\[
 \|h\|_{2,\alpha;r}\leq C(r\sqrt B+r^2 B)
                 \leq C_2(\sqrt{B_0}+B_0).
\]
Choose $B_0$ so small that this last expression is less than
$1/2$ and that $3C_2(\sqrt{B_0}+B_0)<\sqrt3 A_0/2$.
Since $c\geq\sqrt3/2$ and $a^{-\zeta}\geq1$ in this range,
we obtain $A_r(g)<A_0ca^{-\zeta}$.

For $\pi/6\leq r<\pi/2$, we have $a\geq1/2$. Thus
$\|h\|_{C^0}\leq B<4B_0 c$. Taking $4B_0\leq1/2$ and
$12B_0\leq A_0$, we get
\[
 A_r(g)\leq3\|h\|_{2,\alpha;r}
      \leq3B<12B_0 c\leq A_0ca^{-\zeta}.
\]
Theorem~\ref{thm:global-main} now applies on both intervals.
Composing with the first coordinate change gives the desired
boundary-fixing isometry.

For the examples of Proposition~\ref{prop:su-upper-bound},
\eqref{su:final-C2alpha} gives
\[
 \|g_r-\gbar\|_{C^{2,\alpha}(\gbar)}
 \leq C(\pi/2-r)\leq C\frac{\pi}{2}\cos r ,
\]
where we used $\sin t\geq2t/\pi$ at $t=\pi/2-r$. Taking the
identity as a competitor gives the same upper bound for the
infimum in \eqref{eq:unweighted-allowance}. Since these metrics
are nonround and $a^2\to1$, the order at the hemisphere is
optimal also in the ordinary norm.
\end{proof}

\appendix
\section{Radial integrals for the scalar and vector modes}
\label{sec:angular-radial}

Here we derive the two radial formulas used in
Section~\ref{sec:positivity}. We write $A=\sin s$, $b=\cos s$,
$q=\cot s$ and $\lambda_\ell=\mu-k$. In particular
$A'=b$, $b'=-A$, $q'=-A^{-2}$. We use the radially parallel
orthonormal frame $e_0=\partial_s$,
$e_\alpha=A^{-1}\widetilde e_\alpha$, where
$\widetilde e_\alpha$ is orthonormal for $\sigma$.
For a quantity $f$ on a sphere of fixed $s$, put
$\langle f\rangle=\int_{\mathbb S^k}f\,dv_\sigma$.
All integrations in $s$ can first be made on $[\varepsilon,r]$
and then passed to the limit. The radial smoothness of $u$
and $v/A$ gives $u,u',v'=O(1)$ and $v=O(s)$ at the center.

\subsection{The scalar component}

For the calculation of \eqref{eq:positivity-scalar-factor} we
take $h=uY\,ds^2+v(ds\otimes dY+dY\otimes ds)$. Write
$Y_\alpha=D_\alpha Y$ and $Y_{\alpha\beta}=D_\alpha D_\beta Y$
in the unit-sphere frame. In the orthonormal frame on the cap,
the components of $h$ are
\[
          h_{00}=uY,\qquad h_{0\alpha}=\frac vA Y_\alpha,
          \qquad h_{\alpha\beta}=0 .
\]
The radial derivatives are
\[
 \nbar_0h_{00}=u'Y,\qquad
 \nbar_0h_{0\alpha}=\frac{v'-qv}{A}Y_\alpha,\qquad
 \nbar_0h_{\alpha\beta}=0 .
\]
Using $\nbar_{e_\alpha}e_0=qe_\alpha$ and
$\langle\nbar_{e_\alpha}e_\beta,e_0\rangle
=-q\delta_{\alpha\beta}$ gives the angular derivatives
\[
\begin{aligned}
 \nbar_\alpha h_{00}
    &=\frac{u-2qv}{A}Y_\alpha,\\
 \nbar_\alpha h_{0\beta}
    &=\frac{v}{A^2}Y_{\alpha\beta}
                         +quY\delta_{\alpha\beta},\\
 \nbar_\alpha h_{\beta\gamma}
    &=\frac{qv}{A}
       (\delta_{\alpha\beta}Y_\gamma
                       +\delta_{\alpha\gamma}Y_\beta).
\end{aligned}
\]
In particular, $\tau=uY$. Taking the divergence in these
formulas and subtracting it from $d\tau$ gives
\[
 \omega
 =\left(-kqu+\frac{\mu v}{A^2}\right)Y\,ds
                     +(u-v'-kqv)\,dY .
\]

In \eqref{eq:positivity-local-form} the two contractions
$|\nbar h|^2$ and $B$ occur only through their difference. By
the definition of $B$,
\[
       |\nbar h|^2-B
          =\frac12\sum_{i,j,l}
                  (\nbar_i h_{jl}-\nbar_j h_{il})^2 .
\]
The nonzero differences are, up to interchange of $i$ and $j$,
\[
\begin{aligned}
 \nbar_0h_{\alpha0}-\nbar_\alpha h_{00}
    &=\frac{v'-u+qv}{A}Y_\alpha,\\
 \nbar_0h_{\alpha\beta}-\nbar_\alpha h_{0\beta}
    &=-\frac{v}{A^2}Y_{\alpha\beta}
                         -quY\delta_{\alpha\beta},\\
 \nbar_\alpha h_{\beta\gamma}-\nbar_\beta h_{\alpha\gamma}
    &=\frac{qv}{A}
          (\delta_{\alpha\gamma}Y_\beta
                       -\delta_{\beta\gamma}Y_\alpha).
\end{aligned}
\]
To take their squares, we use
$\langle|dY|^2\rangle=\mu$ and
\[
 \langle|D^2Y|^2\rangle
   =\langle(\Delta_\sigma Y)^2\rangle
       -(k-1)\langle|dY|^2\rangle
   =\mu(\mu-k+1).
\]
The second identity follows by integration by parts on the unit
sphere. For the third difference above, summing the squares
over $\alpha<\beta$ and $\gamma$ counts each $Y_\alpha^2$ exactly
$k-1$ times. Thus
\begin{equation}\label{eq:positivity-scalar-table}
\begin{aligned}
 \langle|\nbar h|^2-B\rangle
 ={}&\frac{\mu}{A^2}(v'-u+qv)^2
     +\frac{\mu(\mu-k+1)}{A^4}v^2
     -\frac{2\mu q}{A^2}uv+kq^2u^2\\
    &+\frac{(k-1)\mu q^2}{A^2}v^2 .
\end{aligned}
\end{equation}
Using the components of $h$ and $\omega$ we also find
\[
\begin{aligned}
 \langle|h|^2\rangle
   &=u^2+\frac{2\mu}{A^2}v^2,\\
 \langle|\omega|^2\rangle
   &=\left(-kqu+\frac{\mu v}{A^2}\right)^2
                      +\frac{\mu}{A^2}(u-v'-kqv)^2,\\
 \langle U_0\rangle
   &=uu'+\frac{\mu}{A^2}(vv'+uv-3qv^2).
\end{aligned}
\]
For the last line, the three contributions to
$U_0=h_{jl}\nbar_jh_{0l}$ come from
$h_{00}\nbar_0h_{00}$, $h_{0\alpha}\nbar_0h_{0\alpha}$, and
$h_{\alpha0}\nbar_\alpha h_{00}$.

We spell out the cancellation of the radial derivatives. Since
$db=-A\,ds$, the three terms involving $db$ in
\eqref{eq:positivity-local-form} have angular integral
\[
\begin{aligned}
 A\left\{(\langle|h|^2\rangle)'
              -2\langle U_0\rangle-2\langle\tau\omega_0\rangle\right\}
   =2kAq\,u^2-\frac{4\mu}{A}uv
                     +\frac{2\mu}{A}(vv'+qv^2).
\end{aligned}
\]
In particular the terms $2Auu'$ cancel. In
$\langle|\nbar h|^2-B-|\omega|^2\rangle$, the two squares
containing $v'$ occur through the difference
\[
 (v'-u+qv)^2-(v'-u+kqv)^2
 =-2(k-1)qv(v'-u)-(k^2-1)q^2v^2 .
\]
Hence the $v'^2$ terms cancel as well. Including the volume
factor $A^k$, and writing
\[
                      F=\mu A^{k-1}\bigl(1-(k-1)q^2\bigr),
\]
the full interior integrand for $16P_r(h)$ becomes
\[
\begin{aligned}
 &-kbA^{k-2}\bigl((k+1)b^2-2\bigr)u^2
       +4\mu(kb^2-1)A^{k-3}uv\\
 &\hspace{12mm}
       +2Fvv'-(k-1)\mu bA^{k-4}(1+kb^2)v^2 .
\end{aligned}
\]
Since $F'=(k-1)\mu bA^{k-4}(3-kb^2)$, the second line is
\[
                         (Fv^2)'-4(k-1)\mu bA^{k-4}v^2 .
\]
At $s=r$ we have $x=v(r)dY$ on the sphere of radius $a$, so
$\int_\Sigma|x|^2\,d\sigma=\mu a^{k-2}v(r)^2$. Therefore
\[
 F(r)v(r)^2
   =\left(a-\frac{(k-1)c^2}{a}\right)
                           \int_\Sigma|x|^2\,d\sigma .
\]
This is exactly the term subtracted in
\eqref{eq:positivity-local-form}. Since $v=O(s)$, the primitive
$Fv^2=O(s^{k-1})$ tends to zero at the center, including when
$k=2$. After evaluating the two endpoints and dividing by
four, we obtain
\begin{equation}\label{eq:positivity-scalar-raw}
\begin{aligned}
 4P_r(h)=\int_0^r\bigg\{&
 -\frac{k}{4}bA^{k-2}\bigl((k+1)b^2-2\bigr)u^2
       +\mu(kb^2-1)A^{k-3}uv\\
 &\hspace{22mm}-(k-1)\mu bA^{k-4}v^2\bigg\}\,ds .
\end{aligned}
\end{equation}

We now use the constraints to write this integral as a sum of
squares. Substitute $\mu v=\theta+kAbu/2$ into
\eqref{eq:positivity-scalar-raw}. Collecting the coefficients
of $u^2$, $u\theta$, and $\theta^2$ gives the integrand
\[
 \frac{k(k-1)\lambda_\ell}{4\mu}A^{k-2}b^3u^2
 +A^{k-3}\left(\frac{k(\lambda_\ell+1)}{\mu}b^2-1\right)u\theta
 -\frac{k-1}{\mu}bA^{k-4}\theta^2 .
\]
Recall that $\theta=\mu v-kAbu/2$ and $w=A^{k-2}b\theta$.
By \eqref{eq:positivity-theta},
\[
 w'=\frac{\lambda_\ell}{2} A^{k-2}b\,u-A^{k-3}\theta.
\]
In the last equality we used $b^2+A^2=1$. We can now match the
$u^2$ term by multiplying $(w')^2$ by an appropriate weight. Put
\[
                 C_0=\frac{k(k-1)}{\mu\lambda_\ell},\qquad
                 J=\frac{A^{k-3}}{\lambda_\ell}(kb^2-1).
\]
Subtracting
\[
                   C_0\bigl(bA^{2-k}(w')^2+\mu bA^{-k}w^2\bigr)
\]
from the preceding integrand cancels its $u^2$ term and leaves
\[
 A^{k-3}(kb^2-1)u\theta
       -\frac{k-1}{\lambda_\ell}bA^{k-4}(1+kb^2)\theta^2 .
\]
This remainder is $(J\theta^2)'$. Indeed,
$2\theta'=\lambda_\ell\,u-2(k-1)q\theta$, and direct differentiation gives
\[
 J'-2(k-1)qJ
   =\frac{bA^{k-4}}{\lambda_\ell}
          \bigl(-(k+1)(kb^2-1)-2kA^2\bigr)
   =-\frac{k-1}{\lambda_\ell}bA^{k-4}(1+kb^2).
\]
The primitive $J\theta^2$ vanishes at $r$ because $\theta(r)=0$.
At the center, $u=O(1)$ and $v=O(s)$ imply $\theta=O(s)$, so
$J\theta^2=O(s^{k-1})$. We have proved
\[
        4P_r(h)=C_0\int_0^r
             \bigl\{bA^{2-k}(w')^2+\mu bA^{-k}w^2\bigr\}\,ds .
\]

\subsection{The vector component}

The only nonzero entries of the reduced tensor are
$h_{0\alpha}=h_{\alpha0}=v W_\alpha/A$. The same connection
formulas now give
\[
\begin{aligned}
 \nbar_0 h_{0\alpha}&=A^{-1}(v'-qv)W_\alpha,\qquad
 \nbar_\alpha h_{00}=-2qvW_\alpha/A,\\
 \nbar_\alpha h_{0\beta}&=v D_\alpha W_\beta/A^2,\\
 \nbar_\alpha h_{\beta\gamma}
 &=\frac{qv}{A}(\delta_{\alpha\beta}W_\gamma+
                             \delta_{\alpha\gamma}W_\beta).
\end{aligned}
\]
Since $\divg_\sigma W=0$ and $\langle|W|^2\rangle=1$, we have
\[
\begin{aligned}
 \tau&=0,\qquad \langle|h|^2\rangle=2v^2/A^2,\qquad
 \langle|\omega|^2\rangle=(v'+kqv)^2/A^2,\\
 \langle U_0\rangle
   &=\langle h_{0\alpha}\nbar_0h_{0\alpha}
                     +h_{\alpha0}\nbar_\alpha h_{00}\rangle
     =\frac{vv'-3qv^2}{A^2}.
\end{aligned}
\]
Unlike $dY$, the form $W$ contributes an antisymmetric
derivative to $\nbar_\alpha h_{\beta0}-\nbar_\beta h_{\alpha0}$.
In fact $\langle|DW|^2\rangle=\mu-1$, and integrating by parts
and commuting the derivatives on the sphere gives
\[
 \langle D_\alpha W_\beta D^\beta W^\alpha\rangle
 =-\langle W^\beta D_\beta D^\alpha W_\alpha\rangle
       -(k-1)\langle|W|^2\rangle=-(k-1).
\]
Hence $\tfrac12\langle\sum_{\alpha,\beta}
(D_\alpha W_\beta-D_\beta W_\alpha)^2\rangle=\mu+k-2$.
Summing the squares of the differences as in the scalar case gives
\[
 \langle|\nbar h|^2-B\rangle
 =\frac{(v'+qv)^2}{A^2}
 +\frac{(\mu-1)+(\mu+k-2)}{A^4}v^2
 +\frac{(k-1)q^2}{A^2}v^2 .
\]
The terms with $db$ in \eqref{eq:positivity-local-form} give
\[
 A\left\{\left(\frac{2v^2}{A^2}\right)'
                -2\frac{vv'-3qv^2}{A^2}\right\}
          =\frac{2vv'}{A}+\frac{2b}{A^2}v^2.
\]
The last term cancels $-b\langle|h|^2\rangle$. Subtracting
the square in $\langle|\omega|^2\rangle$ leaves the difference
\[
 (v'+qv)^2-(v'+kqv)^2=-2(k-1)qvv'-(k^2-1)q^2v^2.
\]
Thus the interior integrand for $16P_r(h)$, including the
volume factor $A^k$, is
\[
  2A^{k-1}(1-(k-1)q^2)vv'
       +bA^{k-4}\bigl(2\mu+k-3-k(k-1)b^2\bigr)v^2 .
\]
As in the scalar calculation,
$\{A^{k-1}(1-(k-1)q^2)\}'=(k-1)bA^{k-4}(3-kb^2)$.
Subtracting the derivative of $A^{k-1}(1-(k-1)q^2)v^2$
therefore leaves $2(\mu-k)bA^{k-4}v^2$, as used in the proof
of \eqref{eq:positivity-vector-factor}.

\end{document}